\documentclass[11pt]{article}
\usepackage[backref=page,colorlinks=true]{hyperref}
\usepackage{amsmath,amsthm,amsfonts,amssymb,amscd,url}
\usepackage[capitalize]{cleveref}
\usepackage{graphics,xcolor}
\numberwithin{equation}{section}
\input{xy} \xyoption{all}
\usepackage[latin1]{inputenc}

\usepackage{enumerate}
\usepackage{hyperref}
\usepackage{epsfig} 
\input{xy} \xyoption{all} 
\usepackage{mathrsfs}  

\def\diag {\mathrm{\diag}\, }

\def\spd{{\mathsf d}}

\def \cB{{\mathscr B}}

\def \cH{{\mathcal H}}

\def \cJ{{ \mathcal J}}
\def \cP{{\mathscr P}}
\def \cT{{\mathcal T}}
\def \cQ{{\mathcal Q}}
\def \cN{{\mathcal N}}
\def \cO{{\mathcal O}}
\def \cS{{\mathcal S}}
\def \cE{{\mathcal E}}
\def \cR{{\mathcal R}}

\def\qand{\quad \text{and}\quad}
\def\Diff{\mathrm{Diff}}

\def\P{\mathbb P}
\def\R{\mathbb R}
\def\B{\mathbb B}
\def\N{\mathbb N}

\def\Z{\mathbb Z}
\def\cU{\mathcal U}
\def\cF{\mathcal F}
\def\cO{\mathcal O}

\def\cU{\mathcal U}
\def\cD{\mathcal D}

\def\det{\text{det}}
\def\exp{\text{exp}}

\def\leb{\text{Leb}}

\def\cL{{\mathcal L}}
\def\cX{{\mathcal X}}
\def\cY{{\mathcal Y}}

\usepackage{bm}

\def\sA{{{\mathsf {A}}}}

\def\sB{{\boldsymbol{\mathsf {B}}}}

\def\sa{{\mathsf a}}
\def\sb{{\mathsf b}}
\def\su{{\mathsf {\mathbf u}}}
\def\sc{{\mathsf c}}
\def\sd{{\mathsf d}}
\def\se{{\mathsf e}}
\def\sf{{\mathsf f}}

\def\sm{{\mathsf m}}

\def\sw{{\mathsf {w}}}
\def\ss{{\mathsf {s}}}

\usepackage{mathtools}
\def\trans{\cap\kern-0.7em|\kern0.7em}

\def\arr{\overleftarrow}
\def\avv{\overrightarrow}

\newtheorem{proposition}{Proposition}[section]
\newtheorem{problems}{Problems}[section]
\newtheorem{theorem}[proposition]{Theorem}
\newtheorem*{theorem*}{Theorem}

\newtheorem{coro}[proposition]{Corollary}
\newtheorem*{thmThom} {Thom's Transversality Theorem}

\newtheorem{definition}[proposition] {Definition}
\newtheorem{lemma}[proposition] {Lemma}
\newtheorem*{lemma*}{Lemma}
\newtheorem{sublemma}[proposition] {Sublemma}
\crefname{sublemma}{sublemma}{Sublemmas}

\newtheorem{theo}{Theorem}

\newtheorem{claim}[proposition]{Claim}
\newtheorem{fact}[proposition]{Fact}

\newtheorem{corollary}[proposition]{Corollary}

\newtheorem{question}[proposition]{Question}

\theoremstyle{remark}

\newtheorem{remark}[proposition]{Remark}
\newtheorem{notation}[proposition]{Notation}

\makeatletter

\renewcommand*{\backref}[1]{}
\renewcommand*{\backrefalt}[4]{\quad \tiny 
  \ifcase #1 (\textbf{NOT CITED.})%
  \or    (Cited on page~#2.)%
  \else   (Cited on pages~#2.)%
  \fi}

\DeclareTextFontCommand{\emph}{\em\bf}
\begin{document}
\title{$C^\infty$-Kolmogorov typicality of maps exhibiting infinitely many sinks}

\author{Pierre Berger and S\'ebastien Biebler$^*$}

\date{\today}

\maketitle

\begin{abstract}
For any surface $M$, we show the existence of an open set $\cU^r$ of $C^r$-maps, $2\le r\le \infty$, in which the coexistence of  infinitely many sinks is a Kolmogorov typical property: any $C^r$-generic family of maps in $\cU^r$ displays  infinitely many sinks at almost every parameter. The result is completely new in the case $r=\infty$. In the case $r<\infty$, the result is also valid in any dimension and for diffeomorphisms when $\dim M\ge 3$; it also improves previous works by showing the full measure in any direction for the family. 
The proof is obtained by showing the prevalence among families of $C^r$-robust heterocycles at almost every parameter via a renormalization scheme. 
\end{abstract}
\tableofcontents

\newpage 
 \section{Main results}
A program which goes back to the Bolzmann ergodic hypothesis  \cite{BK32}   is about the typicality of ergodic dynamical systems. In such systems, the global behavior  of the dynamics  is described by a unique statistic: the Liouville form.
 This dream appeared to be hopeless in the Hamiltonian setting after the discovery of KAM phenomenon by Kolmogorov \cite{Kol57}: there are open sets of Hamiltonian systems with invariant tori whose union are of positive   measure.   
 Among smooth dynamical systems of compact manifolds, Smale proposed a program aiming to show the typicality of hyperbolic behavior and so finite ergodicity \cite{Sma67}. Yet Newhouse discovered the existence of topologically generic sets of surface difffeomorphisms displaying a coexistence of infinitely many attracting periodic orbits (sinks). By topologically generic set, we mean a countable  intersection of open and dense subsets. 
 Yet a topologically generic subset of an Euclidean space may have zero  Lebesgue measure. Hence mathematicians wondered then about the typicality of Newhouse phenomenon in a more probabilistic viewpoint. A main stream has been to consider this notion along parameter families, more precisely, the idea is to consider  families of dynamical systems, parameterized by a finite dimensional parameter space $\cP$, and wonder if a phenomenon occurs at a set of zero, positive or full Lebesgue measure. This idea has been first sketched by Kolmogorov \cite{Kol57}. 
 To avoid trivial cases such as constant families, and to  have a  typicality notion which is stable by countable conjunctions, the families have been asked to be  topologically generic. A phenomenon which appears in a full measure set of parameters for generic parameter families is called \emph{Kolmogorov typical} \cite{IL99}. This viewpoint, initially set up to show the abundance of KAM phenomenon in dissipative dynamics \cite{Kol57}, was then reinforced by the discoveries of the aboundance of new attractors by Jakobson and Benedicks-Carleson among parameter families of  polynomials maps \cite{Ja81,BC91}.  This inspired  other students of Smale, namely Pugh-Shub \cite[Conj. 3]{PS95} and Palis \cite[Conj. IV]{Pa00} to conjecture the typicality of the finiteness of attractors in the sense of Kolmogorov. In \cite{Be16,Be17}, these conjectures were shown to be wrong in the $C^r$-case, $r<\infty$. Namely it has been shown the existence of open subsets of $C^r$-families, in which a topologically generic family displays infinitely many sinks at every parameter. In this work,  we address the $C^\infty$-case:
  \begin{theo}\label{thmA}
For every $2\le r\le \infty$ and every surface $M$, there exists a nonempty open set $\cU^r\subset C^r(M,M)$ such that for every compact manifold $\cP$,  any $C^r$-generic family $(f_p)_{p\in \cP}$  of maps $f_p\in \cU^r$ satisfies the following property. For Lebesgue almost every $p\in \cP$, the map $f_p$ displays infinitely many sinks which accumulate onto a horseshoe. Moreover, if $r<\infty$, the subset of parameters for which $f_p$ displays infinitely many sinks has dense interior. 
 \end{theo}
 This result  improves also  the finitely regular case   \cite{Be16,Be17,LT26}: instead of looking at a generic family inside an open set of families, and so somehow  toward a prescribed unfolding direction, we are looking at generic families in an open set of dynamics. Such an improvement was initiated in \cite{BCP22}, the $C^r$-germ typicality of the coexistence of infinitely many sinks was proved in an open set of surface dynamics, $r<\infty$. To compare, germ typicality means that the phenomenon occurs  at an open and dense set of parameters of $C^r$-generic families within an open set of surface dynamics (and the considered families had only one parameter). In \cref{thmA}, we show that moreover this open and dense set has full Lebesgue measure; this enables to reach the $C^\infty$-case (and now the considered families may have several parameters). The proof of 
\cref{thmA}  implies   the following: 
  \begin{theo}\label{thmC}Under the setting of \cref{thmA} with $r=\infty$, for any $n\ge 1$, there is a $C^\infty$-dense subset of  families $(f_p)_{p\in \cP}$ of maps in $\cU^\infty$ 
which  display  at   Lebesgue a.e. $p\in \cP$, an area  contracting hyperbolic saddle fixed point  with $n$  distinct persistent quadratic homoclinic tangencies.  

In other words, for Lebesgue almost every  $p_o\in \cP$, there are $n$ distinct  homoclinic tangencies $(T^{(i)}_{p_o})_{1\le i \le n}$ whose orbits are different and such that for every $i$,  the  homoclinic tangency $T^{(i)}_{p_o}$ persists on a  neighborhood $\cP'$ of $p_o\in \cP$. Moreover, the restriction of the dynamics  to a neighborhood of the closure of the homoclinic orbit of $T_{p_o}^{(i)}$ is a local diffeomorphism. 
 \end{theo}
We believe that \cref{thmC} has important consequences. For instance,  in \cite{Be26b}, it is used to contradict an explicit conjecture of Arnol'd \cite{Ar94}, by showing  the $C^\infty$-Kolmogorov typicality of $C^\infty$-mappings of compact manifold with super-exponential growth of the  number of periodic points \cite{Ar94}; this  improves likewise  \cite{Be21}.  
This  \cref{thmC} together with Barrientos-Rojas argument \cite{BR23} should also enable to show  the typicality of the coexistence of infinitely many H\'enon-like strange attractors as wondered by Colli \cite{Co98}. It should be also useful to solve the following:
\begin{problems} 
\begin{enumerate}[(a)]
\item Show that  displaying large ergodic decomposition, and more precisely high emergence is locally Kolmogorov typical, as a particular case of  \cite[Conj. A]{Be17}. 
\item  Show that universality is a  locally  Kolmogorov typical property: at Lebesgue a.e. parameter $f_p$ of a generic family in $\cU^\infty\subset C ^\infty(M^2,M^2)$, the map $f_p$ displays a renormalization in any open subset $U\in \Diff^\infty(\B^2, \R^2)$, see \cite[Conj. 15]{Be20},
\cite{BT25},  \cite[Conj. 2.23]{Be26}.
\end{enumerate} 
\end{problems} 
In this work, we preferred to focus on the two dimensional case to leave  the phenomena as transparent as possible.  
 Yet we believe   (and 
 this has been afterward verified 
  by LLM with this work as context \cite{Be26c})  that Theorem~\ref{thmA}  and \ref{thmC}  hold also in higher dimension as conjectured in  \cite[Conj. 1.8]{Be26}.  In order to do so, one can add an extra coordinate to the presented argument and push forward the presented theory. For this purpose,  the higher dimensional technics by Shilnikov, Shinohara, Turaev, Li, Mints should be useful  \cite{LT24,LT26,LXST26,Mi26,MT26}.
 In this work, we have restricted ourselves to employ a  short cut from \cite{Be17}  to deduce from the proof of \cref{thmA}  the Kolmogorov typicality of the Newhouse phenomenon in any finite regularity case:
 \begin{theo}\label{thmB}
For every $2\le r< \infty$ and every manifold $M$ of dimension $\ge 3$, there exists a nonempty open set $\cU^r\subset \mathrm{Diff}^r(M)$ such that for every compact manifold $\cP$,  any $C^r$-generic family $(f_p)_{p\in \cP}$  of maps $f_p\in \cU^r $ satisfies the following property. For almost every $p\in \cP$, the map $f_p$ displays infinitely many sinks which accumulate onto a horseshoe. Moreover, the subset of parameters for which $f_p$ displays infinitely many sinks is open and dense.
 \end{theo}
 Other notions of typicality have been also investigated by Gorodetski and Kaloshin \cite{GK07}.  Also it remains open whether Newhouse phenomenon (coexistence of infinitely many sinks accumulating onto a horseshoe) is typical for other notions of typicality. For instance  if it is abondant (occurs at a parameter set of positive measure among every family in  an open set of families), see \cite{Be26}[problem 1.10-1.11] for a discussion.  Also the question on
 the   Kolmogorov typicality of surface diffeomorphisms with finitely many sinks, see \cite{TY86}, remains completely open. Recently Mints-Turaev \cite{MT26} have shown the existence of a dense set of families of surface diffeomorphisms which display Newhouse phenomenon at an  open subset of parameters.  Also 
the problem of the Kolmogorov typicality of the Newhouse phenomemon in the analytic category\footnote{which is a Banach space when we fix the complex strips.} remains open in any dimension. 

This work shows that Newhouse phenomenon is actually Kolmogorov typical in any smooth topology ($C^r$, $r\le \infty$) in a certain open subset of surface dynamics.  We actually define this open subset, see \cref{setup} \cpageref{setup}. This open set has been shown to be accumulated by a configuration called bicycle in \cite{BCP22}. A natural question is:
\begin{question} 
What are the configurations accumulating the locus of Kolmogorov typicality of Newhouse phenomenon ?
\end{question} 
This question could be asked both in the endomorphism and diffeomorphisms setting. There  are many works which might be useful to investigate this question. Just to quote a few, let us mention \cite{BD03,Tu15,LT24,LT26,BR24,BGH24,LXST26,Mi26,MT26}.  
  \begin{remark} 
In Theorems \ref{thmA}, \ref{thmB} and \ref{thmC}, we will obtain open sets $\cU^r$ of the form $\cU^r= \cU^2\cap C^r(M,M)$. Moreover if $M$ has zero Euler characteristic, we will obtain that $\cU^2$ contains  local diffeomorphisms.  We believe the case $r=1$ true, using the same methods as presented in this work\footnote{The second derivative is used only  once in the initial setting  and this for a technical point:   a source linearization.}. 

Also in \cref{thmC}, the saddle area contracting fixed point is robust in $\cU^2$ and surgeries can be performed to connect it to hyperbolic sets supported outside of  a closed disk in $M$.
 \end{remark} 
  
 \emph{A.I. Declaration.} This paper has been initiated in 2019 
 as part of the ERC project ``Emergence"  in which the  authors were PI and post-doctorant. All the arguments were found during this period, much before the presence of  AI in mathematics. This version of the article has been finalized without any use of generative AI.   
 
\subsection{Structure of the paper}

In this work, we start from a configuration depicted in  \cref{setup} \cpageref{setup}, which was already studied in  \cite{Be17,BCP22}: a robust heterocycle connected to a robust area contracting  homoclinic tangency. This configuration was actually beforehand studied by   D\'iaz-Nogueira-Pujals \cite{DNP06}  to provide a short proof of the topological genericity of Newhouse phenomenon in the $C^1$-setting, see also Bonatti-D\'\i az \cite{BD99} and  Asaoka \cite{As08}.

From this configuration, we introduce a new perturbation method: we  unfold a family $(f_p)_{p\in \cP}$   by adding parameters $(f_{p,t})_{p\in \cP, t\in \cT}$   and show that for almost every parameter $t\in \cT$ of this unfolding, the family $(f_{p,t})_{p\in \cP}$ 
displays a  $C^r$-parablender and a robust paraheterocycle at Lebesgue almost parameter $p$.  The notion of parablender was introduced in  \cite{Be16,Be17}; they are  basically blenders \cite{BD96}  in the space of $C^r$-jets of families of points, see \cite{BCP15} or \cref{toy:model_concept} for an introduction of the concepts of (para)-blender and robust (para)heterocycle in the setting of interval maps, and \cref{sec: Boxes and transformations} for the case of surface maps.

To prove the main Theorem,  we set up a conceptual framework to perform renormalization of systems displaying heterocycles and then paraheterocycles. This  conceptual framework will be set up in \cref{sec: Boxes and transformations}.  It pushes forward the framework of \cite{PY01,berhen,berzoo,BB23} where we not only play  with hyperbolic transformations within a rectangle but also some expanding transformations.  We will define composition rules for these transformations, which will provide bounds on the geometries of their definition domains.
Another novelty is that we work with IFS of surface maps to perform these renormalizations.  This geometrical and combinatorial formalism will enable us to set up the different perturbations defining the unfoldings in \cref{sec:maintech}.   It will also enable us to use the sharp distorsion bounds of \cite{berzoo} to obtain sharp renormalization estimates for the renormalization at nice configurations. 

More precisely, we introduce the following new phenomenon: we show that at the unfolding of $C^r$-paraheterocycles with a source with central multiplier close to $-1$, there are renormalizations which produce robust $C^{r+1}$-paraheterocycles after renormalization.
The phenomenon is basically a balance between choosing a strong rescaling to flatten the high order derivatives, but not too much because this asks as much more precision about the relative position at the unfolding of the heterocycle. We find a balance such that the precision asked has ``positive relative measure" at each possible scale of renormalization. As there are infinitely many scales,  we will show the prevalence of the  ``nice relative position''  by using the Lebesgue density theorem and the Fubini theorem. 
This phenomenon will be explained along a toy model in \cref{sec:sketch}, using intervals maps. 
This argument leads to the prevalence of robust paraheterocycles among some parameter IFS. The surface counterpart  will be stated in 
  \cref{maintech}. From this we will deduce Theorems \ref{thmA},  \ref{thmC}  and \ref{thmB} in \cref{sec:maintecharchi} following the argument of \cite{Be16,Be17}. To prove 
  \cref{maintech} we will follow the toy model by showing first in \cref{sec:small multi} the prevalence of source with multiplier close to 1. Then in \cref{sec:C1parahetero} that we can construct from robust heterocycles  a robust $C^1$-paraheterocycle for surface endomorphisms, an argument that will be generalized eventually in \cref{sec:Crparahetero} to construct robust $C^{r+1}$-paraheterocycles from robust $C^r$-paraheterocycles.
In  \cref{sec:maintech} we will prove  \cref{maintech} by invoking the main \cref{construction of source} of  \cref{sec:small multi} and then implementing an induction on $r$ using the main \cref{proputilefin1D,proputilefin} of  \cref{sec:C1parahetero}  and  \cref{sec:Crparahetero}, together with the argument about the loci of the perturbations using the geometry and the combinatorics of the   formalism presented in  \cref{sec: Boxes and transformations}.

\section{Sketch of a phenomemon}\label{sec:sketch}
 \subsection{Toy model:  systems of affine maps of the interval}\label{toy:model_concept}
The toy model plays with Iterated Functions Systems (IFS) of $\R$. 
More precisely we consider a finite family $f^\sA:= (f^\sa)_{\sa\in \sA}$ of smooth  maps $f^\sa:  [-1,1] \to \R$.
The maps will be of two kinds:
\begin{itemize} 
\item either contracting diffeomorphisms with images included in $(-1,1)$
\item or expanding diffeomorphisms $I\to \hat I$, where $I\Subset \hat I$ are   subintervals of  $[-1,1]$. 
\end{itemize}
In this toy model, the main challenge of our proof corresponds to display   robust $C^r$-paraheterocycles  a.e.   from single perturbation of a parameter family of IFS displaying robust heterocycles. Let us recall these notions in this setting (see also \cite{BCP22}). 
\begin{definition} Given $\sA_i\subset \sA$, the system $f^{\sA_i}:= (f^\sa)_{\sa\in \sA_i}$ displays a \emph{blender} if  it is formed by  contracting maps  and there is a nonempty open subset $U$ such that $cl (U) \subset \bigcup_{\sa \in \sA_i} f^\sa(U)$.  The open subset $U$ is called an \emph{activation domain}. 
Then if $f^{\sd_o}$ is expanding with a source $\Omega\in U$, we say that $f^{\sA_i\cup \{\sd_o\}}$ displays a \emph{robust heterocycle}. 
\end{definition} 
\begin{remark} This robust heterocycle implies that for an open set of smooth perturbations of the IFS, there  exists  $(\sa_i)_{ i\le 0} \in  \sA^{\Z-}$ such that  $\Omega= \lim f^{\sa_{-1}} \circ \cdots \circ f^{\sa_{-n}}(z)$ for every $z\in [-1,1]$.
\end{remark} 

Now let us consider  a closed manifold $\cP$ and consider a smooth family $f^\sa_\cP:= (f^\sa_p)_{p\in \cP}$ for every symbol $\sa\in \sA$. This forms systems of families $f^\sA_\cP:= 
(f^\sa_\cP)_{\sa\in \sA}$. For $r\ge 1$ and $p_o\in  \cP$, a $C^r$-parablender and $C^r$-paraheterocycle are the counterpart of the latter concept in the space of jets. 
We recall that the \emph{space of $C^r$-jets} at $p_o$ of functions in $C^\infty(\cP, \R)$ is the ring  $\cJ^r_{p_o} \R:= C^\infty(\cP, \R)/\mathfrak{M} (p_o)^{r+1}$, where $\mathfrak{M}(p_o)$ is the maximal ideal of functions vanishing at $p_o$. We can think about this as the space of $r^{th}$-Taylor expansions $\cJ^r_{p_o} x_\cP$  at $p_o$ of families $x_\cP=(x_p)_{p\in \cP}$  of points $x_p\in \R$. 
 Each family $f_\cP^\sa$ acts  on $\cJ^r_{p_o} \R$ as:
\[ \cJ^r_{p_o} f^\sa_\cP: \cJ^r_{p_o} z_\cP \mapsto \cJ^r_{p_o} (f^\sa_p (z_p))_{p\in \cP}\]
If the map $f^\sa_{p_o}$ is contracting, then $\cJ^r_{p_o} f^\sa_\cP$ is upper triangular with contracting diagonal terms \cite{BCP22}. 

\begin{definition} Given $\sA_i\subset \sA$ and $p_o\in \cP$, the system $f^{\sA_i}_\cP$ displays a  $C^r$-\emph{parablender} at $p_o$ if  it is formed by  contracting maps at $p_o$ and there is a nonempty open subset $U^r\subset \cJ^r_{p_o} \R$  such that $cl (U^r) \subset \bigcup_{\sa \in \sA_i} \cJ^r_{p_o}f^\sa(U^r)$.  The open subset $U^r$ is called an \emph{activation domain}.  Then if $f^{\sd_o}_\cP$ is a family of expanding maps,  with associated  sources $\Omega_\cP=(\Omega_p)_{p\in \cP}$ such that $\cJ^r_{p_o} \Omega_\cP\in U^r$,   we say that $f_\cP^{\sA_i\cup \{\sd_o\}}$ displays a \emph{robust $C^r$-paraheterocycle}. 
\end{definition} 
\begin{remark} This robust $C^r$-paraheterocycle implies that for an open set of smooth perturbations, there  exists  $(\sa_i)_{ i\le 0} \in  \sA^{\Z-}$ such that  $\cJ^r_{p_o}\Omega= \lim \cJ^r_{p_o}f^{\sa_{-1}} _\cP\circ \cdots \circ f^{\sa_{-n}}_\cP(0)$.
\end{remark}

For $N\ge 1$, let $\cH^{(N)}$ be the space of  families of systems  $f^\sA$ satisfying:
\begin{itemize}
\item there exists $\sd_o\in\sA$ such that $f^{\sd_o}$ is expanding with a source of negative multiplier,
\item there are disjoint subsets $\sA_1$, ..., $\sA_N$ included in $\sA\setminus \{\sd_o\}$ such that each $f^{\sA_i}$ is a blender forming a robust heterocycle with $f^{\sd_o}$. 
\end{itemize}
Let $\cH^{(N)}_\cP$ be the space of  families of systems  $f^\sA_\cP$ such that $f_p\in \cH^{(N)}$ for every $p\in \cP$.

We are now ready to state the toy counterpart of  \cref{maintech}:
\begin{theorem}\label{toythm} 
For every $r\ge 1$, there are $N\ge 1$ and  a dense subset of  families of systems  $f^\sA_\cP\in \cH^{(N)}_\cP$ such that 
for a.e. $p_o\in \cP$, there is a renormalization  of this family which  displays a $C^r$-paraheterocycle. 

 More precisely, there exist  a word $\sd \in \sA^{(\N)}$, a subset of words $\sB\subset \sA^{(\N)}$  and a small segment $I\subset [-1,1]$ such that with $H$ the affine map which sends $[-1,1]$ to $I$, it holds:
  \begin{enumerate}   
\item[\emph{(Dil)}]   For any $p$ nearby $p_o$, the map  
 $\cR f_p^\sd:= H^{-1}\circ f_p^{\sd}\circ H_{|[-1,1]}$ displays a source $\Omega_p\in (-1,1)$. 
\item[\emph{(PBl)}]  For $\sb \in \sB$ and $p$ nearby $p_o$, the maps $\cR f_p^\sb:=H^{-1}\circ f_p^\sb\circ H _{|[-1,1]}$   form a $C^r$-\emph{parablender} $(\cR f_p^\sb)_{\sb\in \sB, p}$ at $p_o$  whose activation domain  contains the $C^r$-jet of 
$p\mapsto \Omega_p$ at $p_0$.
\end{enumerate}
\end{theorem}
In the statement, given $\sb=\sb_1\cdots \sb_k \in \sA^{(\N)}$, the map $f_p^\sb$ denotes the composition $f_p^{\sb_k}\circ \cdots \circ  f_p^{\sb_1}$. 
Actually the  ``dense" subset of  families of systems is much more than dense: it is of full measure among typical supfamilies as we will see in the sketch of proof. This theorem will be a simple consequence of the proof of \cref{maintech}, and more precisely a direct consequence of  \cref{construction of source,proputilefin1D,proputilefin} (with surface transformations equal to products $F^\sa(x,y)=(g^\sa(x), f^\sa(y))$).  
Let us only   state and prove the counterpart of \cref{construction of source} and  \cref{proputilefin1D} in this toy model.

\subsection{Preliminary step: obtaining a source with a close to $-1$ multiplier}\label{pheno:source}
Our argument   will need a source with (central) multiplier which is close to $-1$ to obtain $C^r$-parablenders with large $r$. Let us show their prevalence.

Let $f^\sA\in \cH^{(1)}$ be an IFS displaying its robust heterocycle with a blender $f^{\sA_o}$ and an expanding map $f^{\sd_o}$, with $\sA_o\sqcup \{\sd_o\}\subset\sA $. 
By the Sternberg linearization theorem, we can assume that $f^{\sd_o}$ is linear. Up to rescaling, we can assume that $f^{\sd_o}(x)= -\lambda \cdot x$ for some $\lambda >1$. 

Let $\cT$ be a ball about $0\in \R^2$ and put
\[ f^{\sd_o}_\tau : x \mapsto - \lambda_t \cdot  (x-s)+s,\text{ with }\lambda_t := \lambda e^t.\]
Up to reducing $\cT$, we can suppose that the repelling fixed point $s$ of $f^{\sd_o}_\tau$ is in the  activation domain $U$ of $(f^\sa)_{\sa\in \sA_o}$ for every $\tau \in \cT$. Here is an IFS counterpart of the first ingredient of the phenomenon of the proof (\cref{construction of source}):

\begin{proposition} \label{sketchsource}
 For every small $\varepsilon>0$, for  Lebesgue  a.e. $\tau \in  \cT$, there are a large word $ \sw = \sw_1 \cdots \sw_m \in \sA_o^*$ and a large integer $N \ge 1$ such that 
the  map $f^{\sd_o^N \cdot  \sw}_\tau := f^{\sw_m} \circ \cdots \circ f^{\sw_1} \circ (f^{\sd_o}_\tau)^N$ displays a repelling fixed point in $(s -\varepsilon   , s+\varepsilon  )$ with multiplier in $(-1 -\varepsilon   ,  -1  )$.
\end{proposition}

\begin{proof}[Proof of \cref{sketchsource}] The key of the proposition is to find  $\sw\in \sA_o^*$ and $N \ge 1$  such that the two following conditions are satisfied for a small $\epsilon>0$:
 \[
(a) \quad   | f^\sw(s) -s | < \epsilon^3  \cdot |\partial_ x  f^\sw(s)|
\qand 
 (b) \quad   (- \lambda_{t})^N \cdot \partial_ x  f^\sw(s)   \in (-\exp(\epsilon/2), -\exp(\epsilon/3)) \, . 
 \]
 Indeed one can prove:
\begin{lemma} \label{sourceobtenir} 
 If  $\sw\in \sA_o^*$ and $N$ satisfy conditions (a) and (b) for a small $\epsilon>0$, then the  map $f^{\sd_o^N \cdot  \sw}_\tau := f^{\sw_m} \circ \cdots \circ f^{\sw_1} \circ (f^{\sd_o}_\tau)^N$ displays a repelling fixed point in $(s -\varepsilon   , s+\varepsilon  )$  with multiplier in $(-1 -\varepsilon   , -1 )$.
\end{lemma}
\begin{proof}[Sketch of proof] 
We notice that  $f^{\sd_o^N}_\tau$ sends $[ s-\epsilon\lambda_t^{-N} , s+\epsilon\lambda_t^{-N} ]$ onto $[s-\epsilon, s+\epsilon]$ which is in turn sent onto an interval centred at a point $ \epsilon^3  \cdot |\partial_ x  f^\sw(s)|$-close and contracted by a factor about $ \partial_ x  f^\sw(s)$ using classical distorsion bounds. Then by $(b)$, this interval contains $[ s-\epsilon\lambda_t^{-N} , s+\epsilon\lambda_t^{-N} ]$ and the total derivative  is in  $(-1-\epsilon , -1)$.  For details see the proof of the general case \cref{condition ab}. 
\end{proof}
The phenomenon lies in the following:
\begin{lemma} \label{conditions prevalentes} 
For a.e. $\tau\in \cT$, there are arbitrarily large  $\sw\in \sA^*_o$  and  $N \ge1$  satisfying $(a)$ and $(b)$. 
\end{lemma}

We notice that \cref{sketchsource} is an immediate consequence of \cref{sourceobtenir,conditions prevalentes}. 
\end{proof}

\begin{proof}[Proof of \cref{conditions prevalentes}]
For every $n\ge 1$, let $\cT_n \subset \cT$ be the subset of  $\tau=(s,t)  \in \cT$ such that every  $\sw\in \sA_o^{*}$ of length $\ge n$ and integer $N \ge n$ fail to satisfy (a) and (b):
 \[
(\neg a) \quad   | f^\sw(s) -s | \ge  \epsilon^3  \cdot |\partial_ x  f^\sw(s)|
\quad\text{or} \quad  
 (\neg b) \quad   (- \lambda_{t})^N \cdot \partial_ x  f^\sw(s)   \notin (-\exp(\epsilon/2), -\exp(\epsilon/3)) \, . 
 \]
It suffices to show that $\bigcup_n \cT_n$ has Lebesgue measure $0$. For the sake of contradiction, assume that some $\cT_n$ displays a density point $\tau_o=(s,t) \in \cT_n$. 

By definition of the activation domain $U$, there is    $\sw\in \sA^n_o$ such that $s \in f^\sw(U)$. Also remark that $|f^\sw(s) - s |\le |f^\sw(U)| < 2K | \partial_x f^\sw |$, where $K$ is a distorsion constant of the contracting IFS $f^{\sA_o}$.  The parameter $\tau_o$ would  satisfy $(a)$ if it satisfies the sharper bound: $ | f^\sw(s) -s | < \epsilon^3 \cdot |\partial_ x  f^\sw|$. 
Notice that for $|\sw|=n$ large enough,  we have: $ \partial_s (s -  f^\sw(s)  ) \in ( 1/2 , 2 )$. 
Hence there  is a subinterval $I_{s,\sw}$ of length $\ge   \varepsilon^3 \cdot |\partial_ x  f^\sw| $ in  $\hat I_{s, \sw}:=[s -4K \cdot |\partial_ x  f^\sw|,  s + 4K \cdot |\partial_ x  f^\sw|  ]$ such that any parameter $\tau$ with first coordinate in $I_{s,\sw}$ satisfies $(a)$. 
Note that $| I_{s, \sw}|/ |\hat I_{s, \sw}|\ge   \epsilon^3/8K$ is bounded from below when $|\sw|\to \infty$.

Now assume property $(a)$ holds true for a certain  $\sw$ and let us examine when property (b) holds. First observe that we can choose $N$ such that: 
\[(- \lambda_t )^N \cdot   \partial_ x  f^\sw(s)  \in  [ -  \exp(\epsilon/3)\cdot \lambda_t ^2   , - \exp(\epsilon/3) ]  . \] 
Hence there is a constant $M $  independent of  $|\sw|$ such that:
$N \log \lambda_t + \log   |\partial_ x  f^\sw(s)| \in [0,M]$. 
 
We recall that $\tau_o$ would  satisfy (b) if  $N\log \lambda_t +\log  |\partial_y \cY ^{ \sw }  (0,s)|$ were in  $[\epsilon/3 , \epsilon/ 2 ]$. As $\partial_t \log \lambda_t= 1$,  there is a subinterval $J_{t,\sw}\subset \hat J_{t,\sw} := [t-M/N, t+M/N] $ of length $\epsilon/(6N)$ such that any parameter $\tau $ with second coordinate in  $J_{t,\sw}$ satisfies $(b)$. 

Note that $\hat I_{s, \sw}\times \hat J_{t, \sw}$ is a filled rectangle containing $\tau_o$ whose diameter $\to 0$ when $|\sw|\to \infty$. 
On the other hand, the relative measure of $I_{s, \sw}\times J_{t, \sw}$ in  $\hat I_{s, \sw}\times \hat J_{t, \sw}$  is bounded from below. This contradicts the strong Lebesgue density Theorem which would imply that this relative measure $\to 0$, as $\tau_o $ is a density point. 
\end{proof}

\subsection{Proof of the toy model}\label{proof:toy}
To display the phenomenon, we shall prove  the toy   \cref{toythm}  only in the case $r=1=\dim \cP$.  
We start with $f^\sA_\cP\in \cH ^{(3)}_\cP$.  By \cref{sketchsource}, up to split $\cP$ into segments identified to $[-1,1]$, 
we can assume that $f^\sA_\cP\in \cH ^{(2)}_\cP$ with $\sd\in \sA$ of the form:
\begin{enumerate}   
\item[\emph{(Dil)}]  $f^\sd_p : x \mapsto  \mu_p \cdot x$, with $-1.01 < \mu_p < -1$;
\end{enumerate}  
and there are two subsets  $ \sA_1\sqcup \sA_2\subset \sA\setminus \{\sd\}$ satisfying:
\begin{enumerate}     
\item[\emph{(Bl)}] For every $j\in \{1,2\}$ and $p\in \cP$, the IFS $(f^\sa_p)_{\sa\in \sA_j}$ is  a blender with activation  domain $U_j \ni 0$:
 \[ cl (U_j) \subset \bigcup_{\sa \in \sA_j} f_p^\sa(U_j) \]
\end{enumerate}
Our aim is to show that a prevalent  perturbation of $f_\cP^\sA$  spans a $C^1$-parablender a.e.   To this end, we consider a ball $\cT$ about $0\in \R^3$. For $t = (t_1,t_2,t_3) \in \cT$, we define two  smooth families $(\phi_{1,p,t})_{(p,t)\in \cP\times \cT}$ and $(\phi_{2,p,t})_{(p,t)\in \cP\times  \cT}$ of translations:
\begin{enumerate}     
\item[\emph{(Tr)}] $ \phi_{1,p,t}(x)= x+ t_1  \qand \phi_{2,p,t}(x)= x +  t_2    + t_3 \cdot p \, .$
\end{enumerate}  
We consider the unfolding $(f^\sa_{  p,t})_{(p,t)\in \cP \times \cT}$ with:
\begin{enumerate}     
\item[\emph{(Un)}]
\[  f^\sa_{  p,t} :=  \left\{ \begin{array} {cl} 
 \phi_{1,p,t}\circ f^\sa_p \circ \phi_{1,p,t}^{-1} & \text{if }\sa\in\sA_1,\\
 \phi_{2,p,t}\circ f^\sa_p \circ \phi_{2,p,t}^{-1} & \text{if }\sa\in\sA_2,\\
f^\sd_p   &\text{if }\sa= \sd\, .\end{array} \right.\]
\end{enumerate}
We assume $\cT$ small enough so that $(f^\sa_{p,t})_{\sa\in \sA_1}$ and $(f^\sa_{p,t})_{\sa\in \sA_2}$ still satisfy $(Bl)$ at  every $(p,t)\in \cP\times \cT$.

\begin{theorem} \label{sketchC1} For  a.e. $(p_o, t_o) \in \cP \times \cT$, there are words $ \sw_1 \in \sA_1^*$, $\sw_2 \in \sA^*_2$,  integers $m_1,m_2 \ge 1$ 
and a small linear map $H$ of $\R$ such that with 
$ \sB:= \{   \sd^{m_1} \cdot  \sw_1   , \sd^{m_1+1}\cdot  \sw_1   \cdot \sd  ,     \sd^{m_2} \cdot \sw_2   ,\sd^{m_2+1}  \cdot  \sw_2  \cdot  \sd  \}$,  the family of IFS $( \cR f^\sB_p)_p$, where $\cR f^\sb_p :=   H^{-1} \circ  f^\sb_{p,t_o} \circ H$ for  $\sb \in \sB$,
 displays a  $C^1$-parablender at $p=p_0$  whose activation domain contains the null jet.  
\end{theorem}

\begin{proof}[Proof of \cref{sketchC1}]
For every $s=(p,t)\in \cP\times \cT$, for every $\sw \in (\sA_1\sqcup \sA_2)^*$, let $\bar y^{\sw}_s :=  f^ \sw_s(0)$. For $\su\in \arr \sA_o$, we denote $\bar y^{\su}_s := \lim_{\sw \to  \su} \bar y^{\sw}_s$. 
We consider the following function:
   \[v: s \in \cP \times \cT  \mapsto \sup\{   |\partial_p \bar y^\su_s |   : \su  \in  \arr \sA_2 
  \text{ such that }  \bar y^\su_s=0\} \, . \] 
 
  \begin{lemma} \label{v positive sketch}
The function $v$ is positive Lebesgue almost everywhere  on $\cP \times \cT$.
\end{lemma}

\begin{proof}
By \emph{(Bl)}, for every $s=(p,t)\in \cP\times \cT$, there is at least one $ \su\in \arr \sA_2$ such that $ \bar y^\su_s=0$. 
Moreover by \emph{(Un)} and \emph{(Tr)}, we can vary $t_2$ and $t_3$ to keep  $ \bar y^\su_s$ at $0$ and change  $ \partial_p \bar y^\su_s$ if it vanishes. This condition is realized almost surely when $(t_2,t_3)$ varies along the direction $(-p, 1)$. Hence  the Fubini theorem achieves the proof of the lemma.  
\end{proof}

Therefore  the set $\cS:= \{ s\in \cP\times \cT  : v(s)>0 \}$ has full Lebesgue measure. 

\begin{definition}
A parameter $s_o\in \cS $ satisfies $(\star)-(\square)-(\triangle)$ with $\eta>0$ if there are large  integers  $m_1= m_2 +O(1)$  and words $\sw_1  \in  \sA^*_1, \sw_2 \in  \sA^*_2$  such that:
\begin{itemize} 
\item[$(\star)$]
 $\bar y^ {\sw_1} _{s_o}   \in  \partial_ x  f^{\sw_1}_{s_o} (0)\cdot    [\eta-\eta^2,\eta +\eta^2]$
 and 
 $\bar y^ {\sw_2} _{s_o}   \in  \partial_ x  f^{\sw_2}_{s_o} (0)\cdot  [-\eta^2,\eta^2]$.
\item[$(\square)$] $  |\partial_p \bar y^ {\sw_2} _{s_o}   | \ge   \tfrac12 v(s_o)\; .$
\item[$ (\triangle)$]  For $j = 1,2$, with $\sb = \sd^{m_j} \cdot \sw_j$, we have $    \lambda^\sb:=   \partial_ x  f^{\sb}_{s_o} (0)\in\left(\frac23,  \frac7{10}\right).$ 
 \end{itemize}
\end{definition}
 
We first show that these conditions imply the existence of a  $C^1$-parablender:

\begin{proposition}  \label{renormalization sketch}
For every  $s_o   \in \cS$ satisfying $(\star)$, $(\square)$ and $(\triangle)$ with  words $\sw_1  \in  \sA^*_1, \sw_2 \in  \sA^*_2$ and large  integers $m_1= m_2 +O( 1)$, the set 
  $\sB:= \{   \sd^{m_1}\cdot  \sw_1   , \sd^{m_1+1}\cdot  \sw_1   \cdot \sd  ,     \sd^{m_2} \cdot \sw_2   ,\sd^{m_2+1}  \cdot  \sw_2  \cdot  \sd  \}$
verifies  the conclusions  of \cref{sketchC1} with $H(X):= \eta\cdot  \mu_{p_o}^{-m_1}  X$.
\end{proposition}

Then we show that conditions $(\star)$, $(\square)$ and $(\triangle)$ are prevalent:

\begin{proposition}  \label{prevalence sketch}
For   a.e. $s_o \in \cS$, conditions $(\star)$, $(\square)$ and $(\triangle)$ are satisfied for arbitrarily large integers $m_1= m_2 +O(1)$ and words  
 $\sw_1  \in  \sA^*_1, \sw_2 \in  \sA^*_2$.
\end{proposition}

The two latter propositions are proved below and together immediately imply \cref{sketchC1}. 
\end{proof}

\begin{proof}[Sketch of proof of \cref{renormalization sketch}] 
 Put   $\delta:= | \mu_{p_o}^{-m_1} |$ and rescale the parameter space as
$s(q):= (p_o + \eta\delta \cdot q, t_o)$ and the space by $H: X\in [-1,1]\mapsto  \eta \delta \cdot X$. This defines:
\[
\cR f^\sb_q:= H^{-1} \circ f^\sb_{s(q)} \circ H\; ,\quad \forall \sb\in  \{\sb_1, \sb_2, \sb_3, \sb_4\}\; .
\]
One can show the following estimate (see \cref{estimC1pararepresentation}for the  estimates in the general case):
\[
\cR f^\sb_q(X)= \lambda^\sb  \cdot X+ Y^\sb_q+o(1),\]
where we have when $\eta$ is small, 
$|Y^{\sb_1}_0|\asymp 1  $, $|Y^{\sb_2}_0|= o(1) $, $|\partial_q Y^{\sb_1}_0 | =O(v(s_o))$, $|\partial_q Y^{\sb_2}_0 |\asymp  v(s_o)$, while   $\cJ^1_0Y^{\sb_3}_\cQ  \approx \mu_{s_o}  \cJ^1_0Y^{\sb_1}_\cQ $  and 
$\cJ^1_0Y^{\sb_4}_\cQ  \approx \mu_{s_o}  \cJ^1_0Y^{\sb_2}_\cQ $. From this it is easy to deduce that the following nearly affine maps:
\[
\cJ^1_0 \cR f^\sb_\cQ : \cJ^1_0 X_\cQ \mapsto  \lambda^\sb  \cdot \cJ^1_0 X_\cQ+ \cJ^1_0 Y^\sb_\cQ+o(1)\; ,\]
form a blender with $0$ in its activation domain, and so that $\cR f^\sB_\cQ$ displays a $C^1$-parablender at $0$.
\end{proof}

\begin{proof}[Proof of \cref{prevalence sketch}]
For every $N \ge 1$, let $\cS_N \subset \cS$ be the subset of $s\in \cS$ such that $(\star)$, $(\square)$ and $(\triangle)$ fail for any words $\sw_1, \sw_2$ and 
integers $m_1, m_2\ge N$. For the sake of contradiction, assume that some $\cS_N$ displays a density point $s_o=(p_o,t_o) \in \cS_N$. 

There are $\su_1 \in \sA_1^{\Z-}$ and $\su_2 \in  \sA_2^{\Z-}$ such that $\bar y^{\su_1}_{s_o} = \bar y^{\su_2}_{s_o} = 0$ and $|\partial_p \bar y^{\su_2}_{s_o}|= v(s_o) >0$.  
  For $i\in \{1,2\}$, we take the minimal suffixes $\sw_i$ of $\su_i$ such that $|\partial_x f^{\sw_i}_{s_o}(0)|< | \mu_{p_o}^{-N} |$.  By $(Dil)$, there are $m_1,  m_2 =  N+O(1)$, such that $(\triangle)$ holds true.   Since $\sw_2$ is long as $N$ is large, the derivative $\partial_p \bar y^{\sw_2} _{s_o}$ is close to $\partial_p \bar y^{\su_2} _{s_o}$ and so $|\partial_p \bar y^{\sw_2} _{s_o}| > \tfrac23  v(s_o)   >0$ which gives $(\square)$.

It remains only to obtain $(\star)$. To this end we remark that $\bar y^{\sw_1} _{s_o}
$ and  $\bar y^{\sw_2} _{s_o}$ are dominated by   
$  \partial_ x  f^{\sw_1}_{s_o} (0)$ and 
 $\partial_ x  f^{\sw_2}_{s_o} (0)$, respectively. Hence with $t=(t_x,t_y,t_z)$ the coordinates of $t\in \cT$, by \emph{(Un)} and \emph{(Tr)}  when we vary the parameter $t_x$ in a ball of radius $\asymp |\partial_x f^{\sw_1}_{s_o} (0)|$ about $t_{o,x}$, the function
$\bar y^ {\sw_1} _{p_o,t} $ takes its values in $  \partial_ x  f^{\sw_1}_{s_o} (0) \cdot [\eta-\eta^2, \eta+\eta^2]$ at a subset of relative measure $\asymp  \eta^2$. 
Likewise when we vary the parameters $(t_y,t_z)$  in a ball of radius $\asymp |\partial_x f^{\sw_2}_{s_o} (0)|$ about $(t_{o,y}, t_{o,z})$, the function
$\bar y^ {\sw_2} _{p_o,t} $ takes its values in $  \partial_ x  f^{\sw_2}_{s_o} (0) \cdot [-\eta^2, +\eta^2]$ at a subset of relative measure $\asymp  \eta^2$. 
Hence by the Lebesgue density theorem this must happen a.e. Note that $(\triangle)$ is not affected by such a parameter change, while the inequality implying  $(\square)$ was taken with sufficiently room to keep it. A contradiction.
\end{proof}

 \section{Boxes and transformations}\label{sec: Boxes and transformations}
 
 \subsection{Curves and boxes} 
 
 Let $I:=[-1,1]$ with topological boundary $\partial I:=\{-1,1\}$. 
Put $B^\se:= I^2$  and: 
\[\partial^sB^\se:=(\partial I)\times I\qand \partial^uB^\se:=I\times \partial I \; .\]

 \begin{definition} A curve $W\subset B^\se$ is \emph{horizontal} (resp. \emph{vertical}) if there exists a  $C^1$-function $\phi : I\to I$ such that  
 $\|D \phi \|_{C^0}<1$ and satisfying  $W= \{ (x,\phi(x)):x\in I\}$  (resp.  $W= \{ (\phi(y),y):y\in I\}$.
 \end{definition}
\begin{definition}[Box] \label{def box}\index{Box}A \emph{vertical  box}  is a subset $B$ of $B^\se$  of the form:
$$B= \{(x,y)\in B^\se: \phi^{-}(y)\le x\le \phi^+(y)\} \; ,$$
where $\phi^{-}$ and $\phi^{+}$ are $C^1$-functions on $I$ such that $-1<\phi^{-}<\phi^{+}<1$  and $\|D \phi^\pm\|_{C^0}<1$, for $\pm\in \{-,+\}$. We put $\partial^u B =\partial^u B^\se \cap B$ and $\partial^s B= cl( \partial B\setminus \partial^u B) $.

A \emph{horizontal  box}  is a subset $B$ of $B^\se$ such that its image by the involution $J: (x,y)\mapsto (y,x)$ is a vertical box. We put $\partial^s B := J\partial^u J(B)$ and $\partial^u B := J\partial^s J(B)$.   
\end{definition}
We notice that  any  vertical box $B$ satisfies:
\[\partial^u B =\{(x,y)\in I\times \partial I: \phi^{-}(y)\le x\le \phi^+(y)\}\qand \partial^s B= \{(x,y)\in I^2: x= \phi^{-}(y)\text{ or }\phi^+(y)\}\; .\]
In particular $\partial^s B$ is the disjoint union of two vertical curves.   

The definitions of  sub-box and transformation will involve cones.
\begin{definition}[Cones] We define the two following cones $\chi_{h}$ and $\chi_{v}$: \index{$\chi_{h}$ and $\chi_{v}$}
$$\chi_h:=\{(u_x,u_y)\in \R^2: | u_y|<   |u_x| \}\qand \chi_v:=\{(u_x,u_y)\in \R^2: |u_x| <   | u_y|\}\; .$$
\end{definition}

 \begin{definition}[Sub-Box] \label{def subbox}\index{subBox}A \emph{sub-box} is a subset $B\Subset B^\se$ which is diffeomorphic to $B^\se$ 
whose  boundary $\partial B$ is the union of two pairs of $C^1$-curves $\partial^s B$ and $\partial^u B$  such that 
$ \partial^s B$ has its tangent space in $\chi_v$ (no condition is imposed on the tangent space of $\partial ^u B$). 
\end{definition}
We notice that every vertical or horizontal  box $B$ is a sub-box. 

 \subsection{Transformations} 
\begin{definition} \label{defpiece}
A \emph{hyperbolic transformation} is a $C^2$-diffeomorphism $F$ from a vertical box $B$ onto a horizontal box such that:
\begin{enumerate}
\item For every $z\in B$,
every non-zero vector in the complement of $\chi_v$  is sent into $\chi_h$ by $D_zF$ and  has its first coordinate which is expanded by $D_{z}F$.
\item For every $z\in F(B)$, every non-zero vector in the complement of $\chi_h$ is sent into $\chi_v$ by $D_zF^{-1}$ and has its second coordinate which is  expanded by $D_{z}F^{-1}$.
\end{enumerate}
\end{definition}
\begin{figure}[h]
\centering
\includegraphics[width=8.5cm]{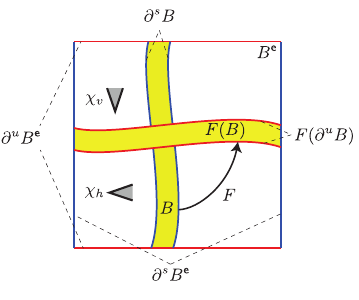}
\caption {A hyperbolic transformation.}\end{figure}
\begin{remark}  Note that    $F(\partial^s B) = \partial^s F(B)\subset \partial^s B^\se$ and $F^{-1}(\partial^u F(B))= \partial ^u B \subset \partial^u B^\se$.\end{remark} 

More generally: 
\begin{definition} \label{def__piece}
A \emph{transformation} is a  $C^2$-diffeomorphism $G$ from a sub-box $B$ onto its image in $B^\se$ such that:
\begin{enumerate}
\item   $G( B)$ is a horizontal box.
\item For every $z\in B$,
every non-zero vector in the complement of $\chi_v$  is sent into $\chi_h$ by $D_zG$. 
\end{enumerate}
\end{definition}
A particular kind of transformations is:
\begin{definition} \label{defpieceexp}
An \emph{expanding transformation} $ G: B\to B^\se $ is a transformation such that:
\begin{enumerate}
\item  the image $G(B)$ contains $B$ and an iterate of $G^{-1}$ is contracting. In particular $G$ displays a source $\Omega$. 
\item  the strong unstable manifold $W^{uu}(\Omega, G)$ of $\Omega$ is a horizontal curve included in  $G(B\setminus  \partial^u B)$. 
\end{enumerate}
\end{definition}

    \subsection{Composition}
   Given two  transformations $F_1: B_1\to B^\se$ and $F_2: B_2\to B^\se$ we can consider the composition $F_2\circ F_1$ whose definition domain $F_1^{-1}(B_2)\cap B_1$ might be empty. In this subsection we study conditions which imply that this domain is  not only non-empty but moreover equal to a vertical box (or a subbox), such as the following:  
   
    \begin{proposition}[{\cite[\textsection 3.2.1]{PY01}}] \label{prop_compo_star} If $F_1$ and $F_2$ are hyperbolic transformations, then their composition $F_2\circ F_1$ is  a  hyperbolic transformation. In particular the domain of $F_2\circ F_1$ is a vertical box and its range is a horizontal box.
\end{proposition}

\begin{proposition}\label{prop_compo_star_mixed}  
If $F_1$ and $F_2$ are  transformations such that the domain $B_2$ of $F_2$  is a  vertical box,  then $F_3=F_2\circ F_1$ is a   transformation.\end{proposition}
\begin{proof}  Let  $B_1$ be the domain of $F_1$.
We first show that  $B_3 :=B_1 \cap F_1^{-1} (B_2)$ is a sub-box and that its image by $F_3$ is a horizontal box.  As $F_1(B_1)$ is a horizontal box, it is foliated by a family of horizontal curves $(\gamma_t)_{t\in I}$. As $B_2$ is a vertical box, each of these curve $\gamma_t$ intersects $B_2$ at a segment $\beta_t\Subset \gamma_t$.  
Then by projective hyperbolicity of $F_2$, the curve $F_2(\beta_t)$ is horizontal and the union $\bigcup_t F_2(\beta_t)$ is a horizontal box.  Note that $B_3= \bigcup_t F^{-1}_{1}(\beta_t)$ and $F_3(B_3)= \bigcup_t F_2(\beta_t)$. Thus $F_3(B_3)$ is a horizontal box. 
Also $B_3$ is a compact subset diffeomorphic to a square, which is bounded by $\partial ^u B_3:= F^{-1}_1(\beta_{-1})\cup  F^{-1}_1(\beta_1)$ and     $\partial ^s B_3:= \bigcup_t F^{-1}_1(\partial \beta_t)$. As    $\bigcup_t  \partial \beta_t\subset \partial ^s B_2$ has its tangent space in $\chi_v$, so does  $\partial ^s B_3$ as $F_1$ is a transformation. 
Finally the cone conditions for $F_3$ follow  from those of  $F_1$ and $ F_2$.
\end{proof} 
Note that this proof also gives:

   \begin{proposition}\label{prop_compo_star_mixed2} 
 If $F_1$ and $F_2$ are transformations whose domains $B_1$ and $B_2$ satisfy that $F_1(B_1)$ intersects   $B_2$ but not $\partial^u B_2$,   then $F_3=F_2\circ F_1$ is a  transformation.\end{proposition}

  \begin{proposition}\label{prop_compo_star_exp}  Let $ G $ be an expanding transformation. Then for every $n\ge 1$, the iterate $  G^n $ is an expanding transformation.
    \end{proposition}
    \begin{proof} Let $B$ be the domain of $G$.  We first show that $B_n  := G^{-n+1}(B)$ is a sub-box. Since $G^{-1}(B) \subset B \subset B^\se$, the set $B_n$ is a subset of $B$, and hence of $B^\se$. Also the set $B_n$ is diffeomorphic to $B$ (via the map $G^{n-1}$) and hence to $B^\se$. Finally, the boundary  $\partial B_n$ is the union of the pair of $C^1$-curves $G^{-n+1} (\partial^s B)$ with tangent space in $\chi_v$   (by   \cref{def__piece}.(2)), and the pair of $C^1$-curves $G^{-n+1} (\partial^u B)$.
 
 On the other hand, observe that the range of $G^n$ is equal to the range of $G$ and so is a horizontal box. This implies that the projectively hyperbolic source $\Omega$ of $G$, which is also a  source for $G^n$, satisfies  that $W^{uu}(\Omega; G)=W^{uu}(\Omega; G^n)$ is a horizontal curve.  Finally note that as an iterate of $G^{-1}$ is contracting, so does an iterate of $G^{-n}$, and that  the cone condition for $G$ immediately implies by finite iteration the one for $ G^n$.
\end{proof} 
 \subsection{Systems of   transformations} 
 A system of  transformations $F^\sA= (F^\sa)_{\sa\in \sA}$ is a family of transformations which is  indexed by a finite set $\sA$ of symbols.
  We define:
\begin{itemize}
\item   the set $\sA^* := \sA^{(\N)}$  of  \emph{finite words} in the alphabet $\sA$, and for $\sw:= \sa_1\cdots \sa_k\in \sA^*$, we put:
\[ F^\sw := F^{\sa_k}\circ \cdots \circ F^{\sa_1}  \; , \]
and let $B^\sw$ be the domain of $F^\sw$. This domain might be empty.
\end{itemize}
Now assume that $F^\sA$ is formed only by hyperbolic transformations. Then by \cref{prop_compo_star}, $F^\sw$ is a hyperbolic transformation and $B^\sw$ is a vertical box. Also we can define:
\begin{itemize}
\item   the set  $\avv \sA:=  \sA^{\N}$.  For $\ss=(\sa_i)_{i\ge 0}\in \avv \sA$, let:
\[W^\ss:=\bigcap_{i\ge 0} B^{\sa_0\cdots \sa_i}\; , \]
\item the set  $\arr \sA$  of sequences $\su:=(\sa_i)_{i<0}\in \sA^{\Z_{<0}}$. For $\su=(\sa_i)_{i<0}\in \arr \sA$, let:
\[W^\su:=\bigcap_{i> 0} F^{\sa_{-i}\cdots \sa_{-1}}(B^{\sa_{-i}\cdots \sa_{-1}})\, , \]
\item the limit set: 
\[ \Lambda:=\bigcup_{
(\su,\ss)\in \arr \sA\times \avv \sA 
} W^\su\cap W^\ss \, . \]
\end{itemize} 
 
\subsection{Disjoint union of transformations}
Let $F^\sA= (F^\sa)_{\sa\in \sA}$ be a system of  transformations such that the domains $(B^\sa)_{\sa\in \sA}$ are all disjoint. Then we can define the \emph{disjoint union} as the local $C^2$-diffeomorphism:
\[ \sqcup_\sA F^\sa:= z\in \bigsqcup_{\sa\in \sA} B^\sa\mapsto F^\sa(z)\in B^\se\; .\]
If all the $F^\sa$ are hyperbolic, then we say that $\sqcup_\sA F^\sa$ is  a  \emph{horseshoe}.
We recall that a hyperbolic basic set  is a hyperbolic compact set which is transitive and locally maximal.\index{Hyperbolic basic set} The following are immediate:
\begin{proposition} \label{horseshoeHp} \index{$\Lambda$} The limit set $\Lambda$ of $ F^\sA$ is  a hyperbolic basic set for $\sqcup_\sA F^\sa$.
\end{proposition}
\begin{proposition} \label{stablemanifold} 
For every $\su \in\arr \sA$, the set $W^\su $  is a horizontal curve equal to a  local unstable manifold of a point in  $\Lambda$.
For every $\ss \in\avv \sA$, the set $W^\ss $  is a  vertical curve equal to  
a local stable manifold of a point in   $\Lambda$.
\end{proposition} 
\subsection{Families} 
Let $\cP$ be a manifold. We would like to define the notion of $C^r$-families of transformations $F_\cP:=(F_p)_{p\in \cP}$. Basically this means that the derivatives  $\partial_x^i\partial_y^j\partial_p^kF_p$ are well defined and continuous for every $i+j+k\le r$. Yet we would like to allow the domain $B_p$ of the map $F_p$ to vary with $p$. This leads to the following:
\begin{definition}A family    $F _\cP:=(F_p)_{p\in \cP}$ of  transformations $F _p : z\in   B _p \mapsto  F _p(z)$  is of class $C^r$, $r\ge 1$, if the following subset of $\R^2\times\R^2\times \cP$ is a $C^r$-submanifold with corner:
\[ \{ (z,z', p)\in \R^2\times\R^2\times \cP: z\in    B _p,\;  z'=  F _p(z) , \; p\in \cP\}\; .\] 
Similarly a family of systems $F^\sA_\cP:=(F^\sA_p)_{p\in \cP}$   of  transformations   is of class $C^r$, $r\ge 1$,  if each family   $F^\sa_\cP:=(F^\sa_p)_{p\in \cP}$ among $\sa\in \sA$ is of class  $C^r$. If the domains of the systems are disjoint for every $p$, then this forms a family of systems $\sqcup_\sA F^\sa_\cP:=(\sqcup_\sA F^\sa_p)_{p\in \cP}$. 
\end{definition}

A family  $z_\cP= (z_p)_{p\in \cP}$  is of class $C^r$ if the derivatives $\partial_p ^j z_p$ are  well defined and continuous for every $j\le r$ and $p\in \cP$. We can see $z_\cP$ as an element of $C^r(\cP, \R^2)$. 
If given  a $C^r$-family  $F^\sA_\cP$, the point $z_p$ belongs to the domain of $F_p$ for every $p$, then we observe that $F_\cP\circ z_\cP:= (F_p \circ  z_p)_{p\in \cP}$ is a $C^r$-family. 

For $p_o\in \cP$, the \emph{$C^r$-jet space} $\cJ^r_{p_o}  \R^2$ is   the quotient of $C^r(\cP, \R^2)$ with the space of functions whose  $r$-first derivatives vanish at $p_o$. We denote by $\cJ^r_{p_o} B^\sa_\cP$  the quotient of family of points belonging to the domain of $F_p$ for every $p$. The map $F_\cP: z_\cP\mapsto F_\cP\circ z_\cP$ passes to the quotient and defines a map:
\[
 \cJ^r_{p_o} F_\cP:= \cJ^r_{p_o} z_\cP\in \cJ^r_{p_o} B^\sa_\cP\mapsto \cJ^r_{p_o} (F_\cP \circ z_\cP)\in \cJ^r_{p_o} \R^2 \; .
\]
Note that  a priori this map is only  of class $C^0$. However, $ \cJ^r_{p_o} F_\cP$ of class $C^k $ if $F_\cP$ is of  class $C^{r+k}$. 
\subsection{Blender and parablender}

\begin{definition}A system $F^\sA$ of hyperbolic transformations or a  horseshoe  $\bigsqcup_\sA F^\sa$ is a \emph{blender}   if there exists a non-empty open subset  $U\subset B^\se$  such that:
\[ \bigcup_\sA F^\sa ( U\cap B^\sa )\supset cl(U)\; .\]
Then  $U$ is called an \emph{activation domain}. 
\end{definition}
\begin{remark}By definition, a disjoint union $F= \bigsqcup_\sA F^\sa$ of hyperbolic transformations is a blender iff there is a nonempty open subset $U$ of its definition domain such that $F(U)\supset cl(U)$. \end{remark} 
It will be easier to work with inverse maps. Then we have the following criterium:

\begin{proposition}\label{blender criterium}  A system $F^\sA$  of hyperbolic transformations is a blender if 
 there exists  a family of non-empty open subsets $( V^\sa)_{\sa \in \sA}$  
 of the range of each $  F^\sa$ such that:
 \[   \bigcup_{\sa\in \sA} (F^{\sa})^{-1} (cl(V^\sa)) \subset \bigcup_{\sa\in \sA} V^\sa\; .\]
\end{proposition}
\begin{proof}Let $U^\sa:= (F^\sa)^{-1} (V^\sa) $ and put $U:= \bigcup_{\sa\in \sA} U^\sa$.  Then:
\[\bigcup_\sA F^\sa ( U\cap B^\sa )\supset   \bigcup_{\sa\in \sA} V^\sa \supset \bigcup_{\sa\in \sA} (F^{\sa})^{-1} (cl(V^\sa))\supset  \bigcup_{\sa\in \sA} cl(U^\sa) = cl(U)\; .\]\end{proof}

Basically a $C^r$-parablender is a blender for the action of families of hyperbolic transformations on the space of $r$-jets. Before stating this  rigorously, observe that given a family $F^\sa_\cP$ of hyperbolic transformations and $p_o\in \cP$, the definition domain 
$\cJ^r_{p_o}B^\sa_\cP$ is the subset of jets $\sum_{|i|\le r} ^ra_i (p-p_o)^i $ of $\cJ^r_{p_o}\R^2$
such that $a_o$ belongs to the domain $B^\sa_{p_o}$ of $F^\sA_{p_o} $.  

\begin{definition}
Let $F^\sA_\cP:=(F^\sA_p)_{p\in \cP}$ be a $C^r$-family of systems  of hyperbolic transformations and let $p_o\in \cP$. 
The family $F^\sA_\cP$  is a \emph{$C^r$-parablender} at $p_o\in \cP$,  if there exists a bounded non-empty  open subset  $\hat U \subset \cJ^r_{p_o} \R^2$ such that:
\[ \bigcup_{\sa\in \sA} \cJ^r_{p_o}F^\sa_\cP \left(\hat U \cap \cJ^r_{p_o} B^\sa_\cP
\right)\supset cl(\hat U)\; .\]
Then  $\hat U$ is called an \emph{activation domain}. 
\end{definition}
We obtain similarly:
\begin{proposition}\label{Cr parablender criterium}Let $F^\sA_\cP:=(F^\sA_p)_{p\in \cP}$ be a $C^r$-family of systems  of hyperbolic transformations.
Then it is a $C^r$-parablender at $p_o\in \cP$ if there exists a family of non-empty open subsets $(\hat V^\sa)_{\sa \in \sA}$ of
the range of each $\cJ^r_{p_o}  F^\sa_\cP$  such that:
\[   \bigcup_{\sa\in \sA} (\cJ^r_{p_o}F^{\sa})^{-1} (cl(\hat V^\sa)) \subset \bigcup_{\sa\in \sA} \hat V^\sa\; .\]
\end{proposition}

\subsection{Heterocycle and $C^r$-paraheterocycle}
The main theorem will be proved by showing the prevalence of  $C^r$-paraheterocycles among families which display some heterocycles. Let us precise these notions. 
 \begin{definition}  A system of   transformations   $F^\sA$ displays a \emph{heterocycle} if there exist $\sA_o \subset \sA $ and $\sd\in \sA$ such that 
\begin{enumerate} 
\item $F^\sd$ is an expanding transformation,
\item $F^{\sA_o}$ is formed by hyperbolic transformations and is a blender whose activation domain contains the source of $F^\sd$. 
\end{enumerate} 
\end{definition} 

\begin{definition}  For $r\ge 1$, a $C^r$-family of systems of   transformations  $F_\cP=(F_p)_{p\in \cP}$ displays a $C^r$-\emph{paraheterocycle} at $p_o\in \cP$  if there exist $\sA_o \subset \sA $ and $\sd\in \sA$ such that 
\begin{enumerate} 
\item $F^\sd_{p_o}$ is an expanding transformation,
\item $F^{\sA_o}_\cP$ is formed by hyperbolic transformations and is a $C^r$-parablender whose activation domain contains the $C^r$-jet at $p_o$ of the source of $F^\sd_p$. 
\end{enumerate} 
\end{definition}

\subsection{Renormalization of systems}\label{sectionrenormalization}

Given a system $F^\sA$  formed by transformations $F^\sa$ (which will be in practical either hyperbolic or expanding), a \emph{renormalization} is the data of a finite subset of words $\sB\subset \sA^*$ and an affine map $H:B^\se\hookrightarrow B^\se$ such that a restriction $\cR F^\sb$ of  $H^{-1} \circ F^\sb\circ H$ is a transformation for every $b\in \sB$.  Now assume that $\cR F^\sb$ is hyperbolic for every $b\in \sB$ and that $F^\sa$ is hyperbolic for every $\sa$ in a subset $\sA_o$ of $\sA$.  Then $\cR F^\sB$ ``induces'' a hyperbolic subset for $F^\sA$ which might be ``homoclinically related'' to that of $F^{\sA_o}$. Let us precise these notions. Let:
\[\tilde F^\sA: ((\sa_i)_{i< 0}, z)\in  \bigcup_{(\sa_i)_{i\le 0} \in \arr  \sA\times \sA} \{(\sa_i)_{i< 0}\}\times B^{\sa_o} \mapsto ((\sa_{i+1})_{i<0}, F^{\sa_o}(z))\in  \arr  \sA \times B^\se \; .\]
 A \emph{hyperbolic set}  $\tilde \Lambda $  of $\tilde F^\sA$ is an invariant compact subset such that there exist $N\ge 1$  and a splitting $E^s\oplus E^u(\tilde z)$ of $\R^2$ depending continuously on $\tilde z= ( (\sa_i)_i, z) \in  \tilde \Lambda$, which is $D\tilde F^\sA$-equivariant and  resp. contracted and expanded by the    iterate $D_{z} F^{\sa_o\cdots \sa_N}$:  
\[
\|D_{z} F^{\sa_o\cdots \sa_N}|E^s(\tilde z)\|<1/2\qand \|D_{z} F^{\sa_o\cdots \sa_N}|E^u(\tilde z)\|>2\; .
\]
For instance the hyperbolic set $\Lambda$ of $F^{\sA_o}$  is by definition the projection of a hyperbolic compact subset $\tilde \Lambda$ of $\tilde F^{\sA_o}$. The hyperbolic set  $\tilde \Lambda$  is said \emph{induced} by $F^\sA$. 

Also if $\cR F^\sb$ is hyperbolic for every $b\in \sB$, then we can consider the hyperbolic set $\widetilde {\cR \Lambda}$ of $\widetilde {\cR F^\sB}$. Then with $M\ge 1$ the maximal length of the words in $\sB$, we define  $\tilde \Lambda'$ as the union of the $M$ first iterates under $\tilde F^\sA$ of $\tilde H(\widetilde {\cR \Lambda})$, where $\tilde H: ((\sa_i)_i, z)\mapsto ((\sa_i)_i, H(z))$. We notice that it is a hyperbolic set of $\tilde F^\sA$; it is said \emph{induced} by $\cR F^\sB$.

Given a hyperbolic set $\tilde \Lambda$ of $\tilde F^\sA$, one easily shows that the points of $\tilde \Lambda$ display stable and unstable local manifolds.
We say that two hyperbolic compact subsets $\tilde \Lambda_1$ and $\tilde \Lambda_2$ of $\tilde F^\sA$ are \emph{homoclinically related} if the unstable manifold of a point of $\tilde \Lambda_1$ intersects transversally the stable manifold of $\tilde \Lambda_2$ and vice-versa. 

Beside its generality, the  advantage of the formalism of systems for the renormalization is that we do not need to work with disjoint domains for the renormalized maps. This will be very useful.

 \subsection{Implicit representations and distorsion bounds}\label{sect: Implicit representations and initial bounds}
  In the following, we will use the formalism of implicit representations. It was introduced by Palis and Yoccoz in \cite{PY01} and \cite{PY09} in order to get bounds on the iterations of hyperbolic transformations\footnote{They call such maps affine-like maps.}. In fact, this formalism goes back to the generating functions and the Shilnikov cross coordinates, appeared in the work of Shilnikov \cite{Sh67} and his school \cite{GST08}. 
\begin{proposition}\label{ALacpara} Let $F: B\to B^\se$ be a hyperbolic transformation. Then, there are functions $\cX_0$ and $\cY_1$ in $C^2(I^2,I)$ satisfying for every $(x_0,y_0)\in B $ and $(x_1,y_1)\in F(B)$:
\begin{equation}\tag{$\cal A$} F(x_0,y_0)= (x_1, y_1) \Leftrightarrow\left\{
\begin{array}{cc}
x_0 =&\cX_0(x_1, y_0)\\
y_{1}=& \cY_1(x_1, y_0)\\
\end{array}\right. \end{equation}
\end{proposition}
\begin{proof}
Let $ (x_0,y_0)\in B $ and $(x_1,y_1)\in F(B)$. By Property~\emph{(1)}  of \cref{defpiece}, the image by $F$ of $\{y=y_0\}\cap B$ is the graph of a function $x\in I \mapsto \cY_1(x,y_0)\in I$. Likewise, by Property~\emph{(2)} of \cref{defpiece}, the image by $F^{-1}$ of $\{x=x_1\}\cap F(B)$ is the transpose of the graph of a function $y\in I \mapsto \cX_0(x_1,y)\in I$.
We notice that the functions $(x_1,y_0)\mapsto \cX_0(x_1,y_0)$ and $(x_1,y_0)\mapsto \cY_1(x_1,y_0)$ are of class $C^2$. Observe also that by construction, $F(x_0,y_0)= (x_1,y_1)$ iff the intersection point
$\{(x_1,\cY_1(x_1,y_0))\}= \mathrm{Graph}\, \cY_1(\cdot ,y_0)\cap \{x=x_1\}$ is the image by $F$ of
$\{(\cX_0(x_1,y_0),y_0)\}= \, ^t\! \mathrm{Graph}\, \cX_0(x_1,\cdot)\cap \{y=y_0\}$.
\end{proof}
\begin{definition} The pair $(\cX_0,\cY_1)$  which satisfies $(\cal A)$ for a transformation $F$ is called the \emph{implicit representation} of $ F $. \index{Implicit representation}
\end{definition}
  
 \begin{proposition}\label{exitence AL}  If  a  transformation $ G $  has a domain $B$ which is a vertical  box, then $ G $ displays an implicit   representation.\end{proposition}
\begin{proof}
Let  $y_0,  x_1  \in  I$. Since $B$ is a vertical  box, $\{y=y_0\} \cap B$ is a horizontal segment with endpoints in $\partial^s B$. Then, by properties (1) and (2) of \cref{def__piece}, the image by $G$ of $\{y=y_0\} \cap B$ is a horizontal\  curve included in $B^\se$ with endpoints in $\partial^s B^\se$, and thus the graph of a function $x \in I \mapsto \cY_1(x,y_0) \in I$. Then the preimage by $G$ of $(x_1,\cY_1(x_1,y_0))$ is a point of the form $(\cX_0(x_1,y_0),y_0)$.
\end{proof}

 \begin{proposition}\label{CS hyperbolicity}  If   a  transformation $G$ displays  an implicit representation $(\cX, \cY)$ satisfying:
 \[ \max_{  I^2} (|\partial_x \cX|+|\partial_y \cX|)<1\qand  \max_{  I^2} (|\partial_x \cY|+|\partial_y \cY|)<1\; .\]
and has a domain equal to a vertical box,  then $G$ is a hyperbolic transformation. 
  \end{proposition}
    \begin{proof}By assumptions,  $G$ is a $C^2$-diffeomorphism from a vertical box  $B$ onto a horizontal box  (since $G$ is a   transformation). It remains only to check that $G$ satisfies properties (1) and (2) of \cref{defpiece}. 
Let us consider  $(x_0,y_0) \in B$ sent by $G$ to  $(x_1,y_1)$ and  a  non-zero vector $(u_0,v_0) $ in the complement of $\chi_v$ sent by $D_{(x_0,y_0)} G$ to  $(u_1,v_1)$. We have:
\[x_0= \cX(x_1,y_0)\qand y_1= \cY(x_1,y_0)\; ,\]
\[   u_0 = \partial_x \cX (x_1,y_0) \cdot u_1 +  \partial_y \cX (x_1,y_0) \cdot v_0 \qand   v_1 = \partial_x \cY (x_1,y_0) \cdot u_1 +  \partial_y \cY (x_1,y_0)   \cdot v_0 \, . \]
As  $\max ( |\partial_x \cX| + |\partial_y \cX|) < 1$ and since $|u_0| \ge |v_0|$, we obtain:
\[  | \partial_x \cX (x_1,y_0)  | \cdot |u_1| \ge |u_0|- |\partial_y \cX (x_1,y_0) |\cdot |v_0|\ge   (1 -   |\partial_y \cX (x_1,y_0)|  ) |u_0|>  | \partial_x \cX (x_1,y_0)  | \cdot |u_0|\]
and so $ |u_1|> |u_0|$. Also as $\max ( |\partial_x \cY| + |\partial_y \cY|) < 1$ and $|v_0|\le |u_0|< |u_1|$,   we also obtain:
\[ |v_1| \le | \partial_x \cY (x_1,y_0) | \cdot  |u_1| + | \partial_y \cY (x_1,y_0) |   \cdot  |v_0| \le (| \partial_x \cY (x_1,y_0) |  + | \partial_y \cY (x_1,y_0) | )    \cdot  |u_1| < |u_1|  \, .  \]
Thus property (1) of \cref{defpiece} is satisfied. Property (2) can be shown similarly. 
\end{proof}

The following distortion was introduced in \cite[Page 19]{PY09}.
\begin{definition} \label{defdist}
\index{Distortion {$\mathscr{D}(Y,F)$}}
The \emph{distortion} {$\mathscr{D}( F)$} of a hyperbolic transformation $ F $ with implicit representation $(\cX, \cY)$ is the maximum absolute value attained on $I^{2}$ by the six following functions: 
$$\partial_x \log |\partial_x \cX|,\quad \partial_y \log |\partial_x \cX|, \quad \partial_x \log |\partial_y \cY|,\quad \partial_y \log |\partial_y \cY|, \quad \partial^{2}_{y } \cX, \quad \partial^{2}_{x } \cY \; .$$
\end{definition}
Let us recall:
\begin{theorem}[{\cite[({\bf MP6}), Page 21]{PY09}}]\label{PY01 cor 3.4} Let $F^\sA$ be a finite family of hyperbolic transformations. Then there exists $\cD>0$ such that for every $\sw\in \sA^*$ it holds 
\[ {\mathscr{D}( F^\sw )} \le \cD\; .\]
\end{theorem}

For every $\sw\in   \sA^*$, let $(\cX^\sw,\cY^\sw)$ denote the implicit representation of $(B^{\sw},F^{\sw})$.

\begin{corollary}\label{PY01 cor 3.4coro} 
\index{Distortion  bounds {$\mathscr{D}$} and {$\mathscr{B}$} }
With 
  {${\mathscr{B}}:=\exp(2\sqrt 2\mathscr{D} )$},   for any $\sw\in \sA^*$ and $(x,y)$, $(x',y') \in I^2$,
   it holds:
\[   |\partial_x \cX^{\sw}(x,y)|\le \mathscr{B}\cdot    |\partial_x \cX^{\sw}(x',y')|
  \qand  |\partial_y \cY^{\sw}(x,y)|\le \mathscr{B}\cdot    |\partial_y \cY^{\sw}(x',y')|\;  . \] 
\end{corollary}
\begin{proof} By \cref{PY01 cor 3.4}, there exists $\mathscr{D} >0$ such that for every $\sw\in \sA^*$, it holds:
\[|D\log |\partial_x \cX^\sw||\le \mathscr{D}\qand |D\log |\partial_y \cY^\sw||\le \mathscr{D}.\] 
An integration along the segment between $(x,y)$ and $(x',y')$, which are at distance at most $2\sqrt 2$, gives then the desired result. 
\end{proof}

The following will be useful for the proof of the main theorem. 
\begin{lemma}  \label{DefC}
Let $F^\sA $ be a finite family of hyperbolic transformations. Then there exists $C>0$ such that for any $\sw\in \sA^*$ and $\sa\in \sA$, it holds $\min |\partial_y \cY^{\sa\cdot \sw } | >C\cdot \max   |\partial_y \cY^{\sw  } | $. 
\end{lemma} 
\begin{proof} Let $(x_0,y_0) \in B^{\sa\cdot\sw  }$ be sent by $ F^\sw$ to $(x_1,y_1)$ and then to  $(x_2,y_2)$ by $F^\sw$: 
\[ (x_2,y_2) = F^\sw(x_1,y_1) = F^{\sa\cdot\sw   }(x_0,y_0) \, .\]
By \cite[Ap. A, (A.8), P195]{PY09},  
 we have
the following formula:
\begin{multline}  \label{deriveecYcompo}
  \partial_y   \cY^{\sa\cdot \sw   } (x_2,y_0) =  \partial_y   \cY^\sa (x_1,y_0)  \cdot  \partial_y   \cY^\sw (x_2,y_1) \cdot \Delta^{-1} \,  ,\\   \text{ where } \Delta  = 1  - \partial_y  \cX^\sw (x_2,y_1)  \cdot \partial_x  \cY^\sa (x_1,y_0) \, .
  \end{multline}
  The function $\Delta$ is a composition of $C^1$-functions on compact sets, and so is bounded by a certain constant $M$.  Also the preimage by $D_{(x_0,y_0)} F^\sa$ of the vector $(0,1)$ has $y$-coordinate $1/  \partial_y \cY^\sa (x_1,y_0)$. In particular,  
   $| \partial_y \cY^\sa|$ does not vanish and so by compactness,  it is bounded from below by some $C'>0$.  Then we deduce the lemma from \cref{deriveecYcompo} with $C=C'/M$. 
\end{proof}

 \section{Deduction of the main theorems from a general one}\label{sec:maintecharchi}
In this section, we prove the main Theorems \ref{thmA}, \ref{thmC} and \ref{thmB} by introducing the general  \cref{maintech},   whose proof will occupy the remaining other sections. Let $\infty\ge r\ge 2$.

\begin{definition} Let $F^\sa$ be a $C^r$-transformation. A  $C^r$-\emph{unfolding} of $F^\sa$   is a $C^r$-parameter family  $(F^\sa_t)_{t\in \cT}$ where $\cT$ is a closed unit ball of an Euclidean space such that $F_0^\sa=  F^\sa$.
A $C^r$-\emph{unfolding}  $F^\sA_\cT$ of a  system of transformations $F^\sA$ is a system of the unfoldings $F^\sa_\cT$ of the transformations $F^\sa$ for $\sa\in \sA$. 
  A $C^r$-\emph{unfolding}  $\sqcup_\sA F^\sa_\cT$ of  a disjoint union of    transformations $\sqcup_\sA F^\sa $ is a disjoint union of 
families $\sqcup_\sA F^\sa_\cT$ such that $F^\sA_\cT$ is an  unfolding  of   $F^\sA$. 
\end{definition}
 Let $\cP$ be a compact manifold (possibly with corner).  
\begin{definition}\label{def:coinftyunfol}  A  $C^r$-\emph{unfolding} of a $C^r$-family  $F^\sA_\cP$ (resp.  $\sqcup_{\sA} F^\sa_\cP$)    is a $C^r$-parameter family  $F^\sA_{\cP\times \cT}$  (resp.   $\sqcup_{\sA} F^\sa_{\cP\times \cT}$)  
  where $\cT$ is a closed unit ball of an Euclidean space such that $F^\sa_{p,0}=  F^\sa_p$ for every $p \in \cP$ and $\sa\in \sA$. 
The unfolding   is of \emph{class $C_o^r$}    if  $ \partial^k_p \partial^\ell _x F^\sa_{p,t}= \partial^k_p \partial^\ell _x F^\sa_{p,0} $ for any $p\in \partial \cP$,   $t\in \cT$, $0\le k+\ell\le r$ and $\sa\in \sA$.  
\end{definition}

 \begin{theorem}[General]\label{maintech}  Let   $F_\cP=(F_p)_{p\in \cP}$ be a $C^{\infty}$-family of disjoint unions  of   transformations $F_p= \bigsqcup_\sA F_p^\sa$ such that $\sA=\sA_o\sqcup \{\sd_o\}$ and 
  for every $p\in \cP$:
\begin{enumerate}[$(P_1)$] 
\item The transformation $F^{\sd_o}_p$ is  expanding, with range   $B^\se$, and  there are $1< \lambda_p< \Lambda_p$ such that:
 \[F^{\sd_o}_p := (x,y)\in B^{\sd_o}_p \mapsto (\Lambda_p \cdot  x,- \lambda_p\cdot   y )\in B^\se\qand 
\Lambda_p\notin \{ \lambda_p^k : k\ge 1\}
 \; .\]
\item There is a splitting $\sA_o=\sA_\alpha\sqcup \sA_\beta$ and an open neighborhood $U$ of 0 such that for each $j \in \{\alpha, \beta\}$, the system $F^{\sA_j}_p$ is a blender with activation domain $U$:
\[ \bigcup_{\sA_j} F_p^\sa ( U\cap B^\sa )\supset cl(U)\; , \quad \forall j \in \{\alpha, \beta\}\; .\]
\end{enumerate}
 Then for every $1\le r<\infty$, there exists a  $C^{\infty}_o$-unfolding $F_{\cP\times \cT} $ of $F_\cP$ such that for a.e. $s_o=(p_o,t_o)\in \cP\times \cT$, 
   there is  a family of renormalizations $(\cR  F_{p, t_o})_p$ parametrized by a neighborhood of $p_o$ and induced by a family of rescaling coordinates $(H_p)_p$ such that :
 \begin{enumerate}[(a)]
 \item The family    $(\cR F_{p,t_o})_{p}$ displays a $C^r$-parablender at $p_o$ whose activation domain 
 contains the $C^r$-jet  $\cJ^r_{p_o}  (H^{-1} _p( \Omega_p))_p$ of a source $\Omega_p\neq0 $  of $F_{p,t_o}$. 
 \item The hyperbolic set induced by $(\cR F_{p,t_o})_{p}$ is  homoclinically related to the horseshoe of $ F^{\sA_o}_{p,t_o}$.
 \end{enumerate}
 \end{theorem}
\begin{proof}[Sketch and plan of  proof] The proof uses the  phenomenon  described in \cref{sec:sketch}. 

To create parablenders, we will need an expanding transformation whose source is projectively hyperbolic with central multiplier close to $-1$ when $r$ is large.
The proof of the creation of this source will occupy \cref{sec:small multi}. It is based on the phenomenon described in \cref{pheno:source}: we consider infinitely many configurations of iterations of the system  and we show the prevalence of 
a configuration defining an expanding transformation  using the Lebesgue density theorem during an unfolding. 

In \cref{sec:C1parahetero}, we  will construct one $C^1$-parablender from two blenders and a projective source of center multiplier close to $-1$.
As in the toy model in \cref{proof:toy}, the proof pushes forward  the same phenomenon. 
We consider infinitely many configurations  and using the Lebesgue density theorem during an unfolding, we show  the prevalence of a good configuration: one implying the desired renormalization.
  Actually in \cref{sec:C1parahetero}, we will treat the simplest case where $\dim \cP=1$. 

This construction will be generalized in \cref{sec:Crparahetero}, where we will  construct one $C^{k+1}$-parablender from several $C^k$-parablenders and a projective source of center multiplier close to $-1$. 

There are several new difficulties compared to the toy model. One regards the analytical estimates, which will use the formalism of implicit representations and in particular  the Appendices' bounds. Another is the geometry: we will have to compose maps which are defined on boxes, and extract  (renormalized) definition domains which are subboxes. It will be indeed useful to keep working in the formalism of boxes and transformations  after renormalization to perform the perturbation. 
Indeed, compared to the toy model there is an extra difficulty: we do not have an arbitrarily large number of blenders, but only two.  Yet these two blenders display a common activation domain, so we will see  
 in \cref{sec:maintech} that  by looking at $N^{th}$ iterates of these blenders we can extract $2^N$ blenders with  disjoint definition domains.  Hence these blenders can be unfolded independently. Yet, we will need actually to unfold 
 renormalized blenders (which are defined by renormalized iterates involving compositions of both contracting and expanding transformations), hence we will need to play with our geometric-combinatorial formalism  to define and implement the loci of the unfoldings.  
\end{proof} 
In the next subsections we show that   \cref{maintech}  implies Theorems  \ref{thmA}, \ref{thmC} and \ref{thmB}.

\subsection{Proof that  \cref{maintech} implies Theorems  \ref{thmA}  and \ref{thmC} }\label{proof_thm_A}
\begin{figure}[h]
\centering
\includegraphics[width=8.5cm]{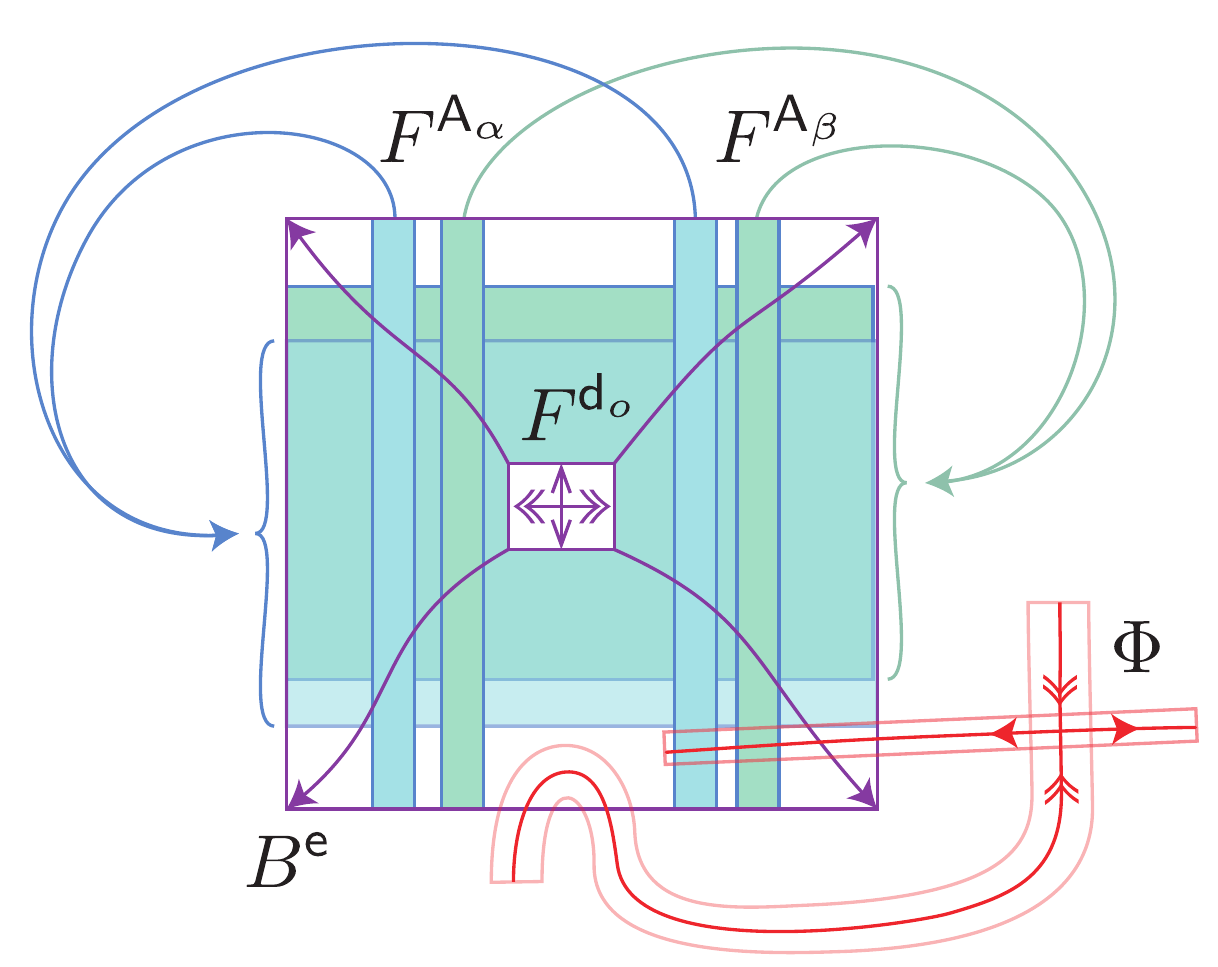}
\caption {Set up for \cref{thmA}}\label{setup}\end{figure} 
 We consider a local diffeomorphism $G$  as depicted in \cref{setup}, which is defined on a finite union  of  disjoint topological (smooth) filled squares and  equal to the disjoint union of 
 maps $G=F\sqcup \Phi$ such that $F= \bigsqcup_\sA F^\sa$ with $\sA= \sA_o\sqcup \{\sd_o\}$ satisfies properties $(P_1)$ and $(P_2)$ of \cref{maintech} and $\Phi$ satisfies:
\begin{enumerate}[$(P_3)$]
\item  The map $\Phi$ displays a saddle fixed point $Q$, which is area contracting, whose unstable manifold intersects transversally the stable manifold of $\sqcup_{\sA_o}F^{\sa}$ and whose stable manifold displays a quadratic tangency with the strong unstable foliation of the source of $F^{\sd_o}$. 
\end{enumerate} 
Such maps have been studied \cite{Be17,BCP22}, they actually appear nearby the bicycle configuration, where ``affine-like" blenders appear. The maps satisfying  $(P_1)$, $(P_2)$ and $(P_3)$  can be extended to an endomorphism on any surface $M$. If the surface has Euler characteristic 0, this extension can be chosen locally invertible \cite{Be16,Be17,BCP22}.  We still denote  by $G\in C^\infty(M,M)$ this extension.    

Let $\cP$ be a compact manifold with corner. The following asserts that modulo a coordinate change, conditions $(P_1)$, $(P_2)$ and $(P_3)$ are $C^2$-open. 
\begin{lemma}\label{renormalization0}  
There exists a $C^2$-open neighborhood $ \cU^2$ of $G$ such that  every $\tilde G\in \cU^2$ is conjugate to a map $\cR_o \tilde G$ satisfying $(P_1)$, $(P_2)$ and $(P_3)$. Moreover,   for every $C^\infty$- family $(G_p)_{p\in \cP}$ of $C^\infty$-maps $G_p\in \cU^2$,  the map  $\cR_o \tilde G_p$ is conjugate to a restriction of $G_p$ via a conjugacy  depending $C^\infty$ on~$p$.  
\end{lemma}
\begin{proof} Let $G= \sqcup_\sA F^\sA\sqcup \Phi$ be a $C^\infty$-map  which satisfies $(P_1)-(P_2)-(P_3)$. 
By the second part of $(P_1)$,   the eigenvalues of the source of $F^{\sd_o}$ are non-resonant. Hence 
by \cite[Coro. B with $\sA=\{*\}$)]{BR22},   when $\tilde G=\sqcup_\sA\tilde F^\sa\sqcup \tilde \Phi$ belongs to a small $C^2$-neighborhood $\cU^2$ of $G$,  there exists\footnote{We choose linearizing coordinates with slightly contracting differential.}   
$H: B^\se\hookrightarrow B^\se$ which is $C^2$-close to the identity 
such that 
$   \tilde F^{\sd_o} \circ H  =  H\circ \mathrm{diag}\,  (\tilde \Lambda, - \tilde \lambda) $,
  with $(\tilde \Lambda,\tilde \lambda)$ close to $( \Lambda, \lambda)$. 
Then observe that the restriction $\cR_o \tilde F^{\sd_o}$  of 
$H^{-1}\circ \tilde F^{\sd_o} \circ H$ 
to $\tilde B^{\sd_o}:= 
H^{-1}\circ (\tilde F^{\sd_o})^{-1} \circ  H(B^\se)$  is an expanding transformation.
 Note that the graph of $\cR_o \tilde F^{\sd_o}$ is equal to the intersection of the graph of  
 $H^{-1} \circ \tilde F^{\sd_o} \circ H$
  with $B^\se\times B^\se$. Likewise for every $j$, the intersection of the graph of $H^{-1} \circ \tilde F^{\sa_j}  \circ H$ with $B^\se\times B^\se$ is the graph of a hyperbolic transformation  $\cR_o \tilde F^{\sa_j}$. Finally we define $\cR_o \tilde \Phi:=  H^{-1}\circ \tilde \Phi \circ H$ for an extension of $H$.
 Observe that for $\cU^2$ small, the map $\cR_o \tilde G=\sqcup_{\sA} \cR_o \tilde F^\sa\sqcup \cR_o \tilde \Phi $ is close to $G$. Therefore, for $\cU^2$ small, it satisfies $(P_1)$-$(P_2)$-$(P_3)$.  
 
Now if we take  $(G_p)_{p\in \cP}$   a $C^\infty$-family formed by $C^\infty$-maps $F_p\in \cU^2$, then by  \cite[Theo. A]{BR22}, the latter conjugacies $H_p$ are smooth and depend $C^\infty$ on $p$. \end{proof}
\begin{notation} 
Given a surface $M$, we denote also by $\cU^2=\cU^2(M)$ the open  subset  of $C^2(M,M)$ of maps whose restriction to an union of differentiable squares is equal to the open set  $\cU^2$ of \cref{renormalization0}.  
For every $2\le r\le \infty$, we denote $\cU^r:= \cU^2\cap C^r(M,M)$. Also, we denote by $\cU^r_\cP$ the space of $C^r$-families $G_\cP$ of maps $G_p\in \cU^r$. 
Then a canonical  restriction of the family $G_\cP$ is a disjoint union denoted by  $F_\cP\sqcup \Phi_\cP $; the area contracting saddle  fixed point of $\Phi_p$ is denoted by~$Q_p$.  
 \end{notation}
The space $\cU^r_\cP$ is canonically endowed with the $C^r$-topology which is the initial topology induced by the inclusion $\cU^r_\cP\hookrightarrow C^r(\cP\times M, M)$.  The following topology will be also useful:
\begin{definition} For every $2\le r \le \infty$, 
two families    $\tilde G_\cP, G_\cP\in \cU^r_\cP$ are $C^r_o$-close if they are  $C^r$-close and $\partial_p^k \partial_x^\ell \tilde G_{p_o}= \partial_p^k \partial_x^\ell  G_{p_o}$ for any $p_o\in \partial \cP$ and $0\le k+\ell \le r$. 
\end{definition} 
Note that the $C_o^\infty$-unfolding of families (see \cref{def:coinftyunfol}) produces $C^\infty_o$-perturbations of families.  We will prove below:
 \begin{lemma}\label{prethmC}
For any $n\ge 1$ and $\epsilon>0$, there is a  $C^\infty_o$-dense subset of  families in $\cU^\infty_\cP$  whose 
area  contracting  saddle fixed point $Q_p$ displays $n$ distinct  persistent quadratic homoclinic tangencies at   every  parameter $p$ in a domain with smooth boundary $\cP'\subset \cP$  of   relative measure $>1-\epsilon$.
Moreover the $\epsilon$-neighborhood of each of these homoclinic orbits contains  the horseshoe of $F^{\sA_o}_{\cP'}$.
\end{lemma}  
\begin{proof}[Proof of \cref{thmC}] 
Let $d$ be a distance on $\cU^\infty_\cP$ inducing its complete $C^\infty$-topology. 
 Let $G_\cP \in \cU^\infty_\cP$ and $\eta>0$ be smaller than the distance from $G_\cP$ to the complement of $ \cU^\infty_\cP$. We  construct by induction on $k$  an increasing sequence of domains with smooth boundary  $\cP_k\subset \cP$ and a sequence of families $(G_{k,\cP})_k$ in $\cU^\infty_\cP$  such that:
\begin{enumerate}[$(i)$]
\item the parameter set $ \cP_k$ has relative measure $\ge 1-2^{-k} $ and at each of its parameter,  the family  $G_{k,\cP}$  has its   area  contracting  saddle fixed point $Q_p$  which displays  $n$ distinct  persistent quadratic homoclinic tangencies,
\item it holds  $G_{k+1,p} =G_{k,p}$ for every $p\in \cP_k$ and   $d(G_{k+1, \cP},G_{k, \cP})< 2^{-k-1} \cdot \eta $.
 \end{enumerate} 
We notice that  $G_{\infty , \cP}=\lim_{k\to \infty} G_{k,\cP}$  satisfies the conclusion of \cref{thmC} and is $\eta$-close to $G_\cP$.

 Hence it suffices to show this induction. At the step $k=0$, set $G_{0,\cP}:=G_{\cP}$ and $\cP_0:= \emptyset$.
 Let $k\ge 0$ and assume the induction true at step $k$. Let $\check \cP:= \cP\setminus \cP_k$. We notice that $\check \cP$  is a manifold with boundary.  Hence we can apply the lemma to the restricted family $G_{k,\check \cP}:=(G_{k,p})_{p\in \check \cP}$. The lemma gives the existence of  a $C^\infty_o$-perturbation $ G_{k+1,\check \cP}$ which displays  
  $n$ distinct  persistent quadratic homoclinic tangencies at   every  parameter in a domain with smooth boundary $\cP'\subset \check \cP$  of   relative measure $>1-2^{-k-1}$. 
 By definition of the $C^\infty_o$ topology, we can extend then $G_{k+1, \check \cP}$ by $G_{k, \cP_k}$ on $\cP_k$. This forms a family $G_{k+1, \cP}\in \cU_\cP^\infty$ that we can assume  $2^{-k-1} \cdot \eta$ close to $G_{k, \cP}$. Also it satisfies the induction hypothesis with    $\cP_{k+1}= \cP_k\sqcup  \cP'$.
\end{proof} 
\begin{proof}[Proof of \cref{prethmC}] 
   
By definition of the $C^\infty_o$-topology,  it suffices to show that for any $\infty> r\ge 2$, in each $C^\infty_o$-component of $ \cU^\infty_\cP$,  there exists a $C^r$-dense 
subset of $G_\cP$ for which $Q_p $   displays   $n$ distinct persistent quadratic homoclinic tangencies at  a subset of parameters $p$ of relative measure $\ge 1-\epsilon$. 
  
Note that by \cref{maintech,renormalization0}, there exists a $C_o^\infty$-dense subset of  $G_\cP \in \cU^\infty_\cP$  such that a.e. $p_o\in \cP$ displays a  robust $C^r$-paraheterocycle satisfying (a) and (b) of  \cref{maintech}. Hence there exists an open covering $(V_x)_x$ of a.e. $\cP$ by  robust $C^r$-paraheterocycles satisfying (a) and (b) of  \cref{maintech}. We can extract a partition from this covering:
\begin{fact}\label{open-partition} There exists an open partition $(\cP_i)_i$ of a.e. $\cP$ by  robust $C^r$-paraheterocycles satisfying (a) and (b) of  \cref{maintech} with a same combinatorics on each $\cP_i$.  
\end{fact} 
\begin{proof}When $\cP= [0,1]^d$, for every $p\in \bigcup_x V_x$, there exists a maximal open dyadic cube $\cP_p\ni p$ which is contained in one of the $V_x$. Observe that the $(\cP_p)_p$  are equal or disjoint and cover a.e. $\cP$. Hence  $(\cP_p)_p$ is actually a countable family $(\cP_i)_i$ which satisfies the fact. 
This implies the general case because any  manifold $\cP$ with corner displays  a  partition by cubes mod 0.
 \end{proof}  
For every $i$, we denote the restriction of $G_\cP$ to $\cP_i$ by $ G_{\cP_i}:=(G_p)_{p\in \cP_i}$. By the latter fact,  
it suffices to show the existence of a $C^r$-small perturbation $\tilde G_{\cP_i} $ of $G_{\cP_i} $ which is in its  $C_o^\infty$  component and such that $\tilde G_{\cP_i}$ displays $n$ distinct homoclinic tangencies  for all parameters except for a proportion  $\epsilon/2 $-small. Then the lemma is obtained by gluing finitely many such perturbations to $G_\cP$. 
The extra room $\epsilon/2$ versus $\epsilon$ allows to perform this perturbation only on finitely many $\cP_i$ (and so avoids a study of the $C^\infty$-convergence). 

  Note that by the proof of the fact we can assume that each $\cP_i$ is an open cube, and so we can identify it to $(0,1)^d$.   
   We recall that $G_\cP\supset F_\cP \sqcup \Phi_\cP$ and that $Q_\cP$ is the family of fixed points of $\Phi_\cP$.
   Let $O_\cP$ be the family of the fixed sources of $F_\cP^{\sd_o}$.     By the theorem, there is a family of rescaling coordinates $(H_p)_{p\in \cP_{i}}$ inducing a family of renormalizations $(\cR  F_{p})_{p\in \cP_{i}}$ 
satisfying:
 \begin{enumerate}[(a)]
 \item The family $(\cR F_{p})_{p}$  displays a $C^r$-parablender at every $p_o\in \cP_i$ whose activation domain 
 contains the $C^r$-jet  $\cJ^r_{p_o}  (H^{-1} _p( \Omega_p))_p$ given by  a periodic source $\Omega_p$ of $F_p$   different from $O_p$  but  containing it in its repulsion basin.
 \item The hyperbolic set induced by $(\cR F_{p})_{p}$ is  homoclinically related to the horseshoe of $ F^{\sA_o}_{p}$.
 \end{enumerate}

\begin{fact} There are $n 2^d$-different sources $\{ \Omega^{k,j}_p: 1\le k \le n, j\in \{0,\tfrac12 \}^d\}$ such that for any $p_o\in \cP_i$, $1\le k \le n$ and $ j\in \{0,\tfrac12 \}^d$ :
\begin{itemize}
\item     $\cJ^r_{p_o}  (H^{-1} _p( \Omega^{k,j}_p))_p$ belongs to the activation domain of the parablender.
\item The source  $\Omega^{k,j}_{p_o}$ displays a strong unstable foliation which is tangent to a segment of the  stable manifold  of $Q_{p_o} $.
\end{itemize} 
 \end{fact} 
 \begin{proof}By $(a)$,  the source $\Omega_p$ and the source of $F^{\sd_o}_p$ are included in the basin of each other, and so they are both included in an expanding Cantor set $C_p$. Note also that $F_p$ leaves invariant the cone field $\chi_h$, hence the   expanding Cantor set is projectively hyperbolic. Thus there exists $\delta>0$ such that every periodic orbit of $C_p$ displays a strong unstable foliation on the $\delta$-neighborhood of it, with tangent space to its leaves in $\chi_h$. Now take a periodic orbit $\Omega^*_p$ of $C_p$ which first spends a long time nearby $\Omega_p$ and then a long time nearby the source  $O_p$ of $F^{\sd_o}_p$. When we pullback the stable segment of $Q_p$ by $F_p$ along this orbit, the pullback iterations first make it close to $O_p$ and  pitched it so that a parametrization of it has its derivative which intersects two different components of $\chi_v$. By invariance of the cone field $\chi_h$, the latter property remains when we continue to backward iterate this curve along the orbit of $\Omega^*_p$. At this end, we obtain a pitched curve which is close to $\Omega^*_p$ which must be  tangent to the strong unstable foliation of  $\Omega^*_p$. Also, as  $\Omega^*_p$ is close to $\Omega_p$, its $C^r$-jet belongs to the activation domain of the parablender.  We choose $n2^d$ such sources $\Omega^*_\cP$.
 \end{proof}   
 
At this stage, we  are  basically in the setting $(H_1,\dots , H_4)$ of  \cite[Prop. 3.6]{Be17} (see also \cite[Thm 2.14]{BCP22} and its sketch of proof), whose proof enables to conclude. Let us recall this argument.  Given $N$ large, we consider the following subset of $\cP_i=(0,1)^d$ for every $j\in \{0,\tfrac12\}^d$:
\[ \cP_{i,j}:=  \left(\bigsqcup_{\ell =1}^{2^N-2}
\left[\frac{\ell }{2^{N}}, \frac{\ell +\tfrac12 }{2^{N}} \right]  \right)^d + \frac  j{2^{N} }\; .
\]
We notice that $\bigcup_j \cP_{i,j}$ equals the whole $\cP_i$ but a small neighborhood of the boundary of $\cP_i$, and so its relative measure is $>1-\epsilon/2$ for $N$ sufficiently large.

Now we shall produce a   $C^r$-small $C^\infty_o$-perturbation on which a heterocycle with $\Omega_p^{k,j}$  is persistent on 
$\cP_{i,j}$ for every $k,j$: a same local unstable manifold of the renormalized blender contains the continuation of  
$\Omega_p^{k,j}$ for every $p$ in a same component of $\cP_{i,j}$. 

To this end, we fix a bump  function $\phi\in C^\infty(\R^d/\Z^d, [0,1])$ equal to $1$ 
on $[0,\tfrac12]^d$ and with support in the $1/8$-neighborhood of $[0,\tfrac12]^d$.   
For every 
$j\in \{0,\tfrac12\}^d$, $1\le k \le n$ and 
 $\ell  \in \{1, ...,  2^N-2\}^d $,  we choose a local unstable manifold $\Gamma_{j,k,\ell} (p)$ of the renormalized parablender which is $C^r$-paratangent with   $H_p^{-1}(\Omega^{k,j}_p)$ at the parameter $p_{j,\ell}:=  
 \frac{ \ell+j}{2^{N} }$. Hence, there is a  smooth  function $\Upsilon_{j,k,\ell}$ satisfying 
$\cJ^r_{p_{j,\ell}} \Upsilon_{j,k,\ell} =0$ and 
 such that the translation    $\Omega^{k,j}_p+(0,\Upsilon_{j,k,\ell}  (p))$ belongs to $H_p(\Gamma_{j,k,\ell}(p))$ for every $p\in \cP_i$.  Let $C_{j, \ell}$ be the $2^{-N-3}$-neighborhood of the component of $p_{j,\ell}$ in $\cP_{i,j}$. 

The geometry of the unfolding enjoys uniform bounds, in particular the $C^{r+1}$-derivative of $ \Upsilon_{j,k,\ell} $ is bounded independently of  $j$, $k$, $\ell$ and $N$.  This implies 
that $ \phi (2^{N} p)  \cdot 1 \! \! 1_{ C_{j,\ell} } \Upsilon_{j,k,\ell}$ is $C^r$-small when $N$ is large. 
 Therefore, the $C^\infty_o$-perturbation of $f_\cP$ which  translates   $\Omega_p^{k,j}$ by $(0,
\phi(2^N\cdot ) \sum_{\ell}  1 \! \! 1_{ C_{j,\ell}} \Upsilon_{j,k,\ell})$ is $C^r$-small when $N$ is large.  This   perturbation  produces a persistent heterocycle on   each component $\cP_{i,j}$. These perturbations can be done on  disjoint  neighborhoods of each  $\Omega_p^{k,j}$ (which do not depend on $N$ large), and so we can perform a $C^r$-small $C^\infty_o$-perturbation which works simultaneously for all the $k,j$. 

Then by  \cite[Prop 3.4]{Be17}, we can  unfold  slightly each of these robust heterocycles via a small perturbation of the positions of  $\Omega_p^{k,j}$  to create the robust homoclinic tangencies of $Q_p$ for each $k$ and on each 
$\cP_{i,j}$.  Recall that $Q_p$ is homoclinically related to the horseshoe of $F_p^{\sA_o}$. Hence by an arbitrarily small perturbation, we can change each of these persistent homoclinic tangencies to ones  whose $\epsilon$-neighborhoods of their orbits contain  the horseshoe of $F^{\sA_o}$.
\end{proof}

From this proof, we can deduce the following which is useful  for the proof of  \cref{thmA}:
 \begin{proposition} \label{theclaimproofAbis}For every $2\le r<\infty$, there is a $C^\infty$-dense subset of $G_\cP\in \cU^\infty_\cP$,  such that  for any $\epsilon >0$, there exists a $C^r$-open neighborhood $\cN_\epsilon(G_\cP)$ of $G_\cP$, an open subset of parameters $\cP'\subset \cP$ of relative measure $>1-\epsilon$  and a $C^r$-open dense subset of $\cN_\epsilon(G_\cP)$  of families which admit an attracting periodic orbit whose $\epsilon$-neighborhood  contains  the horseshoe of $F^{\sA_o}_{p}$ at every parameter~$p\in \cP'$. 
\end{proposition} 
\begin{proof} We go back to the proof of the lemma. First, for every $2\le r<\infty$ we constructed a $C^\infty_o$-dense subset of families $G_\cP$  in $\cU^\infty_\cP$ which display a restriction satisfying  conclusions (a) and (b)  of \cref{maintech} with $r$ at a.e. parameter in $\cP$. Using \cref{open-partition}, we extracted an open subset $\cP'$ of relative measure $>1-\epsilon/2$ on which these conclusions have locally constant combinatorics. Hence there is a $C^r$-open neighborhood $\cN_\epsilon(G_\cP)$ of $G_\cP$ formed by families which satisfy  conclusions (a) and (b)  of \cref{maintech}  at every parameter $p_o\in \cP'$. Then we showed that for an open  subset $\cP''\Subset \cP'$   (included in $\cup\cP_{i,j}$) of relative measure $>1-\epsilon/2$,  given any family $\tilde G_\cP\in \cN_\epsilon(G_\cP)$,   a $C^r$-small perturbation creates a persistent homoclinic tangency for $Q_p$  at every parameter $p\in cl(\cP'')$. Moreover, the $\epsilon$-neighborhood of each of these homoclinic orbits contains  the continuation of the  horseshoe of $\tilde F^{\sA_o}_p$.
Hence by  \cite[Prop. 3.5]{Be17} we can unfold each of these homoclinic tangencies to create a sink nearby the homoclinic orbit. Note that these sinks persist on the compact subset $cl(\cP'')$. Hence they persist at $\cP''$ for a $C^r$-open set of perturbations of the family. By construction, this forms a $C^r$-open dense subset of $\cN_\epsilon(G_\cP)$.
\end{proof}

\begin{proof}[Proof of \cref{thmA}]
Let  $2 \le r <  \infty$. 
A direct consequence of \cref{theclaimproofAbis} is:
 \begin{claim} \label{theclaimproofA}For every $2\le r<\infty$, there is a $C^r$-dense subset of $G_\cP\in \cU^r_\cP$,  such that  for every $\epsilon>0$, there exist
a $C^r$-open neighborhood $\cN(G_\cP)$ of $G_\cP$ and a topologically generic subset $\cR (G_\cP)\subset \cN(G_\cP)$ such that for every $\tilde G_\cP\in \cR (G_\cP)$, the maps $\tilde G_p$ displays infinitely many sinks   accumulating the horseshoe of $F_p^{\sA_o}$ at an open subset of parameters of relative measure  $>1-\epsilon $. 
\end{claim} 
Let  $\cR^r_n\subset \cU^r_\cP$  be the subset of families $\tilde G_\cP$ of maps $\tilde G_p$ which  display infinitely many sinks accumulating a horseshoe at an open subset of parameters $p$ of relative measure  $>1-\tfrac1n $.
By the previous claim, the subset $\cR^r_n$ is locally generic and dense. As   $\cU^r_\cP$ is separable,  the subset  $\cR^r_n$ is generic. Hence $\cR^r:= \bigcap_{n\ge 1} \cR^r_n$ is  generic in $\cU^r_\cP$. Note that 
any family in $\cR^r$ has infinitely many sinks on open subsets of $\cP$ of relative measure as close to 1 as desired, hence by taking the union, it  has infinitely many sinks on an open subset of $\cP$ of full measure (hence dense in $\cP$).

Let us prove the case $r=\infty$. \cref{theclaimproofAbis}    implies likewise the existence for any $n, r\ge 2$, of   a $C^r$-open-dense subset $\cO^r_n$ of $ \cU^r_\cP$ formed by families $\tilde  G_\cP$ whose maps $\tilde G_p$ displays more than $n$ attracting cycles, whose $1/n$-neighborhood contains  the horseshoe of $F^{\sA_o}_p$, and this  at a subset  of parameters  $p$ of relative measure  $>1-\tfrac1n $.  We notice that the set 
$\cO^\infty_n:=\bigcup_{r\ge 2}  \cO^r_n\cap \cU^\infty_\cP$ is open and dense in $\cU^\infty_\cP$.  Note that any family in 
$\cO^\infty_n$ has each of its maps which satisfies the following property at a  parameter subset of relative measure  $>1-\tfrac1n $:  the map  displays more than $n$ attracting cycles  whose $1/n$-neighborhood contains  the horseshoe of $F^{\sA_o}_p$. Hence any family in the generic set $\bigcap_n \cO^\infty_n$ 
  is formed by maps which display infinitely many attracting cycles which accumulate  the horseshoe of  $F^{\sA_o}_p$ at a parameter subset of full  measure. 
 \end{proof} 
 \subsection{Proof that \cref{thmA} implies \cref{thmB}}\label{proof_thm_B}
 
 Let $2 \le r < \infty$ and $M$ a manifold of dimension $m \ge 3$.
We start with a surface local diffeomorphism $G=F^{\sA} \sqcup \Phi$  satisfying assumptions $(P_1)-(P_2)-(P_3)$ of \cref{proof_thm_A}, as depicted in \cref{setup}.
We recall that for every $\sa\in \sA$ the domain of $F^\sa$ is denoted by $B^\sa$. We denote $B^\sf$ the domain of $\Phi$ and put $\hat \sA:= \sA\sqcup \{\sf\} $.

  Let $\B^{m-2}$ be the unit ball of $ \R^{m-2}$.
Let $(t_\sa)_{\sa\in \hat \sA } $ be different points of $\B^{m-2}$. For a sufficiently small $\mu >0$, the following map is an embedding which fibers over $G$:
\[  G^\#: (x,y, z)\in \bigsqcup_{\sa\in\hat  \sA} B^\sa\times  \B^{m-2}\mapsto (G(x,y), \mu\cdot z + t_\sa)\; .\]
Using the same argument as in Lemma 8.1 in \cite{Be17}, there exists a relatively compact, open neighborhood $U \Supset \bigsqcup_{\sa\in\hat  \sA} B^\sa$ in $\R^2$ and an extension of $ G^\#$, still denoted by $ G^\#\in \Diff^\infty(M)$, which sends $cl(U\times \B^{m-2})$ into $U\times \B^{m-2}$ and leaves the vertical fibration invariant. Moreover, for $\mu$ small enough, there is a small $C^2$-neighborhood $\hat \cU^2$ of $ G^\#$ such that if $\cP$ is a compact manifold, for every $C^\infty$-family $\tilde  G^\#_\cP$ of maps $\tilde  G^\# _p \in \hat \cU^2$, there exist $C^r$-families $\pi_\cP$ and  $\tilde G_\cP$ such that on $U\times \B^{m-2}$:
\[\pi_p \circ \tilde  G^\# _p = \tilde G_p \circ \pi_p \]
 at each parameter. Here $\pi_p$ is the holonomy along the strong stable foliation and, proceeding as in Fact 8.2 in  \cite{Be17}, the family $\tilde G_\cP$ satisfies assumptions $(P_1)-(P_2)-(P_3)$. 

We can now conclude the proof of \cref{thmB}. First we notice that up to a $C^r$-perturbation of $\tilde  G^\#_\cP$, we can assume $\tilde  G_\cP$ infinitely smooth: a perturbation below can be lifted as in the proof of Corollary B in \cite{Be17}. Hence   $\tilde G_\cP$ satisfies the assumptions of  \cref{theclaimproofAbis}. Using the same lifting, this  
implies the existence of a $C^r$-open neighborhood $\cN_\epsilon(\tilde G^\#_\cP)$ of $\tilde G^\#_\cP$, an open subset of parameters $\cP''\subset \cP$ of relative measure $>1-\epsilon$  and a $C^r$-open dense subset of $\cN_\epsilon(\tilde G^\#_\cP)$  of families which admit an attracting periodic orbit whose $\epsilon$-neighborhood  contains  the horseshoe of $\tilde G^{\#}_{p}$ at every parameter $p\in \cP''$.  We then conclude as in the proof of \cref{thmA} in the finite regular case. \qed    
 
\section{Obtaining a source with a close to $-1$ multiplier}\label{sec:small multi}
\subsection{Statements} 
Let $ F^{\sA_o}$ be a   blender  whose activation domain contains $0$. 
Let $\Lambda>1$ and let $(\lambda_t)_{t\in \R} $  be a smooth family of positive numbers such that 
$1< \lambda_t <\Lambda$ and $\partial_t \log \lambda_t = 1$ when $t$ is small.  Then for $\tau= (s,t)\in \R^2$ sufficiently small   the following is a subbox:
\[
B^{\sd_o}_\tau := [-\Lambda^{-1} ,\Lambda^{-1} ]\times [s-(1+s)\lambda_t^{-1 },s+(1-s)\lambda_t^{-1}] \]
and so the following is an expanding transformation:
\[  F_\tau^{{\sd_o}} := (x,y)\in B^{\sd_o}_\tau
 \mapsto (\Lambda \cdot  x,- \lambda_{t}\cdot  (y-s)+s)\in B^\se\; .\]
 Let $\cT$ be a ball about $0\in \R^2$ such that for every $\tau=(s,t)\in \cT$, the map   $F_{\tau}^{{\sd_o}} $ is an expanding transformation and its source $(0,s)$ is in an activation domain of $F^{\sA_o}_\tau:=F^{\sA_o}$.  Let:
 \[\sA:= \sA_o\sqcup \{{\sd_o}\}.\] 

The aim of this section is to prove the following which enables to create a new source, still in the activation domain of the blender, but with weak unstable multiplier closer to~$-1$:
\begin{proposition}\label{construction of source}For every small $\epsilon>0$,  for $\leb$-a.e. $\tau\in \cT$,  
there exists $\spd\in \sA^*$ of the form $\spd ={\sd_o}\cdots {\sd_o}\cdot \sw$  with $\sw\in \sA_{o}^*$   such that a restriction of the  iterate  $F^{\spd}_\tau$ is an expanding transformation whose source is  $\epsilon$-close to $(0,s)$, with  weak unstable eigenvalue $\mu_o \in (-1-\epsilon ,-1)$ and with weak unstable eigenvector $(\nu_o, 1)$ with $|\nu_o|<\epsilon$. Moreover the range of $F^{\sd}_\tau$ contains the source  $(0,s)$.
 \end{proposition}

We shall apply this result to a parameter family. Let $\cP$ be a cube $[-1,1]^{\dim \cP}$. 
 Let $F^\sA_\cP$ be a $C^2$-family of transformations, such that $\sA=\sA_o\sqcup \{{\sd_o}\}$ where  for every $p$, the system  $F^{\sA_o}_p$  
is  a  blender  whose activation domain contains $0$ and  $F^{\sd_o}_p$ is an expanding transformation of the form:
\[  F_{p}^{{\sd_o}} := (x,y)\in B^{\sd_o}_p
 \mapsto (\Lambda_p \cdot  x,- \lambda_p\cdot  y)\in \R^2\quad \text{with }
B^{\sd_o}_p := [-\Lambda_p^{-1} ,\Lambda_p^{-1} ]\times [-\lambda_p^{-1} ,\lambda_p^{-1} ]   \; .\]
Let $\rho\in C^\infty_o(\cP,  [0,1])$ be a  function which is positive in the interior of $\cP$.  For every $p\in \cP$ and $\tau=(s,t)\in \R^2$ small, we define:
\[ 
F^\sa_{p,\tau}= F^\sa_p\quad \forall \sa\in \sA_o\qand F^{\sd_o}_{p,\tau}(x,y)=  (\Lambda_p \cdot  x,- \lambda_{p,t} \cdot  (y-\rho(p)\cdot s)+\rho(p)\cdot  s)\quad \text{with } \lambda_{p,t}=  \lambda_p^{1+\rho(p) t} \, . \]

 \begin{coro}\label{typic source}
For every $\epsilon>0$, for a sufficiently small ball $\cT$ about $0\in \R^2$,   for a.e.  $\tau_o\in \cT$   and a.e. $p_o\in \cP$, there exists $\spd\in \sA^*$ of the form $\spd ={\sd_o}\cdots {\sd_o}\cdot \sw$  with $\sw\in \sA_{o}^*$   such that a restriction of the  iterate  $F^{\spd}_{p_o,\tau_o}$ is  an expanding transformation whose  source    is $\epsilon$-close to $0$, with  weak unstable eigenvalue $\mu_o \in (-1-\epsilon ,-1)$ and with  weak unstable eigenvector $(\nu_o, 1)$ with $|\nu_o|<\epsilon$. Moreover the range of $F^{{\sd}}_{p_o,\tau_o}$ contains the source  $(0,s)$.  \end{coro} 
\begin{proof}
We assume that $\cT$ has radius $<\epsilon/2$.
Then by \cref{construction of source} applied with $\frac \epsilon 2$, for every $p\in int\, \cP$, for a.e. $\tau =(s,t) \in \cT$, there exist a large $N>1$  and a long word $\sw \in \sA_o^*$ such that a restriction of the  iterate 
 $  F_{p,\tau}^{\sd_o^N\sw} $ is an expanding transformation with a source $\Omega$ in $[\rho(p)\cdot s-\frac \epsilon 2, \rho(p)\cdot s+\frac\epsilon 2]\times [-\frac\epsilon 2, \frac \epsilon 2]$,    whose   central multiplier is in $(-1-\frac \epsilon 2, -1)$ and weak unstable direction $E^{cu} $ which is $\frac \epsilon 2$-close to $\{0\}\times \R$. 
As $\tau = (s,t)$ has norm $<\epsilon/2$ and   $0\le \rho\le 1$ , we have the desired result  because  
$[\rho(p)s-\frac \epsilon 2, \rho(p)\cdot s+\frac \epsilon 2]\times [-\frac \epsilon 2, \frac \epsilon 2]$ is included in $[-\epsilon, \epsilon]^2$. 
\end{proof} 

\subsection{Proofs} 
\begin{proof}[Proof of \cref{construction of source}]
By \cref{PY01 cor 3.4} ,   there exists $\cD>1$ such that for every $\sw\in \sA^*_o$, the iterate   
$F^\sw $ has its implicit representation $(\cX^\sw, \cY^\sw)$ with distorsion  $\le \cD$. We prove below:

\begin{lemma} \label{condition ab} If $\epsilon>0$ is smaller than a positive function of $\cD$, then for every  $\tau =(s,t)\in \cT$ such that   there is an arbitrarily large  $\sw\in \sA^*_o$  satisfying:
\begin{enumerate}[(a)]
\item $
| \cY^\sw (0,s)-s | < \epsilon^3 \cdot | \partial_y \cY^\sw (0,s)|$,
\item $
(- \lambda_{t})^N \cdot \partial_y \cY^\sw (0,s)  \in [-\exp(\epsilon/2) , -\exp(\epsilon/3)]$   for a certain large $N\ge 1$,\end{enumerate}
the following property holds true.  With  $\spd =\sd_o^N \cdot \sw$, a restriction of the  iterate  $F^{\spd}_{\tau}$ is  an expanding transformation, whose  source  is  $\epsilon$-close to $(0,s)$ with  weak unstable eigenvalue $\mu_o \in (-1-\epsilon ,-1)$ and with weak unstable eigenvector $(\nu_o, 1)$ with $|\nu_o|<\epsilon$. 
Moreover the range of $F^{\sd}_\tau$ contains the source  $(0,s)$.
\end{lemma}
We will also prove below the following which shows that the latter properties are prevalent. 
\begin{lemma}\label{prevalenceab} For a.e. $\tau\in \cT$, there are arbitrarily large  $\sw\in \sA^*_o$  and  $N>1$  satisfying (a) and (b). 
\end{lemma} 
We observe that  \cref{construction of source} follows from the two above lemmas.\end{proof}

\begin{proof}[Proof of \cref{prevalenceab}]
For every $n\ge 1$, let $\cT_n \subset \cT$ be the subset of  $\tau=(s,t)  \in \cT$ such that every  $\sw\in \sA_o^{*}$ of length $\ge n$ fails to satisfy (a) and (b):
\[ |\cY^\sw  (0,s) |\ge  \epsilon^3 \cdot | \partial_y \cY^\sw  (0,s)|\quad \text{or} \quad (- \lambda_{t})^N \cdot \partial_y \cY^\sw (0,s)  \notin [-\exp(\epsilon/2) , -\exp(\epsilon/3)] \quad \forall N\ge 1\; .\] 
It suffices to show that $\bigcup_n \cT_n$ has Lebesgue measure $0$. For the sake of contradiction assume that some $\cT_n$ displays a density point $\tau_o=(s,t) \in \cT_n$.  By the blender property, there exists $\su\in \arr \sA_o$ such that:
\[ W^\su   \ni (0,s)\; .\]
 In particular, for every suffix  $\sw$ of $\su$, it holds:
\[  F^\sw (B^\sw) \ni (0,s) \; .\]
 Hence, if $(x_\sw, y_\sw)$ is the point sent by $F^\sw $ to $ (0,s) $, the implicit representation $(\cX^\sw , \cY ^\sw)$ of $F ^\sw$ satisfies:
\[ \cY^\sw (0,y_\sw)=s\]
and so:
\[ \cY^\sw (0,s )-\cY^\sw (0,y_\sw)=\cY^\sw (0,s)-s\; .\]
Using the distorsion bound of \cref{PY01 cor 3.4coro}, there exists $\cB>0$ independent of $\sw$ and $\tau_o$ such that 
\[ |\partial_y \cY^\sw (z)|\le \cB\cdot |\partial_y \cY ^\sw(z')| \quad \forall z\in I^2, z'\in I^2\; .\]
This implies:
\[ |\cY ^\sw(0,s)-\cY ^\sw(0,y_\sw)|\le 2\cB \cdot | \partial_y \cY ^\sw (0,s)|\; .\]
Thus
\begin{equation} \label{center1}
 |\cY^\sw (0,s)-s|\le 2\cB \cdot | \partial_y \cY^\sw  (0,s)|\;.\end{equation} 
We recall that $\tau_o$ would  satisfy (a) if $|\cY^\sw (0,s)-s|$ would satisfy a sharper bound: being smaller than $ \epsilon^3 \cdot | \partial_y \cY^\sw  (0,s)|$. Then for $|\sw|$ large,
$\partial_y   \cY^\sw$ is small and so we have:
\[ \partial_s ( s-  \cY^\sw (0,s)) \in [1/2 , 2 ].\] 
  Hence there  is a subinterval $I_{s,\sw}$ of length $\ge \epsilon^3|\partial_y \cY ^\sw (0,s)| /2$ in 
  \[\hat I_{s, \sw}:=[s -4\cB |\partial_y \cY ^\sw (0,s))|,
  s +4\cB |\partial_y \cY ^\sw (0,s))|]\]
  such that any parameter $\tau $ with   first coordinate in $I_{s,\sw}$ satisfies $(a)$.

To study property $(b)$, we fix an integer $N=N(\sw, t )$ such that
\[(- \lambda_t )^N \cdot \partial_y \cY ^{ \sw }  (0,s)\in [-\lambda_t ^2  \exp(\epsilon/3) , - \exp(\epsilon/3)]    ,\] 
Hence there is a constant $M $  independent of $\tau $ and $|\sw|$ such that:
\begin{equation} N \log \lambda_\tau + \log   |\partial_y \cY ^{ \sw }  (0,s)| \in [0,M]\; .\end{equation}
We recall that $\tau_o$ would  satisfy (b) if  $N\log \lambda_t +\log  |\partial_y \cY ^{ \sw }  (0,s)|$ were in  $[\epsilon/3 , \epsilon/ 2 ]$. As $\partial_t \log \lambda_t= 1$,  there is a subinterval $J_{t,\sw}\subset \hat J_{t,\sw} := [t-M/N, t+M/N] $ of length $\epsilon/(6N)$ such that any parameter $\tau $ with second coordinate in  $J_{t,\sw}$ satisfies $(b)$. 

Note that $\hat I_{s, \sw}\times \hat J_{t, \sw}$ is a filled rectangle containing $\tau_o$ whose diameter $\to 0$ when $|\sw|\to \infty$. 
On the other hand, the relative measure of $I_{s, \sw}\times J_{t, \sw}$ in  $\hat I_{s, \sw}\times \hat J_{t, \sw}$  is bounded from below. This contradicts the strong Lebesgue density Theorem which would imply that this relative measure $\to 0$, as $\tau_o $ is a density point. 
\end{proof} 

\begin{proof}[Proof of \cref{condition ab}]First  let us assume $\epsilon$ small and then $N$ so large that  in particular:
\begin{equation}\label{condition epsilon}
  \lambda_t^{-  N} <\frac{\epsilon^3}{\cD} \qand 
  \left(\frac{ \lambda_t }{\Lambda} \right)^{   N}   < \epsilon^3 \; .\end{equation}
Observe that the following set is a sub-box:
  \[ B^\sd:= \left\{ (\Lambda^{- N} \cX^\sw(x,s+y), s+\lambda_t^{- N}y): x\in I\; ,\;  y\in \left[ -\frac{\epsilon }{4\cD},  \frac{\epsilon  }{4\cD}\right]\right\}  \]
 which is sent by $F^{\sd_o^N}$ onto the subset 
 $\left\{ ( \cX^\sw(x,s+y), s+ y): x\in I\; ,\;  y\in \left[ -\frac{\epsilon }{4\cD},  \frac{\epsilon  }{4\cD}\right]\right\}$  of $B^\sw$. Hence $F^\sd$ is well defined and its range is the following horizontal box:
\[ \{(x,\cY^\sw(x,s+y)): x\in I, y\in [-\epsilon/4\cD , \epsilon/4\cD] \}\]  
  It remains to show that $F^\sd(B^\sd)$ contains $B^\sd$, that  $F^\sd$ has an expanding iterate,
 its fixed point has its strong unstable manifold which does not intersect $\partial^u B^\sd$, and the weak unstable direction and eigenvalue satisfy the desired inequalities.  This is the consequence of the following \cref{sublemma1,sublemma2,sublemma3}.
 \end{proof} 
 \begin{sublemma}\label{sublemma1} The horizontal box $F^\sd(B^\sd)$ contains $B^\sd$ and the point $(0,s)$.
 \end{sublemma}
 \begin{proof}By $(a)$ and $(b)$, it holds:
 \[ | \cY^\sw (0,s) -s| < \epsilon^3  \lambda_t ^{-N} \exp (\epsilon/2)\; .\]
 Hence, it suffices to show that for every $|x|\le  \Lambda^{- N} $  and $|y|=  \epsilon/4\cD$, it holds
 \begin{equation}\label{ineq_a_montrer}  |\cY^\sw (x,s+y)-s|\ge \lambda _t^{-N} \epsilon/4\cD\; .\end{equation}
 
In order to show this, we compute:
\[ | \cY^\sw(x,s+y )-\cY^\sw(0,s)|>  
 - |\cY^\sw(x,s+y )-\cY^\sw(0,s+y)|
  +|\cY^\sw(0,s+y)-\cY^\sw(0,s)|\]
 \[\ge - \|\partial_x \cY\| \cdot \Lambda^{-  N} +
 \min_{y'\in [s, s+y]} |\partial_y \cY^\sw(0,y')|\cdot|y| \ge -\Lambda^{- N} +|\partial_y \cY ^\sw(0,s)|\cdot |y|\cdot   \exp(- \cD\cdot |y|  )\; .\]
 Hence by \cref{condition epsilon} and since $|y|=  \epsilon/4\cD$:
 :
\[ | \cY^\sw(x,s+y )-\cY^\sw(0,s)|>  
-\epsilon^3 \lambda_t^{-  N} +
|\partial_y \cY^\sw (0,s)|\cdot   \frac  \epsilon{4\cD} \cdot  \exp(- \epsilon/4   ) 
 \; .\]
 Then by $(a)$:
 \[ | \cY^\sw(x,s+y )-s|>  
|\partial_y \cY (0,s)|\cdot   \left(\frac  \epsilon{4\cD}\cdot  \exp(- \epsilon/4   ) -  \epsilon^3\right)- \epsilon^3 \lambda_t^{- N}\; .
 \; \]
Furthermore by $(b)$:
\[ | \cY^\sw(x,s+ y )-s|>   \lambda_t^{- N} \exp( \epsilon/3)  \cdot  \left(\frac  \epsilon{4\cD}\cdot  \exp(- \epsilon/4   ) -  2\epsilon^3\right)\]
Thus if   $\epsilon$ is smaller than a universal constant positive function of $\cD$, we have indeed \cref{ineq_a_montrer}.
 \end{proof}
 \begin{sublemma}\label{sublemma2}The map $(F^{\spd}_\tau)|B_\tau$ is expanding, with fixed point $\epsilon$-close to $(0,s)$, with  weak unstable eigenvalue $\mu_o \in (-1-\epsilon ,-1)$ and with weak unstable eigenvector $(\nu_o, 1)$ with $|\nu_o|<\epsilon$. 
  \end{sublemma} 
 \begin{proof}
We take  $(x_0,y_0)\in B^\sd$ sent by $F^{\spd}_\tau$ to $(x_2,y_2)\in B^\sd$. Let $(x_1,y_1)= F^{\sd_o^N}_\tau (x_0,y_0)$.   Note that:
\[
  \left\{ \begin{array}{c}
x_1:=   \Lambda^{N} \cdot   x_0 \\
y_1:=  (- \lambda_{t})^N \cdot (  y_0-s)  +s
 \end{array}\right. 
\qand  \left\{ \begin{array}{c}
  x_1 =   \cX^\sw ( x_2, y_1) \\
y_2 =  \cY^\sw (  x_2, y_1) \end{array}\right. \; .\]
Therefore:
\begin{equation}\label{coord do} x_0= \Lambda^{-  N} \cX^\sw (x_2, (-\lambda_{t})^N (y_0-s)+s)\qand  y_2= \cY^\sw (x_2, (-\lambda_{t})^N(y_0-s)+s)\; .\end{equation} 
Hence:
\[dx_0= O(\Lambda^{- N})\cdot dx_2+ O\left(\frac{\lambda_t^{ N}}{\Lambda^{ N}} \right)\cdot dy_0\qand  dy_2= 
\partial_x \cY^\sw(z)
\cdot dx_2 + \partial_y \cY^\sw(0,s)\exp(\pm\epsilon/4) \cdot (-\lambda_{t} )^{N} dy_0,
 \]
 for a certain $z\in I^2$ and where $\exp(\pm\epsilon/4)$ denotes a real number in $[\exp(-\epsilon/4),\exp(\epsilon/4)]$.   Using $(b)$, we obtain from the second bound that $dy_0$ is  bounded by the linear forms  $dx_2$ and $dy_2$. This in the first inequality gives:
 \[\frac{dx_0}{dx_2} =   O\left(\frac{\lambda_t^{ N}}{\Lambda^{ N}} \right)=O(\epsilon^3)\qand \frac{dx_0}{dy_2} =   O\left(\frac{\lambda_t^{ N}}{\Lambda^{ N}} \right)=O(\epsilon^3)\; .\]
On the other hand by $(b)$:
 \[\frac{dy_0}{dx_2} = \frac{-\partial_x \cY^\sw(z)\cdot \exp(\pm\epsilon/4) }{(\partial_y \cY^\sw(0,s)) (-\lambda_{t})^{N}  }=O(1)
  \qand \frac{dy_0}{dy_2} = \frac{ \exp(\pm\epsilon/4)}{\partial_y \cY^\sw(0,s)  (-\lambda_{t})^{N}  }   \in  [-\exp(-\tfrac{\epsilon}{12}),-\exp(-\tfrac 3 4\epsilon  )]\; .\]
 Hence  $(F^{\spd}_\tau)^{-1} |B^\sd$ has indeed a contracting iterate. Thus it has a fixed point $\Omega\in B^\sd $.  As $B^\sd$ is included in the $\epsilon$-neighborhood of $(0,s)$, so is $\Omega$.  
   The map $F^{\spd}_\tau$ preserves the cone field. Hence the weak unstable eigenvector  $(\nu, 1)$ of $\Omega$ must satisfy $|\nu|<1$. Moreover we have:
  \[(D_\Omega F^{\spd} )^{-1} (\nu, 1)=  \left(O(\epsilon^3),   
  \frac{ \exp(\pm\epsilon/4) }{(\partial_y \cY^\sw(0,s))(-\lambda_{t})^{N}  }
  (1-\nu  \partial_x \cY^\sw(z))\right)\]
As $|\partial_x \cY^\sw(z)|$ is bounded by a constant $<1$ and since $|\nu|< 1$, the $y$-component of the latter is of the same order than   $( \partial_y \cY^\sw(0,s))^{-1}\exp(\pm\epsilon/4) \cdot (-\lambda_{t})^{-N}\in   [-\exp(-\tfrac{\epsilon}{12})  ,-\exp(-\tfrac34  \epsilon) ]$.  From this we obtain that $|\nu|<\epsilon$ and that the weak unstable eigenvalue of $\Omega$ is in $(-1-\epsilon, -1)$. 
 \end{proof}
\begin{sublemma}\label{sublemma3} 
The strong unstable manifold of $\Omega$ is included in $F^{\sd}_\tau(B^\sd)\setminus F^{\sd}_\tau(\partial^u B^\sd)$.
\end{sublemma}
\begin{proof}
 Let $(x_o,y_o)$ be the coordinates of $\Omega$. By \cref{coord do}, we have:
\begin{equation}\label{coord do2} x_0= \Lambda^{-  N} \cX^\sw (x_o, (-\lambda_{t})^{N} (y_0-s)+s)\qand  y_o= \cY^\sw (x_o, (-\lambda_{t})^{N}(y_0-s)+s)\; .\end{equation}  
 As $\Omega= (x_o,y_o)\in B^\sd = \left\{ (\Lambda^{-N} \cX^\sw(x,y), (-\lambda_{t})^{N}(y-s)+s): x\in I\; \&\;  y\in \left(s-\tfrac{\epsilon }{4\cD}, s+\tfrac{\epsilon  }{4\cD}\right)\right\}$, we have:
 \[ y_o- \cY^\sw (0,s) = O(\Lambda^{- N}) + \cY^\sw (0, (-\lambda_{t})^{N}(y_0-s)+s)- \cY^\sw (0, s)\]
 \[=O(\Lambda^{- N}) +\partial_y\cY^\sw (0, s)\cdot(-\lambda_{t})^{N}(y_0-s) \cdot \exp( \pm \tfrac\epsilon 4) \, . 
\] 
Then Condition (a) gives:
\[y_o - s=
O(\epsilon^3 \lambda_t^{-N} )+ \partial_y\cY^\sw (0, s)\cdot(-\lambda_{t})^{N}(y_0-s) \cdot \exp( \pm \tfrac\epsilon 4) \, . 
\] 
Then condition (b) gives:
\[|y_o - s|=    O\left(\frac{\epsilon^3 \lambda_t^{-N}}{1-\exp( \tfrac\epsilon 3- \tfrac\epsilon 4)}\right)= O( \epsilon^2 
 \lambda_t^{- N}  ) \, .  \] 
Hence the distance of $\Omega$ to $(0,s)$ is dominated by $\epsilon^2
 \lambda_t^{- N}$. This is small compared to   the distance between $(0,s)$ and the pair of horizontal curves $\partial^u B^\sd$ which is $\frac{\epsilon  \lambda_t^{-N}}{4\cD}$.   These distances are large compared to the distance from $(0,s)$ to the pair of vertical curves $\partial^sB^\sd$ which is smaller than $\Lambda^{-N}$. As the tangent space of the strong unstable manifold of $\Omega$ is in $\chi_h$, we obtain that it must exit from $B^\sd$ trough $\partial^s B^\sd$. 
\end{proof}

\section{ 
From heterocycle  to  $C^{1}$-paraheterocycle
}\label{sec:C1parahetero}
This section is devoted to present a paradigmatic case of \cref{proputilefin} of the next section. In this case, the proof is indeed simpler. 
 
\subsection{Statement} 

Here we work with $ \cP:=[-1,1]$.   
Let $\sA_o= \sA_1\sqcup \sA_2$ be a disjoint union of  finite sets of  symbols. Let   $\sd$ be another symbol,   and  set $\sA:= \sA_o \sqcup \{\sd\}.$ For every $\sa \in \sA$, let $F_\cP^\sa:=(F^\sa_p)_{p\in \cP}$ be a $C^\infty$-family of transformations:
\[ F^\sa_p :   B^\sa_p\to B^\se\]
such that for every $p\in \cP$, the transformation  $ F^\sa_p$ is a hyperbolic if $\sa\in \sA_o$  and  $F_p^\sd$ is an expanding transformation. We suppose moreover the two following conditions at every $p\in \cP$:
\begin{enumerate}  
\item[\emph{(Bl)}] For every $j\in \{1,2\}$,  the system $F^{\sA_j}_p$ is  a blender  with activation  domain containing~$0$. 
\item[\emph{(Dil)}] The source for $F^\sd_p$ is $0\in B^\sd_p$ and  has   center-unstable eigenvalue  $\mu_p\in   (-1.023,-1)$   which is non-resonant\footnote{
The absolute value of the strong unstable eigenvalue is different from $|\mu_p^n|$, for every  $n\ge 0$.}. Also the   center-unstable direction is $\{0\}\times \R$. 
\end{enumerate}
Our aim is to show that a prevalent family $ F^\sA_\cP= (F^\sa_\cP)_{\sa \in \sA}  $ as above displays renormalized $C^1$-parablender  at a.e. parameter $p\in \cP$. 
In order to show this, we consider a smooth unfolding $F^\sA_{\cP\times \cT}= (F^\sA_{p,t})_{(p,t)\in \cP\times \cT}$  of  $F^\sA_\cP$ such that $\cT$ is the unit ball of $\R^4$, by definition  $F^\sA_{p,0}=F^\sA_p$ for every $p\in \cP$, 
and for every $t\in \cT$, the family $(F^\sA_{p,t})_{p\in \cP}$  satisfies $\emph{(Bl)}$  and  $\emph{(Dil)}$. Moreover there are smooth functions:
\[ \phi_1: (p,t)\in \cP\times \cT\to \phi_{1,t}(p) \in  \R\qand \phi_2: (p,t)\in \cP\times \cT \to \phi_{2,t}(p) \in  \R\; ,\]
 such that:
 
  \begin{enumerate} 
  \item[\emph{(Un)}]     For every    $s=(p,t)\in \cP\times \cT$, the transformation $F^\sd_{  p,t}$ is equal to  $F^\sd_{p}$. We put $\mu_s= \mu_p$. For every nontrivial $\sw\in  \sA_{j}^*$, $j\in \{1,2\}$,   and $z$ sent by   $ F_{p,t}^{\sw}$  into $ B_p^{\sd^2}\cap \{0\}\times \R$, we have:
 \[  F^\sw_{p,t}(z)= F^\sw_{p}(z)+ (0,\phi_{j,t}(p)) \; .\]
\end{enumerate}
 Our assumption on the unfolding is the following transversality condition:
    \begin{enumerate}  
 \item[\emph{(Tr)}] For almost every $(p_o,t_o)\in \cP\times \cT$,
the differential of  $t\in \cT \mapsto  \cJ^1_{p_o} ( \phi_{1,t} ,  \phi_{2,t}  )    \in \cJ^1_{p_o} \R^2$  is invertible at $t_o$.
\end{enumerate}

We recall that given $\sw:= \sa_1\cdots \sa_k \in \sA^*$ and $s\in \cP\times \cT$, we denote  the composition $F^\sw_s:=  F_s^{\sa_k}\circ \cdots \circ  F_s^{\sa_1}$. Its definition domain might be empty.   
Here is the main result of this section:
\begin{theorem} \label{proputilefin1D}  
For Lebesgue  a.e. $(p_o, t_o) \in \cP \times \cT$, there exists an arbitrarily small diagonal linear map  $H\in gl_2(\R^2)$  and there are words $ \sw_1 \in \sA_1^*$, $\sw_2 \in \sA^*_2$ and  integers $m_1, m_2 \ge 1$ such that with 
\[\sB:= \{   \sd^{m_1}\cdot  \sw_1   , \sd^{m_1+1}\cdot  \sw_1   \cdot \sd  ,     \sd^{m_2}\cdot \sw_2   ,\sd^{m_2+1}  \cdot  \sw_2  \cdot  \sd  \}\; ,\]
 it holds:
 \begin{enumerate}[(i)]
\item  A 
  restriction $\cR F^\sb_{p,t_o}$ of $H^{-1}\circ F_{p,t_o}^\sb \circ H$ is a hyperbolic transformation
     for every $\sb\in \sB$ and depends smoothly on $p$ close to $p_o$. Moreover the hyperbolic set induced by $ \cR F^\sB_{p,t_o} $ is homoclinically related to that of $F^{\sA_o}_{p,t_o}$ for every $p$ close to $p_o$.
\item  The    family  $(\cR F^\sB_{p,t_o})_{p}$   is a  $C^1$-parablender at $p_o$   whose activation domains    contain $0\in \cJ^1_{p_o} \R^2$.   
\item 
A  restriction  $\cR F^\sd_{p,t_o}$ of $H^{-1}\circ F_{p,t_o}^\sd \circ H$  is an expanding transformation satisfying $\emph{(Dil)}$. 
\end{enumerate}
\end{theorem}
\begin{remark} The same proof shows that the Theorem is valid in $C^3$-regularity if the family of expanding transformations is linearizable via a $C^1$-family of conjugacies. Moreover it seems that the latter linearization assumption is not necessary (but avoids extra computations). 
\end{remark} 
 \subsection{Proof of \cref{proputilefin1D} and \cref{coroutil1D}} \label{notation proputil}
The proof of \cref{proputilefin1D}   will be split into two parts. In \cref{Construction C1 parablender}, we will show \cref{startrianglesquare} by proving that if   a parameter $s_o=(p_o,t_o)$ satisfies conditions $(\star)$-$(\triangle)$-$(\square)$ stated below,  then   
a renormalization $(\cR F^\sB_{p,t_o})_{p\in \cP}$   displays   a $C^1$-parablender  at $p_o$ whose activation domain contains the null jet of the source 0. In the next subsection, we will show that these conditions are indeed satisfied at a.e. parameter $s_o$, by using the Lebesgue density theorem as in \cref{construction of source}.  This will conclude the proof of  \cref{proputilefin1D}.

Let $F^\sA_{\cP\times \cT}$ be satisfying  $\emph{(Bl)}$, $\emph{(Dil)}$, $\emph{(Un)}$ and $\emph{(Tr}\emph{)}$ with $\sA= \sA_1\sqcup \sA_2 \sqcup \{\sd\}$ as above.
In order to state $(\star)$-$(\triangle)$-$(\square)$, let us introduce a few notations.
 
 Along the proof, given a  parameter family $(y_s)_{s\in \cP\times \cT}$, for every $t\in \cT$, we will denote \[y_t:=p\in  \cP\mapsto y_{(p,t)}\; .\]  
   
\begin{figure}[h]
\centering
\includegraphics[height=8.5cm]{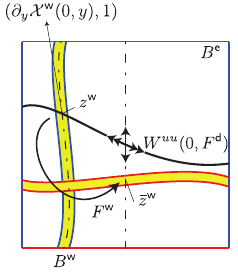}
\caption {Definition of $z^\sw$ and $\bar z^\sw$.}\label{Ywetyw}\end{figure}    For every $s=(p,t)\in \cP\times \cT$, we recall that the strong unstable manifold   $W^{uu}(0; F^\sd_{s})$ is a horizontal curve and so  for every $\sw\in \sA_o^*$, it intersects the  vertical curve $\{ (\cX^\sw_{s} (0, y), y): y\in I\}$ at a unique point $z^\sw_s=(x^\sw_s, y^\sw_s)$.   This  point is sent by $F_{s}^\sw$ to a point of the form  $\bar z^\sw_s= (0, \bar y^{\sw}_{s})$. See \cref{Ywetyw}.  We observe that: 
\[ \bar y^{\sw}_{s}= \cY^\sw_{s} (0,  y^\sw_{s} )\; .\]
For $ \su\in \arr \sA_o$, the unstable manifold $W^\su_s = \lim_{\sw \to \su} F^\sw_s(B^\sw_s) $ intersects $\{0\}\times \R$ at a point $(0, \bar y^\su_s)$ satisfying:
 \[\bar y^{\su}_s:= \lim_{\sw \to  \su}  \bar y^ \sw_s\; .\]  
 
 We consider the following function:
   \[v: s \in \cP \times \cT  \mapsto \sup\{   |\partial_p \bar y^\su_s |   : \su  \in  \arr \sA_2 
  \text{ such that }  \bar y^\su_s=0\} \, . \] 
      We prove below: 
  \begin{lemma} \label{v positive}
The function $v$ is positive Lebesgue almost everywhere  on $\cP \times \cT$.
\end{lemma}
Hence,    the following set has full Lebesgue measure:
\[ \cS:= \{ s\in \cP\times \cT \text{ satisfying the conclusion of } \emph{(Tr)} \text{ and  }v(s)>0 \}\;. \]

By $\emph{(Dil)}$, the weak unstable direction is $\{0\}\times \R$. Also the eigenvalues $|\Lambda_s|>|\mu_s|$ of the source are non-resonant.
Hence by the parametric Sternberg Theorem \cite{Se,BR22}
 the map $F ^\sd_s$ is linearizable via a $C^1$-family of diffeomorphisms  $h_s$ from $F^\sd_s(B^\sd_s)$ onto a neighborhood of $0\in \R^2$ such that:
\[ h_s(0)=0,\quad \partial_y h_s(0)=(0,1)\qand  F^\sd_s=h_s^{-1} \circ \mathrm{diag} \, (\Lambda_s,\mu_s)\circ h_s|B^\sd_s.\]
 Let $\Upsilon_{s}^\sw $ be the vertical component of the vector $( \partial _y  \cX^\sw_s (0, y_s^\sw)  ,1 )$ pointed  at $z^\sw_s$ seen in this chart. Note that we have:
\[ \Upsilon^\sw_{s} :=p_y\circ D_{z_s^\sw} h_{s} ( \partial _y  \cX^\sw_{s} (0, y_{s}^\sw)  ,1 )
=
 \lim_{k\to \infty} \mu^{k}_s\cdot p_y \circ D_{z_s^{\sw}}  (F^\sd_s )^{-k}( \partial _y  \cX^\sw_{s} (0, y_s^\sw)  ,1 )\; .\]
We recall that $( \partial _y  \cX^\sw_{s} (0, y_{s}^\sw)  ,1 )$  is in the vertical cone field $\chi_v$, and so its preimage by $ (F^\sd_s )^{k} $ remains in $\chi_v$. The vectors in this cone field have their vertical components which are contracted by a factor exponentially close to $\mu^{-1}_s$ when $k$ is large. Thus $\Upsilon^\sw_{s}$  is non-zero and $s\mapsto 1/\Upsilon_s^\sw$ is $C^1$-bounded independently of $\sw$.  We are now ready for:
\begin{definition}
A parameter $s_o\in \cS $ satisfies $(\star)-(\square)-(\triangle)$ with $\eta>0$ and $\delta>0$ if there are  integers  $m_1, m_2 \ge 1$  and words $\sw_1  \in  \sA^*_1, \sw_2 \in  \sA^*_2$  such that:
\begin{itemize} 
\item[$(\star)$]
 $\bar y^ {\sw_1} _{s_o}   \in  \partial_ y  \cY^{\sw_1}_{s_o} (0,  y^{\sw_1}_{s_o} )\cdot    [\eta-\eta^2,\eta +\eta^2]$
 and 
 $\bar y^ {\sw_2} _{s_o}   \in  \partial_ y  \cY^{\sw_2}_{s_o} (0,  y^{\sw_2}_{s_o} )\cdot  [-\eta^2,\eta^2]$.
\item[$(\square)$] $  |\partial_p \bar y^ {\sw_2} _{s_o}   | \ge   \tfrac12 v(s_o)\; .$
\item[$ (\triangle)$]  For $j = 1,2$, with $\sb = \sd^{m_j} \cdot \sw_j$ and  the constant   $C>0 $ given by   \cref{DefC}, we have:
\[  |\partial_ y  \cY^{\sw_j}_{s_o} (0,  y^{\sw_j}_{s_o}  )  |\in\left( \frac{C\cdot \delta}{2000} , \frac  \delta{1000}\right)\qand  \lambda^\sb:=  \frac{ \mu_{s_o} ^{m_j} } {\Upsilon^{\sw_j}_{s_o}}  \cdot \partial_ y  \cY^{\sw_j}_{s_o} (0,  y^{\sw_j}_{s_o})\in\left(\frac23,  \frac7{10}\right)  .\]
 \end{itemize}
\end{definition}
\begin{remark}\label{consequencetriangle}  By $(\triangle)$,   when 
  $\delta  $ is small, then     $m_1$, $m_2$, $|\sw_1|$ and $|\sw_2|$ are large. Moreover, we have:
  \[ \mu_{s_o} ^{-m_j} \asymp \delta \; .\]
  \end{remark}

 Let $\theta$ be the maximum of $\frac{ 2\log|\mu_{s}|}{\log |\Lambda_{s}| -\log|\mu_{s}|}$ among $s \in \cP \times \cT$. 
 In \cref{Construction C1 parablender}, we will prove:
\begin{proposition}\label{startrianglesquare}  
For every sufficiently small $\eta>0$ and every  $\delta \le     \eta ^{ 1+ \theta }$,  for every  $s_o   \in \cS$ satisfying $(\star)$, $(\square)$ and $(\triangle)$ with    integers
 $m_1,m_2$ and words  $\sw_1 \in \sA^*_1$, $\sw_2 \in \sA^*_2$, the set:
  \[\sB:= \{   \sd^{m_1}\cdot  \sw_1   , \sd^{m_1+1}\cdot  \sw_1   \cdot \sd  ,     \sd^{m_2}\cdot \sw_2   ,\sd^{m_2+1}  \cdot  \sw_2  \cdot  \sd  \}\]
verifies  the conclusions  of \cref{proputilefin1D} with $H(X,Y):= (\eta^2  \delta   X, \eta  \delta    Y) $.
\end{proposition}
\begin{proof}[Proof of \cref{proputilefin1D}]
We first fix $\eta>0$ sufficiently  small\footnote{Here we can also choose $\eta$ small to make furthermore $H(X,Y):= (\eta^2  \delta   X, \eta  \delta    Y) $ small.} to be suitable for  \cref{startrianglesquare}. 
By the latter, to show \cref{proputilefin1D}, it suffices only to prove that   $(\star)-(\square)-(\triangle)$  are satisfied at every $s \in \cS$ for a   $\delta\in (0, \eta ^{ 1+ \theta })
$ depending on $s$.
In other words, with $\cE $   the subset  of parameters $s_o \in \cS$  satisfying $(\star)-(\square)-(\triangle)$ for a certain $\delta \in (0, \eta ^{ 1+\theta })$, it suffices to show $\cE$ has full measure. 
 
To this end, we are going to use the Lebesgue density theorem using the following sets 
 parametrized by $s_o=(p_o,t_o)\in \cP\times \cT$ and  $\delta>0$:
\[ B_{p_o}(t_o,\delta)  : =  \{ t\in \cT: |\partial ^i_p (\phi_{j,t}   -\phi_{j,t_o}  )(p_o)| < \mathscr{B} \cdot  \delta  \; , \quad \forall |i| \le 1 \text{ and }  1\le   j\le 2  \} \; ,\]
where $(\phi_{j,t})_{j,t}$ are given by (\emph{Un}) and ${\mathscr{B}}$ is the positive distorsion constant given by  \cref{PY01 cor 3.4coro}.   In order to apply the Lebesgue density theorem, we shall construct a covering of a.e. $\cT$ by charts  which send the sets $B_{p_o}(t_o,\delta)$ to translations of $[-\delta,\delta]^4$. 
 To this end, first note that by the Fubini theorem, there exists $\tilde \cP\subset \cP$ of full measure such that for every $p_o\in \tilde \cP$, the set    $\cS_{p_o}:= \{ t\in int\, \cT: (p_o,t)\in \cS\}$ has full Lebesgue measure.  Again by the Fubini theorem, it suffices to show that    $\cE_{p_o}:= \{ t\in int\, \cT: (p_o,t)\in \cE\}$ has full Lebesgue measure for every $p_o\in \tilde \cP$. 
 
   Now fix $p_o\in \tilde \cP$.  
  By \emph{(Tr)} and the local inversion theorem,   there is a countable covering $(U_j)_j$ of $  \cS_{p_o}$ by  distinguished open subsets   endowed with charts $\psi_j : U_j\to \R^{4}$,   and such that if $t_o\in U_j $, 
there is $\tau_j(t_o)\in \R^{4}$ such that  for every $\delta$ small enough, it holds: 
\begin{equation}\label{shape}  \psi_j( B_{p_o}(t_o,\delta) )=
\tau_j(t_o) + (-\delta, \delta)^4     \; .\end{equation}
Let $\delta_n:=  2^{-n} \cdot \eta ^{ 1+\theta }$, for $n\ge 0$.  By   the Lebesgue density theorem, it is  sufficient to show that the rectangles $ B_{p_o} (t_o, \delta_n)$ about any $t_o\in \cS_{p_o}$ satisfy:
 \begin{equation}\label{CS Ep dense}  \limsup_{n \to \infty } \frac{\leb (  B_{p_o} (t_o, \delta_n)\cap  \cE_{p_o} )}{\leb (  B_{p_o}(t_o, \delta_n))} >  0 \, .  \end{equation} 
Let $\cE_{p_o}(\delta )$  be the subset of $\cE_{p_o}$ formed by parameters $t_o$ at which  $(\star)-(\square)-(\triangle)$ is satisfied with $\delta\in (0, \eta ^{ 1+ \theta })$.  We observe that 
\[  \cE_{p_o} \supset \bigcup_{n\ge 0} \cE_{p_o}(\delta_n)\; .\] 
Hence the next lemma shown   in \cref{sec:prevalence} implies \cref{CS Ep dense}  and so  \cref{proputilefin1D}.
\begin{lemma} \label{mesurepleineposition21D} 
For any $s_o=(t_o,p_o) \in \cS $, we have:
 \begin{equation}\label{CS Ep dense3C1}  \liminf_{ \delta \to 0 } \frac{\leb ( B_{p_o} (t_o, \delta) \cap \cE_{ p_o} ( \delta)   )}{   \leb\,   B_{p_o} (t_o, \delta)  } >  0 \, .  \end{equation} 
  \end{lemma}
\end{proof}

In fact we can deduce the more general following result:
\begin{theorem}\label{coroutil1D}
Let $N\ge 1$. Let $   ( \sA_{k,j})_{1\le k\le N,1\le j\le 2}$ be a family of disjoint finite sets of symbols and let $\sd$ be another symbol. For every $\sa \in \bigsqcup \sA_{k,j}$, let  $F^\sa_{\cP\times \cT}$ be an unfolding of a family of hyperbolic transformations $F^\sa_\cP$ and let   $F_{\cP\times \cT}^\sd$ be an unfolding of a family $F^\sd_\cP$ of  expanding transformations. We suppose that for every 
$1\le k \le N$, the family of systems $F^{\sA_{k,1}\sqcup \sA_{k,2}\sqcup\{\sd\}}_{\cP\times \cT}$ satisfies $\emph{(Bl)}$, $\emph{(Dil)}$, $\emph{(Un)}$ and $\emph{(Tr)}$ of \cref{proputilefin1D}.
 
 Then for Lebesgue  a.e. $(p_o , t_o ) = (p_o, t^1_o, \ldots , t^N_o) \in \cP \times \cT^N$, there exists a \emph{same}  small diagonal linear map $H\in gl_2(\R^2)$
 which satisfies for every $1\le k \le N$ the conclusion of \cref{proputilefin1D} at $(p_o, t_o^k)$ for the family of systems $F^{\sA_{k,1}\sqcup \sA_{k,2}\sqcup\{\sd\}}_{\cP\times \cT}$. 
 \end{theorem} 
\begin{proof}[Proof of \cref{coroutil1D}]  The idea is to apply the same process as for the proof of \cref{proputilefin1D} for each system $F^{\sA_{k,1}\sqcup \sA_{k,2}\sqcup\{\sd\}}_{\cP\times \cT}$ among $1 \le k \le N$. This process defined $\eta>0$, a subset $\tilde \cP\subset \cP$, and for $p_o\in\tilde  \cP$, the subsets  $ \cS_{p_o}$, $ \cE_{p_o}(\delta)$  and 
 $B_{p_o}(t_o,\delta)$ of $\cT$.   The proof was done by showing \cref{CS Ep dense}.  
Now we choose  $\eta>0$ suitable for \cref{startrianglesquare}  applied with every  $F^{\sA_{k,1}\sqcup \sA_{k,2}\sqcup\{\sd\}}_{\cP\times \cT}$, among $1 \le k \le N$. 
Then, for every $1\le k\le N$, we define   $\tilde \cP^k\subset \cP$, and for $p_o\in\tilde  \cP^k$, the subsets  $ \cS_{p_o}^k$, $ \cE_{p_o}^k(\delta)$  and 
 $B^k_{p_o}(t_o,\delta)$ of $\cT$ for the system $F^{\sA_{k,1}\sqcup \sA_{k,2}\sqcup\{\sd\}}_{\cP\times \cT}$.  As each $\tilde \cP^k$ has full Lebesgue measure, the following set has full measure:
 \[\tilde \cP := \bigcap_k \tilde \cP^k\; .\]
 Let us fix $p_o\in \tilde \cP$.   Similarly it suffices to show that $\bigcup_{0< \delta< \eta^{1+\theta} } \prod_{k=1}^N \cE^k_{p_o}(\delta)$ has full Lebesgue measure. 
Likewise we define the sequence  $\delta_n:=  2^{-n} \cdot \eta ^{ 1+\theta }$, for $n\ge 0$.    Then it suffices to show that $\bigcup_{n  } \prod_{k=1}^N \cE^k_{p_o}(\delta_n)$ has full Lebesgue measure.  Similarly this indeed follows from the Lebesgue density theorem since for every $(t_1, \cdots, t_N)$ in the full subset $\cS_{p_o}^1\times \cdots \times  \cS_{p_o}^k\subset \cT^N$,   it holds:
\[  \liminf_{n\to \infty }         \frac{\leb (  \prod_{k =1}^N   B(t^k_o, \delta_n)   \cap  \prod_{k =1}^N \cE^k_{p_o}(\delta_n)   )}{ \leb \prod_{k =1}^N  B(t^k_o, \delta_n) }  \ge 
  \prod_{k =1}^N      \liminf_{n\to \infty }    \frac{\leb (   B(t^k_o, \delta_n)   \cap   \cE^k_{p_o}(\delta_n)  )}{ \leb B(t^k_o, \delta_n) },  
  \]
which  is positive by \cref{mesurepleineposition21D}.
\end{proof}

To finish this subsection, let us prove \cref{v positive} on the positiveness of the function $v$. To this end, we notice: 
  
  \begin{fact} \label{vestusc}
  The map  $v$ is upper semi-continuous.
 \end{fact} 
 
 \begin{proof}
 Let $K_{s} := \{ \su \in \arr \sA_2 :  \bar y^\su_s=0\}$. We notice that $s\mapsto K_s$ is upper-semi continuous for the Hausdorff topology. Indeed, given an open neighborhood $U$ of   $K_s$, the continuous  function $\su\mapsto | \bar y^\su_s|$ is positive on the compact subset $\arr \sA_2\setminus U$ and so bounded from below by a positive constant. Then for $s'$ close to $s$, the function $\su\mapsto |\bar y^\su_{ s'} |$ is also positive  on $\arr \sA_2\setminus U$  and so $K_{s'}\subset U$.
  
  This implies the fact. Indeed,  for $U$ small, we have that $\sup_U  |  \partial_p \bar y^ \su_s | $ is close to $v(s)$, and so for $s'$ close to $s$, we have that $\sup_U  |  \partial_p \bar y^ \su_{s'}  | $ is close to $v(s)$. This proves the upper semi-continuity because  
 $v(s')$ is at most $\sup_U  |  \partial_p \bar y^\su _{s'}  | $ as $K_{s'}\subset U$. 
 \end{proof} 
 
 Since every upper semi-continuous map is measurable, the map $v$ is measurable. We now proceed to the proof of \cref{v positive}.

\begin{proof}[Proof of \cref{v positive}]
By  \emph{(Tr)}  and by the Fubini theorem,   for a.e. $p_o \in \cP$, the following is true. For a.e. $t_o \in \cT$, the differential $\partial_t   (\cJ^1_{p_o} ( \phi_{1,t}  , \phi_{2,t} ))$ is invertible at $t_o$. Let $(p_o,t_o)$ be such a parameter.   
   Then, by  the local inversion theorem, a neighborhood of $t_o$ in $\cT$ is foliated by curves $\cF$ on which   $t\in \cF \mapsto ( \phi_{1,t}(p_o)  ,  \phi_{2,t} (p_o) , \partial_p  \phi_{1,t} (p_o)) \in  \R^3$ is constant and 
   $t\in \cF \mapsto \partial_p  \phi_{2,t} (p_o)  \in \R$ is a diffeomorphism. 
 Using again the Fubini Theorem on charts of this foliation, it suffices to show that on each leaf $\cF$, the function $v$ is positive Leb. a.e.  
 Let   $t_1 \in \cF$.  By  $\emph{(Bl)}$,   there are   $(\su_1,\su_2)  \in \arr \sA_1 \times  \arr \sA_2$ such that  $ \bar y^{\su_1}_{t_1} (p_o) = \bar y^{\su_2}_{t_1}(p_o)=0$. 
Then, by $\emph{(Un)}$, for every $(p,t)\in \cP\times \cT$ and   $j = 1,2$, we have:
 \[\bar y^{\su_j}_{t} (p) = \bar y^{\su_j}_{t_1} (p)  +   \phi_{j,t} (p) - \phi_{j,t_1} (p) \, . \]    
   Hence for every $t\in \cF$, we have $\bar y^{\su_2}_{t} (p_o)=0$ and:
    \[ \partial_t \partial_{p} \bar y^{\su_2}_{t} (p_o) = \partial_t (\partial_p \bar y^{\su_2}_{t_1} (p_o)  +  \partial_p  \phi_{2,t} (p_o) - \partial_p \phi_{2,t_1} (p_o))= 
    \partial_t   \partial_p  \phi_{2,t} (p_o) 
     \; .\]     
    Hence the derivative of  $\partial_{p} \bar y^{\su_2}_{t} (p_o)$   along $\cF$  is non-zero almost everywhere. Consequently  $\partial_{p} \bar y^{\su_2}_{t} (p_o)$ and so $v$ is non zero for Leb. a.e. $t\in \cF$.    
 \end{proof}

\subsection{Prevalence of conditions $(\star), (\triangle),(\square)$}
\label{sec:prevalence}

 In this subsection we proceed to the:  
 \begin{proof}[Proof of \cref{mesurepleineposition21D}]    Let us  first simplify the expression of $\cE_{p_o}(\delta)$.

\begin{fact}
We have $\cE_{p_o}(\delta)   =\Omega_{p_o}(\delta) $ where: 
\begin{multline*}
\Omega_{p_o}(\delta) : =\Big\{ t\in \cS_{p_o}:  \exists \,  \sw_1 \in  \sA_1^* , \sw_2 \in  \sA_2^*   \text{ such that }  
\left|  \partial_p \bar y^ {\sw_2} _{p_o,t}     \right| \ge \tfrac12 v(p_o,t )\; \qand \forall j = 1,2, 
\\ 
\frac  C{2000} \le \frac{ |  \partial_ y  \cY^{\sw_{j} }_{p_o,t }(0,  y ^{\sw_{j} }_  {p_o,t})   |} {\delta }\le\frac  1{1000}  \qand
 \bar y^ {\sw_j} _{p_o,t}   \in  \partial_ y  \cY^{\sw_j}_{p_o,t} (0,  y^{\sw_j}_{p_o,t} )\cdot     E_j (\eta)     \Big\}  \, ,\\
 \text{with} \qquad  E_1(\eta):= [\eta-\eta^2,\eta +\eta^2]\qand E_2(\eta):=[-\eta^2,\eta^2].   
  \end{multline*} 
\end{fact}

\begin{proof}
This fact states that the second half of $(\triangle)$ is automatic. Indeed,  given  $t\in \Omega_{p_o}(\delta) $ satisfying the definition with  $\sw_1, \sw_2$, for every $j=1,2$, we pick $m_j$ minimal such that
\[ \frac{ \mu_{p_o}^{m_j}}{\Upsilon^{\sw_j}_{p_o,t}} \cdot   \partial_ y  \cY^{\sw_{j} }_{p_o,t }(0,  y ^{\sw_{j} }_  {p_o,t})    >   \frac23 \; .\]
  Since $\mu_{p_o} \in   (-1.023,-1)$, by minimality we have:
\[ \frac{7}{10}  > \frac23 \cdot \mu_{p_o}^{2}> 
\frac1{\Upsilon^{\sw_j}_{p_o,t}} \cdot   \partial_ y  \cY^{\sw_{j} }_{p_o,t }(0,  y ^{\sw_{j} }_  {p_o,t})   \cdot \mu_{p_o}^{m_j} >   \frac23    \; .\]  
   \end{proof}   
   Thus by this fact, to obtain \cref{CS Ep dense3C1} (and so prove the lemma),   it suffices to show that:
 \begin{equation}\label{eq 1 pie2C1}
  \liminf_{\delta \to 0} \frac{\leb (B_{p_o} (t_o, \delta) \cap \Omega_{p_o}  (\delta ) ) }{   \leb\,   B_{p_o} (t_o, \delta)  }    > 0  
  \; .\end{equation}

 To this end, we introduce the notation $\sw_j(\delta, s_o)$. 
 By assumption $\emph{(Bl)}$ and by continuity of  the map $ \su_2  \in   \arr \sA_2  \mapsto (  \bar y^{\su_2}_{s_o}  ,  \partial_p  \bar y^{\su_2}_{s_o} )$, 
 there are  $\su_1  (s_o)  \in \arr \sA_1$ and   $\su_2 (s_o)  \in \arr \sA_2 $ such that:
\[  \bar y^{\su_1}_{s_o} =  \bar y^{\su_2}_{s_o}   =0  \qand \left|   \partial_p  \bar y^{\su_2}_{s_o}   \right|=v(s_o)\; .\]
For every $j = 1,2$ and $\delta>0$,   let us denote by  $\sw_j(\delta,s_o)$   the minimal suffix of  $\su_j(s_o)$  such that: 
\begin{equation}   
 |\partial_ y  \cY^{\sw_j(\delta,s_o)}_{s_o  }(0, y ^{\sw_j(  \delta, s_o) }_  {s_o }) |   \le \frac{\delta}{1001}     \, .
\end{equation}  
Then by \cref{DefC}, we have:
\begin{equation} \label{inegaliteCdeltaC1} 
C\cdot\frac{\delta}{1001} \le  |\partial_ y  \cY^{\sw_j(\delta,s_o)}_{s_o  }(0, y ^{\sw_j(  \delta, s_o) }_  {s_o }) |   \le \frac{\delta}{1001}  \, .
\end{equation}    
We set:
 \[V_{p_o} (t_o,\delta)  := \left\{ t \in   B_{p_o} (t_o, \delta)  :   \,  \bar y^{ \sw_j(\delta,s_o)}_{p_o,t}   \in   \partial_ y \cY ^{ \sw_j(\delta,s_o)}_{p_o,t}\left(0,y^{ \sw_j(\delta,s_o)}_{p_o,t}\right)    \cdot E_j(\eta) \; ,    \text{ for } j\in \{1,2\}  \right\} \; . \]
The following can be shown   similarly to \cref{prevalenceab}. We will generalize and prove  this lemma in the next section as \cref{Pour stars}.
 \begin{claim} \label{limsupVdeltaC1} 
We have: $ \liminf_{\delta\to 0}\frac{\leb\,  V_{p_o} (t_o,\delta) }{\leb\,  B_{p_o} (t_o, \delta) } >0 $. 
\end{claim} 

Let us first show that \cref{limsupVdeltaC1} implies  \cref{eq 1 pie2C1}.
  To this end, it suffices to show that when $\delta$ is small:
  \[\Omega_{p_o}  (\delta)   \cap  B_{p_o} (t_o, \delta) \supset V_{p_o}  (t_o,\delta) \cap \cS_{  p_o} \, .    \]
As $y ^{\sw_{j}(\delta,s_o) }_  {p_o,t}\to  y ^{\sw_{j}(\delta,s_o) }_  {s_o }$ when $t\to t_o$, 
the uniform distorsion bound given by \cref{prop distAL}  implies:
\[\sup_{t\in B(t_o, \delta) }  \left| \log \frac { \partial_ y  \cY^{\sw_{j}(\delta,s_o) }_{p_o,t }(0,  y ^{\sw_{j}(\delta,s_o) }_  {p_o,t})   }{  \partial_ y  \cY^{\sw_{j}(\delta,s_o) }_{s_o }(0,  y ^{\sw_{j}(\delta,s_o) }_  {s_o })   }\right|  \to 0\quad \text{when } \delta\to 0\; .\]
Hence by  \cref{inegaliteCdeltaC1}, for $\delta$ sufficiently small,  it holds: 
\begin{equation}\label{triangle rafine2}   \frac C{2000} \le \frac{ | \partial_ y  \cY^{\sw_{j}(\delta,s_o) }_{p_o,t }(0,  y ^{\sw_{j}(\delta,s_o) }_  {p_o,t})  | }\delta \le \frac1{1000}  \; ,\quad \forall t\in B_{p_o} (t_o, \delta)    \; .\end{equation}  
Since  $v(s_o)>0$  and   since
\[\lim_{\delta\to 0} \inf_{t \in B_{p_o} (t_o, \delta)  } |  \partial_p \bar y^{\sw_2(\delta,s_o)}_{p_o,t}  | = \lim_{\delta\to 0} |  \partial_p \bar y^{\sw_2(\delta,s_o)}_{s_o}   |=v(s_o) , \]
  for any $\delta>0$ small and every  $t\in B_{p_o}(t_o, \delta)$,   we have that $|  \partial_p \bar y^{\sw_2(\delta,s_o)}_{p_o,t} |  \ge \tfrac23 v(s_o )$
  which is larger than $\frac12 v(p_o,t )$  as  $v$ is upper-semi continuous. 
 Thus $V_{p_o} (t_o,\delta) \cap \cS_{p_o} \subset \Omega_{p_o} (  \delta)$ when $\delta$ is small enough and so \cref{limsupVdeltaC1} (and since $\cS_{  p_o}$ has full measure) implies \cref{eq 1 pie2C1}, which ends the proof of \cref{mesurepleineposition21D}.  
   \end{proof}

\subsection{Construction of the $C^1$-paraheterocycle  from renormalization}\label{Construction C1 parablender}
  In this subsection we proceed to the:
  
 \begin{proof}[Proof of \cref{startrianglesquare}]  
 Let $\eta>0$ be small and $\delta \le     \eta ^{ 1+\theta}$ with $\theta := \max_s  \frac{ 2\log|\mu_s |}{\log |\Lambda_s | -\log|\mu_s |}$.
 Let $s_o=(p_o,t_o)\in \cS$ be satisfying $(\star)$, $(\triangle)$ and $(\square)$ with integers $m_1,m_2$, words $\sw_1 \in \sA^*_1$, $\sw_2 \in \sA^*_2$ and:
  \[ \sb_j :=   \sd^{m_j} \cdot  \sw_j \, , \quad   \sb_{2+j }:=  \sd^{m_j+1} \cdot \sw_j \cdot\sd\quad    \forall j = 1, 2 \qand \sB:= \{ \sb_1, \sb_2,  \sb_3,   \sb_4\}   \, . \]
 Let us show that the system  $\{(F^\sB_{p,t_o})_{p \in \cP}, (F^\sd_{p,t_o})_{p \in \cP}   \}$ can be renormalized as a  $C^1$-paraheterocycle. \\

\noindent \underline{Definition of the renormalization}:	
 Recall that $s_o=(p_o,t_o)$ has been fixed. Let us reparametrize all the families depending on $s$ by this function of~$q\in [-1,1]$:
 \[  s= S(q) := (p_o+   \eta\delta\cdot q,t_o)\text{ for }q\in  [-1,1].\]
 This reparametrization identifies $s_o$ to $0$. 
   
Put $H(X,Y):= (\eta^2  \delta   X, \eta  \delta    Y) $ ,  and for every $\sc\in \sB\sqcup \{\sd\}$ let:
\begin{itemize}
\item $\cR  B^\sc_{q}  :=B^\se \cap  H^{-1} \circ (F^\sc_{q})^{-1} \circ H (B^\se)$ ,
\item $\cR  F^\sc_{q}  :=H^{-1} \circ F^\sc_{q}  \circ H |\cR  B^\sc_{q} $.
  \end{itemize} 
 \noindent \underline{$C^1$-estimates}:	As $\eta$ is small, the family    $(H^{-1} \circ F^{\sd}_q  \circ H |B^\se)_q$ is $C^1$-close to the constant family equal to:
 \[(x,y)\in B^\se\mapsto (\Lambda_{ 0} \cdot x, \mu_{ 0}\cdot  y)\; .\]
  Indeed, by \emph{(Dil)}, we have  $F^\sd_q= (\Lambda_{ 0} \cdot x, \mu_{ 0}\cdot  y +\nu \cdot x) +o(1)$ for a certain $\nu$ and so $H^{-1} \circ F^{\sd}_q  \circ H(X,Y)$ is equal to $(\Lambda_{ 0} \cdot X, \mu_{ 0}\cdot  Y +\nu  \cdot \eta\cdot  X) +o(1)$. 
   
This implies that $\cR  B^\sd_{q}$  equals $H^{-1} \circ (F^\sd_{q})^{-1} \circ H (B^\se)$.   From this we deduce:
 \begin{fact}\label{preestimeRFd}
 The set $\cR B^\sd_q $ is a sub-box close to 
$[-\Lambda_{0}^{-1} , \Lambda_{0}^{-1}]\times [-\mu^{-1}_{0},\mu^{-1}_{0}]$. Also  $\cR F^\sd_q$  is an expanding transformation $C^1$-close to $(x,y)\in \cR B^\sd_q \mapsto (\Lambda_{ 0} \cdot x, \mu_{ 0}\cdot  y)$. Moreover  it satisfies $\emph{(Dil)}$ and depends $C^3$ on $q$ close to $0$
 \end{fact}

 By the second part of $(\triangle)$ and by $\emph{(Dil)}$ which asserts that  $\mu_p \in (-1.023,-1)$, we have:
\begin{equation} \label{estim lambda}
 \lambda^{\sb_j}:=   \frac{\mu_{s_o}^{m_j}}{\Upsilon^{\sw_j}_{s_o}}  \cdot \partial_ y  \cY^{\sw_j}_{s_o} (0,  y^{\sw_j}_{s_o})\in\left(\frac23,  \frac7{10}\right) \qand 
 \lambda^{\sb_{2+j}}:=   \mu_{s_o}^{ 2} \cdot  \lambda^{\sb_j}\in\left(\frac23,  \frac8{10}\right)\; . \end{equation} 
 Let us also define:
 \[ Y^{\sb_1} _q  :=  \frac{\bar y^{\sw_1} _q }{\delta \cdot \eta}  \, , \quad  Y^{\sb_2} _q  :=  \frac{\bar y^{\sw_2} _q }{\delta \cdot \eta}  \, , \quad  Y^{\sb_3} _q  :=   \mu_{s_o}  \cdot  Y^{\sb_1} _q  \qand  Y^{\sb_4} _q  :=  \mu_{s_o}  \cdot  Y^{\sb_2} _q  \; . \] 
By $(\star)$,  the first part of $(\triangle)$ and $\emph{(Dil)}$, it holds:
\begin{equation}\label{bound Ysw}
\forall j = 1, 3 \, , \quad  | Y^{\sb_j} _q  |  \in \left( \frac{1-\eta}{2000}  C ,    \frac{1+\eta }{500}  \right)  \qand  \forall j = 2,4 \, ,    \quad     | Y^{\sb_j} _q |  <  \frac{ \eta }{500}         \; .
\end{equation} 
for $q$ close to 0.
In the next \cref{sec:estimC1pararepresentation},  we will prove the following:
\begin{proposition}\label{estimC1pararepresentation}
 If $\eta$ is sufficiently small, for any $\delta \in (0, \eta ^{ 1+\theta })$ the following property holds true. 
For any $s_o\in \cS $ satisfying  $(\star)$-$(\square)$-$(\triangle)$ with $(\sw_j, m_j)_j$ defining a set $\sB$,
  for any $\sb \in \sB$ and $q\in [-1,1]$, the set $\cR  B^\sb_{q}$ is a vertical box and  the map $\cR F_{q}^\sb$  is a  hyperbolic transformation which depends smoothly  on $q$ close to $0$.  
Moreover its representations form a family  $(\cR\cX^\sb_q,\cR\cY^\sb_q)_q$ which satisfies the following estimates in the $C^1$-norm of functions of $(X,Y,q)$ when $\eta$ is small:
\[ 
\cR\cX^{\sb} _q (X,Y) = o(1)\qand  \cR\cY^{\sb}_q (X,Y) = Y^\sb_q + \lambda^\sb\cdot  Y+o(1) \, .  \] 
More precisely, the  $o(1)$ denotes functions of $(X,Y,q)$ which are  uniformly $C^1$-small among all  $s_o\in \cS$ satisfying  $(\star)$-$(\square)$-$(\triangle)$   and  $\delta \in (0, \eta ^{ 1+\theta } )$ when $\eta\to 0$.

 \end{proposition} 
Hence by \cref{estim lambda,bound Ysw}, the range $\{(X,\cY^\sb_q(X,Y)): X,Y\in I\}$ of each  $\cR F^{ \sb}_q$ contains the following domain:
\[ R:= I\times (- \tfrac12, \tfrac12)\]
Let $\cJ^1_0 R$ be the subset of $\cJ^1_0\R^2$ formed by $C^1$-jets of families of points $ z_\cQ$ such that  $z_0\in R$.  Note that for every $\sb \in \sB$,  the inverse of $\cJ_0^1 \cR F^{ \sb}_\cQ$    is defined on $\cJ^1_0 R$. Also, when $\eta$ is small, 
the restriction  $(\cJ_0^1 \cR F^{ \sb}_\cQ)^{-1}| \cJ^1_0 R$ is $C^1$-close to: 
\[  (\cJ^1_0x_\cQ, \cJ^1_0y_\cQ)\in \cJ^1_0 R\mapsto \frac{1}{\lambda^{\sb}}   \left(0,   \cJ^1_0y_\cQ-  \cJ^1_0Y^{\sb} _\cQ\right)\; .\]
 \noindent \underline{Covering property:}	
  We identify $\cJ^1_0 \R$ with $\R^2$ via $(a+bq)  \mapsto (a,b)$. 
For $\eta$ small, we obtain:
  \begin{lemma}\label{existence matrix}
  There exists a positive constant  $ K$   independent of $ (\eta,\delta, s_o)$ such that the following holds true.
Depending on $(\eta,\delta,s_o)$, there is a linear map $\Psi$ of $\cJ^1_0\R \approx \R^2$ which sends $(1,1)$ to $   \cJ^1_0Y^{\sb_1} _\cQ$   and  $(1,-1)$ to $  \cJ^1_0Y^{\sb_2} _\cQ$, such that:
  \[ \|\Psi\| \le K   \qand \|\Psi^{-1} \|  \le  \frac{K}{\min(v(s_o),1) } \; .\]
   \end{lemma} 
   \begin{proof}
   Here is an immediate consequence of \cref{lem_distAL} \cpageref{lem_distAL}:
  \begin{fact}
There is $V>1$ such that for every $(p_o,t_o) \in \cP\times \cT$, for every $\sw \in \sA^*_1 \sqcup \sA^*_2$, it holds:
\[ |\cJ^1_{p_o}    \bar y ^\sw _{ t_o}  | \le  V\; . \]
\end{fact}
Hence  the matrix  $[ \cJ^1_0Y^{\sb_1} _\cQ, \cJ^1_0Y^{\sb_2} _\cQ]$  has all its entries with absolute value at most $V$. Also by \cref{bound Ysw} and by $(\square)$, the matrix  $[ \cJ^1_0Y^{\sb_1} _\cQ, \cJ^1_0Y^{\sb_2} _\cQ]$    
  has its diagonal  with one term with  absolute value in  $[(1-\eta)C/2000 , (1+\eta)/500]$ and another term with  absolute value in $[v(s_o)/2, V]$. On the other hand, the upper right term and the lower left term  have  absolute values respectively smaller than $ \eta/500$ and $V$. Thus the determinant of  $[ \cJ^1_0Y^{\sb_1} _\cQ, \cJ^1_0Y^{\sb_2} _\cQ]$ has  absolute value larger than $Cv(s_o)/5000$ when $\eta$ is small and so the inverse   of  $[ \cJ^1_0Y^{\sb_1} _\cQ, \cJ^1_0Y^{\sb_2} _\cQ]$  has all its entries with absolute value less than $5000 V / C v(s_o)$. We just take $K:= 2 \max ( V ,  5000 V / C)$ to conclude. 
  \end{proof}

  Now let us verify the criterium of \cref{Cr parablender criterium}.     Let $B$ be the  ball of radius $1/2$  in  $\cJ^1_0 \R\approx \R^2$. We define the following open subsets of $\cJ^1_0\R^2$:
    \[V^{\sb_1} := B\times  \Psi  ( (1,1) +  \lambda^{\sb_1}  \cdot (-2,2)^2) \qand  
    V^{\sb_2} := B\times  \Psi  ( (1,-1) +  \lambda^{\sb_2}  \cdot (-2,2)^2)\; .\]
    \[V^{\sb_3} := B\times  \Psi  ( ( \mu_{s_o}, \mu_{s_o}) +  \lambda^{\sb_3}  \cdot (-2,2)^2) \qand  
    V^{\sb_4} := B\times  \Psi  ( ( \mu_{s_o},-\mu_{s_o}) +  \lambda^{\sb_4}  \cdot (-2,2)^2)\; .\]
           We recall that $\lambda^\sb \in (2/3,8/10)$ by \cref{estim lambda} for every $\sb \in \sB$.  Hence we have:
    \[V^\sB:= \bigcup_{\sb \in \sB} V^\sb\supset  B\times  \Psi ( (-\tfrac{7} 3 ,\tfrac{7} 3 )^2 )   \; .\]
On the other hand, each $V^\sb$ is included in $B\times \Psi((-4,4)^2)$. Also with $p_1: \R^2\to \R$ the first coordinate projection and $R(x,y):= \tfrac 12 (x+y, x-y)$, it holds $\Psi=  [ \cJ^1_0Y^{\sb_1} _\cQ, \cJ^1_0Y^{\sb_2} _\cQ]\circ R$. Thus for every $u\in (-4,4)^2$:
\[\| p_1\circ \Psi  (u) \|\le \| [Y^{\sb_1},Y^{\sb_2}]\|\cdot \|R\| \cdot \|u\|\le \frac3{500} \|u\| <\frac14  \quad \text{by \cref{bound Ysw}}\; .\] 
  Also  the range of $\cR F^{ \sb}_q$ contains $I \times (- \tfrac12, \tfrac12)$ by  \cref{estim lambda,bound Ysw}. Thus $V^\sb$ is included in the range of $\cJ^1_0 \cR F^\sb_\cQ$. Moreover, note that by \cref{estimC1pararepresentation},  for every $\sb \in \sB$:
  \[ (\cJ^1_0 \cR F^{\sb}_\cQ)^{-1} (V^{\sb } )=   \{0\} \times \Psi ( (-2,2)^2) +o(1) \Subset  V^\sB\; .\]
  Hence the criterium of \cref{Cr parablender criterium} is satisfied for $\eta$ sufficiently small and so $(\cR F^\sb_\cQ)_{\sb \in \sB}$ is a $C^1$-parablender with activation domain containing  $0$.  \\

Then the next lemma achieves the proof of the proposition. \end{proof}
   \begin{lemma} 
   The hyperbolic sets  of $F_{s_o}^{\sA_o}$  and $\cR F_{s_o}^{\sB}$   are homoclinically related. \end{lemma} 
    \begin{proof}
As the parameter $s_o$ is fixed here, we omit to denote it in index in the following. We now use the formalism introduced in  \cref{sectionrenormalization}.
Let  $\Lambda \subset B^\se$ be the hyperbolic set of $F^{\sA_o}$ and $\tilde \Lambda \subset \sA^\Z \times B^\se$ be the induced hyperbolic set of $\tilde F^\sA$. Also let $\cR \Lambda \subset B^\se$ be the hyperbolic set of $\cR F^\sB$ and  $\widetilde {\cR \Lambda} \subset \sB^\Z \times B^\se$ be the hyperbolic set of $\widetilde {\cR F^\sB}$. Finally let $\tilde \Lambda' \subset \sA^\Z \times B^\se$ be the union of the $M$ first iterates under $\tilde F^\sA$ of $\tilde H(\widetilde {\cR \Lambda})$, where $\tilde H: (\sa, z)\mapsto (\sa, H(z))$ and with $M\ge 1$ the maximal length of the words in $\sB$; it is a hyperbolic set of $\tilde F^\sA$.

  We first show that $W^u (\tilde{\Lambda})$   intersects transversally  $ W^s (\tilde \Lambda' )$. 
Let us fix $\ss'  \in \overrightarrow{\sB}$.
Notice that $H(W^{\ss'})$ is a segment of a vertical curve included in a small neighborhood of   $0$, thus also in an activation domain of the blender $F^{\sA_o}$. Hence there is $\su = (\su_i)_{i<0}  \in \overleftarrow{\sA_o}$ such that the horizontal curve  $W^\su$ intersects $H(W^{\ss'} )$.  As  $W^\su$ has its tangent spaces in $\chi_h$ and  $H(W^{\ss'})$  has its tangent spaces in $\chi_v$, this intersection is transverse. Let $\sa = (\sa_i)_{i \in \Z}  \in \sA^\Z$  defined by $\sa_i = \su_i$ when $i<0$ and such that $(\sa_i)_{ i \ge  0}$ is the image of $\ss'$ by the canonical injection $\overrightarrow{\sB} \hookrightarrow  \overrightarrow{\sA} = \sA^\N$. Then $\{\sa\}  \times  W^\su \subset W^u (\tilde{\Lambda})$ intersects transversally  $\{\sa\} \times H(W^{\ss'} ) \subset W^s(\tilde H(\widetilde {\cR \Lambda})) \subset W^s (\tilde \Lambda' )$.   

 We now show that    $ W^u (\tilde \Lambda' )$  intersects transversally $W^s (\tilde{\Lambda})$. 
As  the blender  $\cR F^\sB$  has its activation domain which contains the source $0$, there exists $\su=(\su_i)_{i<0} \in \arr \sB$ such that $W^\su\ni 0$.  Observe that  $H(W^\su)\ni 0$ is transverse to the weak unstable direction of the source, which is $\{0\}\times \R$. Hence by the inclination lemma, when $k\ge 1$ is large, the iterate $(F^\sd)^k$ sends $H(W^\su)\cap B^{\sd^k}$ to a curve which is close to $W^{uu}(0)$. As $W^{uu}(0)$ intersects transversally any $W^\ss$, for $\ss=(\ss_i)_{i\ge 0} \in \avv \sA$, the curve  
$(F^\sd)^k(H(W^\su)\cap B^{\sd^k})$ intersects transversally $W^\ss$ at a certain point $Q$. Finally, we observe that  $W^s (\tilde{\Lambda})$ intersects transversally   $ W^u (\tilde \Lambda' )$
at  $(\sa, Q)$ where $\sa=(\sa_i)_i$ with $\sa_i= \ss_i$ for $i\ge 0$, $\sa_i= \sd$ for $-k\le i < 0$ and $\sa_i= \su_{i+k}$ for $i<-k$. 
 \end{proof}
 
 \subsection{Well definitiveness and bound on the renormalization}\label{sec:estimC1pararepresentation}
 In this subsection we prove  \cref{estimC1pararepresentation}. 
  \begin{proof} 
 For every $\sb_j \in \{\sb_1, \sb_2\}$,   we consider:
\begin{itemize}
\item $\cR  B^{\sd\cdot \sb_j}_{q}  :=B^\se \cap   H^{-1} \circ (F^{\sd\cdot \sb_j}_{q})^{-1} \circ H (B^\se)$,
\item $\cR  F^{\sd\cdot \sb_j}_{q}  :=H^{-1} \circ F^{\sd\cdot \sb_j}_{q} \circ H |\cR  B^{\sd\cdot \sb_j}_{q} $,
\item $ Y^{\sd\cdot \sb_j} _q=  Y^{\sb_j} _q$ and  $\lambda^{\sd\cdot \sb_j}  :=\mu_{s_o}  \cdot \lambda^{\sb_j} $.
 \end{itemize}

Let us prove the following:
\begin{claim}\label{estime b1b2}
When $\eta$ is small,  for any $\sb \in  \{ \sb_1, \sb_2 , \sd \cdot \sb_1, \sd \cdot \sb_2 \}$ and $q\in [-1,1]$, the set $\cR  B^\sb_{q}$ is a vertical box and  the map $\cR F_{q}^\sb :=  H^{-1} \circ F^\sb_q\circ H  | \cR  B^\sb_{q} $  is a  hyperbolic transformation which depends smoothly on $q$ close to $0$.  
Moreover their representations form families 
$(\cR\cX^\sb_q,\cR\cY^\sb_q)_q$ which satisfy the following estimates in the $C^1$-norm of functions of $(X,Y,q)$ when $\eta$ is small:
\[ \cR\cX^{\sb} _q (X,Y) = o(1)\qand  \cR\cY^{\sb}_q (X,Y) =  Y^{\sb} _q+ \lambda^{\sb} \cdot  Y+o(1)\; .  \] 
 \end{claim} 
\begin{proof}[Proof of \cref{estime b1b2}] Let $j\in \{1,2\}$,  $m\in \{m_j,m_j+1\}$, $\sw=\sw_j$, $\sm:= \sd^m$ and $\sb= \sm\cdot \sw$.  

By \cref{prop_compo_star_exp}, the composition  $ F_q^\sm := (F_q^\sd)^{  m}$ is an expanding transformation; let $B^\sm_q$ be its domain. 
Then  by \cref{prop_compo_star_mixed},  the composition $ F_q^{\sb} :=   F_q^\sw \circ F_q^\sm$ is a  transformation. In particular $F_q^\sb$ satisfies the cone condition and its domain   $B_q^\sb$ is a sub-box while its range  $F_q^\sb (  B_q^\sb )$
is a horizontal box.

 \begin{lemma}\label{unique intersection}For every $(x_2,y_0)\in [-{\eta^2 \cdot \delta}, {\eta^2 \cdot \delta}]\times [-{\eta \cdot \delta}, {\eta \cdot \delta}] $, the plane $\R\times \{(y_0,x_2)\}\times \R$ intersects the graph of $F_q^{\sb}$ at a unique point $(\cX^{\sb}_q (x_2,y_0) , y_0, x_2, \cY^{\sb}_q (x_2,y_0))$.
\end{lemma}

We postpone the proof of \cref{unique intersection} to the end of the section. For $(X ,Y ,q)\in [-1,1]^3$, let: 
\[\cR \cX^{\sb}_q (X ,Y ) := \frac1{ {\eta^2 \cdot \delta}} \cX^{\sb}_q ( \eta^2 \cdot \delta\cdot  X ,\eta \cdot \delta\cdot  Y )\qand \cR \cY^{\sb}_q (X ,Y ) := \frac1{\eta \cdot \delta}   \cY^{\sb}_q (\eta^2\cdot \delta\cdot  X ,\eta\cdot \delta\cdot  Y )\; .\]
The following will be proved and generalized in \cref{C1estimater}:
 \begin{lemma}\label{C1estimate} For the $C^1$-norm of functions of $(X,Y,q)\in [-1,1]^3 $, it holds:
\[ 
\cR\cX^{\sb} _q (X,Y) = o(1 )
\qand  \cR\cY^{\sb}_q (X,Y) = Y^{\sb} _q+ \lambda^{\sb}\cdot  Y+o(1)\; .
 \]
\end{lemma}
Let:
\[ \cR \tilde B^\sb_q:= \{(\cR \cX^\sb_q (X,Y),Y):  X,Y \in [-1,1]\} \; . \]
\cref{C1estimate} implies immediately that  $\cR \tilde B^\sb_q$ is a  vertical box.  Let us show that $\cR \tilde B^\sb_q$ is  equal to $\cR B^\sb_q=B^\se \cap H^{-1} (B^\sb_{q} ) \cap H^{-1} \circ (F^\sb_{q})^{-1} \circ H (B^\se)$.
First note that:
\begin{fact}\label{FactC1estimate}  $\cR \tilde B^\sb_q= \{(X,Y)\in B^\se \cap H^{-1} (B^\sb_q\setminus \partial ^ u B^\sb_q):  p_x \circ H^{-1}\circ  F^\sb_q\circ H(X,Y)  \in  [-1,1]\} \; . $ \end{fact} 
\begin{proof}  This follows from the following chain of equivalence:
\[(X,Y) \in \cR \tilde B^\sb_q \quad \Leftrightarrow \quad  (X,Y)\in B^\se \quad \&\quad  \exists X_1 \in [-1, 1]\text{ s.t. }  X = \cR\cX^\sb_q (X_1,Y) \]
\[ \Leftrightarrow  (X,Y)\in B^\se \quad \&\quad  \exists X_1 \in [-1, 1]\text{ s.t. }  \eta ^2 \delta X = \cX^\sb_q (\eta ^2 \delta  X_1,\eta  \delta Y) \]
\[ \Leftrightarrow  (X,Y)\in B^\se \quad \&\quad    p_x\circ H^{-1}\circ F^\sb_q \circ H ( X, Y)\in [-1,1]\; . \] 
Then, in particular, $H(X,Y)$ is in the domain $B^\sb_q$ of $F^\sb_q$. 
\end{proof}
  It remains only to show that 
$ \cR F^\sb_q( \cR \tilde B^\sb_q)\subset B^\se\setminus \partial^u B^\se$ to obtain that $\cR \tilde B^\sb_q=\cR  B^\sb_q$. 
This together with \cref{unique intersection} also implies that $\cR F_q^\sb( \cR B^\sb_q)$ is a horizontal box. Recall that by \cref{bound Ysw}:
 \begin{equation}\label{bound Yswbis}
 \frac{1-\eta }{2000}  C     <  | Y^ {\sb_1} _{s_o}  | <      \frac{1+\eta }{500}    \qand   |Y^ {\sb_2} _{s_o} |  <    \frac{ \eta }{500}     \; .
\end{equation} 
Also by the second half of  $(\triangle)$, we have $\lambda^{\sb_j}\in \left(\frac23,  \frac7{10}\right)$, while $|\mu_{s_o}|<1.023$ by $\emph{(Dil)}$.  
Thus:
\begin{equation}\label{estime hauteur} 
  |Y^ {\sb_j} _{s_o}  |  +    |\lambda^{\sb_j}|   <0.8<1\qand 
 |Y^ {\sb_j} _{s_o}  |  +    |\mu_{s_o}\cdot \lambda^{\sb_j}| <0.8  <1
\; .
\end{equation}
Consequently, by  \cref{C1estimate} ,  $H^{-1} \circ F^\sb_q \circ H $  sends $\cR \tilde B^\sb_q$ into $[-1,1]\times (-1,1)=  B^\se\setminus \partial^uB^\se$ when $q$ is small.
Therefore $ \cR \tilde B^\sb_q =  \cR  B^\sb_q$. 

Then, by \cref{C1estimate},  the conditions of \cref{CS hyperbolicity} are satisfied and so   $  \cR F^\sb_q$ is a hyperbolic transformation. This achieves the proof of  \cref{estime b1b2}.
  \end{proof}
 To finish the proof of  \cref{estimC1pararepresentation}, it remains only to show that $ \cR B^{  \sb_{2+j}}_q$ is a vertical box and that $ \cR F^{ \sb_{2+j}}_q $ is a hyperbolic transformation whose implicit representation satisfies the desired estimates for any $j\in \{1,2\}$. 
 Let $\sb= \sd \cdot \sb_j$.  
  
By \cref{C1estimate}, \cref{estime hauteur}  and  $\emph{(Dil)}$ which states that $|\mu_{s_o}|<1.023$, we have:
\[\cR F^{ \sb}_{q}(\cR B^{ \sb}_{q})\subset  [-1,1]\times [ - 0.8, 0.8] \subset  [-1,1]\times (- \mu^{-1}_{s_o} , \mu^{-1}_{s_o}) \]

Thus $\cR F^{ \sb}_{q}( \cR B^{ \sb}_{q})$ does not intersect $\partial^u \cR B^{ \sd}_{q}$. Consequently, by \cref{prop_compo_star_mixed2},  the composition 
$ \cR F^{\sb\cdot \sd}_{q} =\cR F^{\sd}_{q}\circ  \cR F^{  \sb}_{q}$ is a  transformation and its definition domain is  a vertical box.  

Hence by \cref{exitence AL}, the transformation $  \cR F^{ \sb\cdot \sd  }_{q}$ displays an implicit representation $(\cX_q^{\sb\cdot \sd }, \cY_q^{\sb\cdot \sd  })$. 
It suffices to show that  its implicit representation satisfies the conditions of \cref{CS hyperbolicity}.
In what follows, we denote by $\epsilon_q(X,Y)$ several functions of $(X,Y,q)$ which are $C^1$-small when $\eta\to 0$. 
Let  $(X_0,Y_0)$ be sent by $\cR F_q^{\sb}$ to $(X_1,Y_1)$ and then by $\cR F^\sd_q$ to $(X_2,Y_2)$.    By 
Lemma \ref{C1estimate}, it holds:
\begin{equation}\label{f1}
 X_0= \epsilon_q( X_1,Y_0)\; ,  
 \end{equation}
\begin{equation}\label{f2}
  Y_1 =    Y^{\sb_j} _q+ \mu_{s_o}  \cdot \lambda^{\sb_j}\cdot  Y_0 +\epsilon_q( X_1,Y_0)\; .
\end{equation}
On the other hand, by Fact \ref{preestimeRFd}:
\begin{equation}\label{f3}
 X_1=  \Lambda^{-1}_{s_o}\cdot  X_2 +\epsilon_q(X_2,Y_1)\; , 
 \end{equation}
 \begin{equation} \label{f4}
 Y_2=  \mu_{s_o}  \cdot Y_1 +\epsilon_q(X_2,Y_1)\; .
 \end{equation}
Hence \cref{f2,f3} enable to deduce:
\begin{equation}\label{f5}
  Y_1 =   Y^{\sb_j}_q  + \mu_{s_o}  \cdot \lambda^{\sb_j} \cdot  Y_0 +\epsilon_q( X_2,Y_0) \, , 
\end{equation}
which together with \cref{f1,f4} gives the bounds:
\[
 X_0= \epsilon_q( X_2,Y_0) \qand   Y_2 =    \mu_{s_o} \cdot Y^{\sb_j}_q+ \mu^2_{s_o}  \cdot \lambda^{\sb_j}\cdot  Y_0+\epsilon_q( X_2,Y_0) \; .
\]   
From which we deduce the desired bound on the representation $(\cR\cX^{\sb\cdot \sd} _q, \cR\cY^{\sb\cdot \sd} _q)$ of $\cR F_q^{\sb \cdot \sd}$:  
\[ 
\cR\cX^{\sb\cdot \sd} _q (X,Y) = o(1)\qand  \cR\cY^{\sb\cdot \sd}_q (X,Y) = Y^{\sb\cdot \sd} _q + \lambda^{\sb\cdot \sd}\cdot  Y+o(1) \, .   \]  
 \end{proof}

 \begin{proof}[Proof of \cref{unique intersection}]
 By \cref{defpieceexp}, we recall that $W^{uu}(0; F^\sd_q)$ is a horizontal curve in $F^\sd_q (B^\sd_q\setminus \partial^u B^\sd_q)$. Hence there are two leaves of $\cL^+_q$ and $\cL^-_q$ of the strong unstable foliation of $F^\sd_q $ which are horizontal curves and which intersects $\{0\}\times [-1, 1]$ at a unique point $(0,  y^+_q)$ and   $(0,  y^-_q)$ satisfying $y^-_q<0<y^+_q$.  We can assume that  $\cL^+_q$ and $\cL^-_q$, and so  $y^-_q$ and $y^+_q$, depend continuously on $q\in [-1,1]$. Now the pullbacks by $F^\sm_q$  of  $\cL^+_q$ and $\cL^-_q$ are segments of leaves of the strong unstable foliation nearby $0$. Hence these are segments of horizontal curves.  These segments are contracted by a factor $\Lambda^{-m}_q$.
As the weak unstable direction is vertical, the segments $(F^\sm_q)^{-1} ( \cL^+_q) $ and $(F^\sm_q)^{-1} ( \cL^+_q) $  are $\asymp \mu_q^{-m}$  distant  from $\R\times \{0\}$.
Hence both components of $\partial^u B^\sm_q$ are $\asymp \mu_q^{-m} $  distant  from $\R\times \{0\}$. We recall that by \cref{consequencetriangle}, it holds $\delta \asymp \mu_{s_o} ^{-m}$. As $\delta <\eta$ are small, for every $y_o\in  [-{\eta \cdot \delta}, {\eta \cdot \delta}] $, the line $\R\times \{y_o\}$ stretches across $B^\sm_q$ and so intersects it at a segment $S$ with endpoints in  $\partial^s B^\sm_q$. 
Then $B^\sw_q\cap F^\sm_q(S)$ is sent by $F_q^\sw$ to a horizontal curve. Let its preimage by $F^{\sm\sw}_q$ be  $S' :=  S\cap (F_q ^\sm)^{-1} (B_q^\sw)= \R\times \{y_o\}\cap B_q^\sb$.   Thus, for every $x_2\in  [-{\eta^2 \cdot \delta}, {\eta^2 \cdot \delta}]$,
the  curve $F^\sb_q(S')$ intersects $\{x_2\}\times \R$ at a unique point $(x_2,\cY_q^{\sb}(x_2,y_0))$. Let $(\cX^{\sb}_q (x_2,y_0) , y_0) $ be the preimage of the latter point by $F^\sb_q$. 
\end{proof}

\section{
From  $C^{r-1}$-paraheterocycle  to  $C^{r}$-paraheterocycle
}\label{sec:Crparahetero}
In this section, we generalize the previous section by considering a multidimensional parameter space $\cP$ and looking at higher-order derivatives. 
 
\subsection{Statement}  Let $ \cP=[-1,1]^{\dim \cP}$ be a cube of an Euclidean space.  Let us fix $r \ge 1$.  For $p_o\in \cP$, denote by $\cJ^r_{p_o} \R$ the space of $r$-jets at $p=p_o$ of functions from $\cP$ to $ \R$.  Let:
\[J:= \dim  \cJ^r_{p_o} \R   \; .  \] 
Let $ \sA_o=  \sA_1\sqcup \cdots \sqcup  \sA_J$ be a disjoint union of $J$  finite sets  of  symbols $\sA_j$ and let $\sd$ be another symbol. Let  $\sA:= \sA_o \sqcup \{\sd\}$. 
For every $\sa\in \sA$, let $F^\sa_\cP:=(F^\sa_p)_{p\in \cP}$ be a $C^{\infty}$-family of maps  of the form:
\[ F^\sa_p :   B^\sa_p\to B^\se\]
such that $ F^\sa_p$  is a hyperbolic transformation when $\sa\in \sA_o$  and  $F_p^\sd $ is an expanding transformation. We suppose moreover the two following conditions at every $p\in \cP$:
\begin{enumerate}  
\item[\emph{(PBl)}] For  $1\le j\le J$, the IFS $F_p^{\sA_j}:=(F_p^\sa)_{\sa\in \sA_j}$ 
  forms a family $F^{\sA_j}_\cP$ which is  a $C^{r-1}$-parablender at $p$ with  activation  domain containing the null~jet.
\item[\emph{(Dil)}] The source of $F^\sd_p$ is $0\in B^\sd_p$ and  has   center-unstable eigenvalue  $\mu_p\in   (-\sqrt[9J]{\tfrac { J+1}J } ,-1)$ which is non-resonant.
 Also the   center-unstable direction is $\{0\}\times \R$. 
\end{enumerate}
Our aim is to show that a prevalent family $ F^\sA_\cP= (F^\sa_\cP)_{\sa \in \sA}  $ as above displays  a renormalized $C^r$-parablender  at a.e. parameter $p\in \cP$. 
In order to show this, we consider a smooth  unfolding $F^\sA_{\cP\times \cT}= (F^\sA_{p,t})_{(p,t)\in \cP\times \cT}$  of  $F^\sA_\cP$ such that $\cT$ is the unit ball of  $\R^{J^2}$, by definition  $F^\sA_{p,0}=F^\sA_p$ for every $p\in \cP$, 
and for every $t\in \cT$, the system  $(F^\sA_{p,t})_{p\in \cP}$  satisfies \emph{(PBl)}  and  \emph{(Dil)}. Moreover there are smooth  functions:

 \[ \phi_j: (p,t)\in \cP\times \cT\to \phi_{j,t}(p)\in \R\quad 1\le j\le J  \;  ,\]
 such that:
   \begin{enumerate} 
  \item[\emph{(Un)}]     For every    $s=(p,t)\in \cP\times \cT$, the transformation $F^\sd_{  s}$ is equal to  $F^\sd_{p}$. We put $\mu_s:= \mu_p$. For every nontrivial $\sw\in  \sA_{j}^*$, $1\le j\le J$  and $z$ sent by   $ F_{s}^{\sw}$  into $ B_p^{\sd^2}\cap \{0\}\times \R$, we have:
 \[  F^\sw_{s}(z)= F^\sw_{p}(z)+ (0, \phi_{j,t}(p)) \; .\]
\end{enumerate}

Also   we assume the following transversality condition: 
   \begin{enumerate}  
 \item[\emph{(Tr)}] For a.e.  $p_o\in \cP$ and $t_o \in   \cT$,  the differential of $t\in \cT\mapsto  (\cJ^r_{p_o}  \phi_{j,t}   )_{1\le j\le J}$ is invertible at $t_o$. 
 
\end{enumerate}
  Here is the main result of this section: 
  \begin{theorem} \label{proputilefin} For Lebesgue  a.e. $(p_o, t_o) \in \cP \times \cT$, there exists a small diagonal linear map $H\in gl_2(\R^2)$  and  there are words $ (\sw_j)_{1\le j\le J}  \in \prod_{j=1}^J  \sA_j^*$  and  integers $(m_j)_{1\le j\le J} $ such that with:
 \[\sb_j:= \sd^{m_j}  \cdot  \sw_j  \quad \text{for }1\le j\le J \;, \quad 
\sb_0:=  \sd\cdot \sb_1 \cdots \sb_J \cdot  \sd \qand  \sB:= \{ \sb_0, \sb_1,\dots, \sb_J\}\; ,\] 
it holds:
\begin{enumerate}[(i)]
\item   A 
  restriction $\cR F^\sb_{p,t_o}$ of $H^{-1}\circ F_{p,t_o}^\sb \circ H$ is a hyperbolic transformation
     for every $\sb\in \sB$ and depends smoothly on  $p$ close to $p_o$. Moreover the hyperbolic set induced by $  \cR F^\sB_{p,t_o}  $ is homoclinically related to that of $F^{\sA_o}_{p,t_o}$ for every $p$ close to $p_o$. 
 \item  The    family 
$(\cR F^\sB_{p,t_o})_{p}$  
   is a  $C^r$-parablender at $p_o$   whose activation domains contain $0\in \cJ^r_{p_o} \R^2$.   \item   A restriction $\cR F^\sd_{p,t_o} $ of $ H^{-1}\circ F_{p,t_o}^\sd \circ H$ is an expanding transformation satisfying $(Dil)$.
 \end{enumerate}
\end{theorem}

\begin{remark} The same proof shows that the Theorem is valid in $C^{r+2}$-regularity if the family of expanding transformation is linearizable via a $C^r$-family of conjugacies. Moreover it seems that the latter linearization assumption is not necessary (but avoids extra computations). 
\end{remark}

  \subsection{Proof of \cref{proputilefin}} 
Similarly to  \cref{proputilefin1D},  the proof of \cref{proputilefin}  will be split into two parts.   In \cref{def:Rf}, we will show \cref{startrianglesquares} by proving that if   a parameter $s_o=(p_o,t_o)$ satisfies conditions $(\star), (\triangle),(\square)$ stated below,  then   
there exists such a renormalization $(\cR F_{p,t_o}^\sB)_{p\in \cP}$   displaying   a $C^r$-parablender  at $p_o$ whose activation domain contains the null jet of the source 0. In the next \cref{sec:prevalencer}, we will show that these conditions are indeed satisfied at a.e. parameter $s_o$, by considering infinitely many configurations and using the Lebesgue density theorem as in \cref{startrianglesquare}.  This will achieve the proof of  \cref{proputilefin}.

In order to state $(\star), (\triangle),(\square)$, let us recall a few notations from \cref{notation proputil}.  For every $s=(p,t)\in \cP\times \cT$, we recall that the strong unstable manifold   $W^{uu}(0; F^\sd_{s})$ is a horizontal curve and so  for every $\sw\in \sA_o^*$, it intersects the  vertical curve $\{ (\cX^\sw_{s} (0, y), y): y\in I\}$ at a unique point $z^\sw_s=(x^\sw_s, y^\sw_s)$.   This  point is sent by $F_{s}^\sw$ to a point of the form  $\bar z^\sw_s= (0, \bar y^{\sw}_{s})$. See \cref{Ywetyw} \cpageref{Ywetyw}.
For $ \su\in \arr \sA_o$, the unstable manifold $W^\su_s = \lim_{\sw \to \su} F^\sw(B^\sw_s) $ intersects $\{0\}\times \R$ at the point $(0, \bar y^\su_s)$ satisfying:
 \[\bar y^{\su}_s:= \lim_{\sw \to  \su}  \bar y^ \sw_s\; .\]  
By $(Dil.)$ and the parametric Sternberg Theorem \cite{Se,BR22}, there is a smooth family of  diffeomorphisms  $h_s$ from $F^\sd_s(B^\sd_s)$ onto a neighborhood of $0\in \R^2$ such that:
\[ h_s(0)=0,\quad \partial_y h_s(0)=(0,1)\qand  F^\sd_s=h_s^{-1} \circ \mathrm{diag} \, (\Lambda_s,\mu_s)\circ h_s|B^\sd_s.\]

We define likewise the  nonvanishing  $C^r$-family $ (\Upsilon^\sw_{s})_{s\in \cP \times \cT}$  by:
 \[ \Upsilon^\sw_{s} :=p_y\circ D_{z^\sw_s} h_{s} ( \partial _y  \cX^\sw_{s} (0, y_{s}^\sw)  ,1 )
=
 \lim_{k\to \infty} \mu^{k}_s\cdot p_y \circ D_{z^{\sw}_s}  (F^\sd_s )^{-k}( \partial _y  \cX^\sw_{s} (0, y_s^\sw)  ,1 )\; .\]
 Similarly   $s\mapsto \Upsilon^\sw_{s}$   and $s\mapsto 1/\Upsilon_s^\sw$ are $C^r$-bounded independently of $\sw$.  We denote:
\[\cJ^{r-1,r}_{p_o} \R:= \cJ^{r}_{p_o} \R / \cJ^{r-1}_{p_o} \R,\]
the quotient given by  the canonical projection $\cJ^{r}_{p_o} \R\to \cJ^{r-1}_{p_o} \R$. Let $J':= \dim \cJ^{r-1}_{p_o} \R$.
Observe that there is a canonical identification of  $\cJ^{r-1,r}_{p_o} \R$ with the space $\R_r[X_1, \cdots , X_{\dim \cP} ]$ 
of homogeneous polynomials of degree~$r$, that we can identify in turn to $ \R^{J-J'}$.
Then $\cJ^{r-1,r}_{p_o} \R^{J-J'}$ is identified to the space of $(J-J')\times (J-J')$ matrices. From this, we fix a non-degenerate alternate multilinear form $\det $ depending continously on $p_o$: 
\[  \det : (\cJ^{r-1,r}_{p_o}\R)^{J-J'} \to \R\; .\] 

Given a $C ^r$-family $(y_s)_{s\in \cP\times \cT}$ of real numbers,  $k\le r$ and $s_o=(p_o,t_o)\in \cP\times \cT$, we denote
$y_{t_o}: p\in \cP\mapsto y_{(p,t_o)}$ and 
  $\cJ^k_{p_o} y_{s_o} := \cJ^k_{p_o} y_{t_o} 
$ the $k$-jet at $p_o$ of the function $ y_{ t_o }$.  Let $\cJ^{r-1,r}_{p_o} y_{s_o}:=\cJ^{r-1,r}_{p_o} y_{t_o}$ be the image of $\cJ^r_{p_o} y_{s_o} $ in the quotient $\cJ^{r-1,r}_{p_o} \R$.   We consider the following function:
   \[v: s \in \cP \times \cT  \mapsto \sup\left\{\left| \det (\cJ^{r-1,r}_{p}\bar y^{\su_j} _s )_{J'<j\le J}  \right| :
  ( {\su_j})_j \in \prod_{J'< j\le J} \arr \sA_j \text{ s.t. }  \cJ^{r-1}_{p} \bar y^{\su_j} _s=0\right\}\;  .  \]
 We will prove below: 
\begin{lemma}\label{u a.e. positive}   The function $v$ is positive Lebesgue almost everywhere  on $\cP \times \cT$.
\end{lemma}
Hence,    the following set has full Lebesgue measure:
\[ \cS:= \{ s\in \cP\times \cT \text{ satisfying the conclusion of } \emph{(Tr)} \text{ and  }v(s)>0 \}\;. \]

Let us choose a bijection $ k\in \{1, \dots,   J'\}\mapsto j(k)\in   \{ j\in \N^{\dim \cP}: |j|\le r-1\}$ and put:
 \[
\begin{cases}
e_k:=  \frac{(p-p_o)^j}{j !}
\text{ with } j=j(k) 
&\quad \forall 1\le k\le J' ,\\
 e_k = 0 &\quad \forall k>J'.\end{cases}\]

 We notice that $(e_k)_{1\le k\le J'}$ is a basis of $\cJ^{r-1}_{p_o} \R$. We endow $\cJ^{r-1}_{p_o} \R$ with the norm:
 \[ \tau \in \cJ^{r-1}_{p_o} \R\mapsto\|\tau \| = \max_{|j|\le r-1} |\partial ^j \tau (p_o)| \; .\]
 \begin{definition}

A parameter $s_o=(p_o,t_o)\in \cS $ satisfies $(\star)-(\square)-(\triangle)$ with $\eta>0$ and $\delta>0$ if there are   are  integers  $(m_j)_{1\le j\le J}  $  and words $(\sw_j)_j \in \prod_{1\le j\le J}  \sA^*_j$  such that:
\begin{itemize} 
\item[$(\star)$]  for every $1\le j\le J$,  with $P_\delta : q \mapsto p_o +\sqrt[r]{  \eta \delta  }\cdot  q$ and with  $E_j(\eta)\subset \cJ^{r-1}_{p_o} \R$ be the $\eta^2$-neighborhood of $\eta \cdot e_j$, it holds: 
\[\cJ^{r-1}_{0}  (\bar y^{ \sw_j}_{t_o}\circ  P_\delta )\in \partial_y  \cY_{s_o}^{ \sw_j}(0,y^{ \sw_j}_{s_o} ) \cdot E_j(\eta) .\]  
\item[$(\square)$]   $|\det (\cJ^{r-1,r}_{p_o} \bar y^{ \sw_j}_{t_o})_{J'< j\le J}|\ge    \tfrac12 v(s_o)\; .$
\item[$ (\triangle)$]  For $1\le j\le J$, with $\sb = \sd^{m_j} \cdot \sw_j$  and $C>0 $ given by  \cref{DefC}, we have:
\[  |\partial_ y  \cY^{\sw_j}_{s_o} (0,  y^{\sw_j}_{s_o}  ) | \in\left( \frac{C\cdot \delta}{1002\cdot J^2} , \frac  \delta{1000\cdot J^2}\right)\qand  \lambda^\sb:=  \frac{ \mu_{s_o}^{m_j}}{\Upsilon^{\sw_j}_{s_o}}  \cdot \partial_ y  \cY^{\sw_j}_{s_o} (0,  y^{\sw_j}_{s_o})\in  \left(\sqrt[2J]{\tfrac J{ J+1}},\sqrt[4J]{\tfrac J{ J+1}}\right)\; .\] 
 \end{itemize}
\end{definition}
\begin{remark}\label{conseq:triangle} By $(\triangle)$,   when 
  $\delta  $ is small, then    the  $m_j$ and $|\sw_j|$ are large. Moreover:
  \[ \delta \cdot \mu^{m_j}_{s_o} \asymp 1\; .\]
  \end{remark}
  
 Let $\theta$ be the maximum of $\frac{ 2\log|\mu_{s}|}{\log |\Lambda_{s}| -\log|\mu_{s}|}$ among $s \in \cP \times \cT$. In \cref{def:Rf}, we will prove:
\begin{proposition}\label{startrianglesquares} 
For every sufficiently small $\eta>0$ and every  $\delta \le     \eta ^{ 1+ \theta }$,  for every  $s_o   \in \cS$ satisfying $(\star)$, $(\square)$ and $(\triangle)$ with   integers  $(m_j)_{1\le j\le J}  $  and words $(\sw_j)_j \in \prod_{1\le j\le J}  \sA^*_j$   and  with:
 \[\sb_j:=    \sd^{m_j}\cdot \sw_j \quad \text{for }1\le j\le J \qand  
\sb_0:=  \sd\cdot \sb_1 \cdots \sb_J \cdot  \sd \; ,\]
the set $  \sB:= \{ \sb_0, \sb_1,\dots, \sb_J \}$ satisfies  the conclusion of \cref{proputilefin} with $H(X,Y):= (\eta^2  \delta   X, \eta  \delta    Y) $.
\end{proposition}

\begin{proof}[Proof of \cref{proputilefin}]
We first fix $\eta>0$ sufficiently  small\footnote{Here we can also choose $\eta$ small to make furthermore $H(X,Y):= (\eta^2  \delta   X, \eta  \delta    Y) $ small.} to be suitable for  \cref{startrianglesquares}. 
By the latter, to show \cref{proputilefin}, it suffices only to prove that   $(\star)-(\square)-(\triangle)$  are satisfied at almost every $s \in \cS$ for a   $\delta\in (0, \eta ^{ 1+ \theta })
$ depending on $s$.
In other words, with $\cE $   the subset  of parameters $s_o \in \cS$  satisfying $(\star)-(\square)-(\triangle)$ for a certain $\delta \in (0, \eta ^{ 1+\theta })$, it suffices to show that $\cE$ has full measure.

To this end,  we are going to use the Lebesgue density theorem after showing that  at almost every $t_o\in \cS_{p_o}$ the relative measure of $\cE$ at a rectangle centered at $t_o$ and with  size   $ \to0$ is bounded from below, see \cref{Pour stars} below.  The family of considered rectangles  requires a few notations to be stated.  Let us introduce them. Given $\tau \in\cJ^{r-1}_{0} \R$ and $\delta>0$, we define:
\[ 
\cR_\delta \tau:= q\in \cQ=[-1,1]^{\dim \cP}\mapsto  \delta  \cdot  \tau  \left(\frac{q-p_o}{\sqrt[r]{\eta \delta}} \right)  \;.
\]
This defines an isomorphism:
\[ \cR_\delta: \cJ^{r-1}_{ 0} \R \to \cJ^{r-1}_{ p_o} \R \, . \]
Let ${\mathscr{B}}>0$ be the distorsion constant given by  \cref{PY01 cor 3.4coro}.  We are going to use the Lebesgue density theorem using the following sets 
 parametrized by $s_o=(p_o,t_o)\in \cP\times \cT$ and  $\delta>0$:
\[ B_{p_o} (t_o,\delta^\alpha) := \left\{t \in \cT : \| \cR _\delta^{-1}  ( \cJ^{r-1}_{p_o} (\phi_{j,t}-\ \phi_{j,t_o}) )\| < \mathscr{B}\text{ and }
\| \cJ^{r-1,r }_{p_o}(\phi_{j,t}-  \phi_{j,t_o})\|<\frac{\cB}\eta   \delta
,\; \forall 1\le j\le J\right\}\; .\]
As $ \|\cR _\delta^{-1}  \tau\| <\mathscr{B}$ iff $ |\partial ^i_p \tau(p_o)|< \mathscr{B}\cdot  \delta\cdot  (\eta\delta)^{- |i|/r}$ for every  $ \forall |i|<r$,  we observe that with   
\[\alpha_i := 1-|i|/r\text{  if }|i|<r\qand \alpha_i = 1\text{ if }|i|=r,\]
 it holds:
\[ B_{p_o} (t_o,\delta^\alpha) =  
\{t\in \cT: |\partial ^i_p (\phi_{j,t}  -\phi_{j,t_o})(p_o)| < \mathscr{B}\cdot  \eta^{-|i|/r}  \cdot  \delta ^{\alpha_i }\; , \quad \forall |i| \le  r
\text{ and }   1 \le  j \le J \}
\; .\]
In order to apply the Lebesgue density theorem, we shall construct a covering of a.e. $\cT$ by charts  which send the sets $B_{p_o}(t_o,\delta^\alpha)$ to translations of  $\prod_{ |i| \le r} [-\delta^{\alpha_i} , \delta^{\alpha_i}]^J $ in $\R^{J^2}$. 
 To this end, first note that by the Fubini theorem, there exists $\tilde \cP\subset \cP$ of full measure such that for every $p_o\in \tilde \cP$, the set    $\cS_{p_o}:= \{ t\in int\, \cT: (p_o,t)\in \cS\}$ has full Lebesgue measure.  Again by the Fubini theorem, it suffices to show that    $\cE_{p_o}:= \{ t\in int\, \cT: (p_o,t)\in \cE\}$ has full Lebesgue measure for every $p_o\in \tilde \cP$. 

    Now fix $p_o\in \tilde \cP$.  By  (Tr) and the local inversion theorem,   there is a countable covering $(U_k)_k$ of $ \cS_{p_o} $ by  distinguished open sets   endowed with charts $\psi_k : U_k\to \R^{J^2}$,   and such that if $t_o\in U_k\cap  int\, \cT$, 
there is $\tau_k(t_o)\in \R^{ J^2}$ such that  for every $\delta$ small enough, it holds: 
\begin{equation}\label{shape}  \psi_k( B_{p_o}(t_o,\delta^\alpha) )=
\tau_k(t_o) +  \prod_{ |i| \le r} [-\delta^{\alpha_i} , \delta^{\alpha_i}]^J   \qand 
\psi_k(t) =  J_o^k(\phi_{j,t}- \phi_{j,t_o})_j
   \; .\end{equation}

Let $\delta_n:=  2^{-n} \cdot \eta ^{ 1+\theta }$, for $n\ge 0$.  By   the Lebesgue density theorem, it is  sufficient to show that the rectangles $ B_{p_o} (t_o, \delta^\alpha_n)$ about any $t_o\in \cS_{p_o}\cap int\, \cT$ satisfy:
 \begin{equation}\label{CS Ep dense2}  \limsup_{n \to \infty } \frac{\leb (  B_{p_o} (t_o, \delta^\alpha_n)\cap  \cE_{p_o} )}{\leb (  B_{p_o}(t_o, \delta^\alpha_n))} >  0 \, .  \end{equation} 
Let $\cE_{p_o}(\delta )$  be the subset of $\cE_{p_o}$ formed by parameters $t_o$ at which  $(\star)-(\square)-(\triangle)$ is satisfied with $\delta\in (0, \eta ^{ 1+ \theta })$.  We observe that 
\[  \cE_{p_o} \supset \bigcup_{n\ge 0} \cE_{p_o}(\delta_n)\; .\] 
Hence the next lemma shown   in \cref{sec:prevalencer} implies \cref{CS Ep dense2}   and so  \cref{proputilefin}.
\begin{lemma} \label{mesurepleineposition2}
For any $s_o=(t_o,p_o) \in \cS $, we have:
 \begin{equation}\label{CS Ep dense3}  \liminf_{ \delta \to 0 } \frac{\leb ( B_{p_o} (t_o, \delta^\alpha) \cap \cE_{ p_o} ( \delta)   )}{   \leb\,   B_{p_o} (t_o, \delta^\alpha)  } >  0 \, .  \end{equation} 
  \end{lemma}
 \end{proof}
   In fact, using the same argument as for \cref{coroutil1D}, we deduce the following more  general  result:
\begin{theorem}\label{coroutil}
Let $N\ge 1$. Let $   ( \sA_{k,j})_{1\le k\le N,1\le j\le J}$ be a family of disjoint finite sets of symbols and let $\sd$ be another symbol. For every $\sa \in  \bigsqcup \sA_{k,j}$, let  $F^\sa_{\cP\times \cT}$ be an unfolding of a family of hyperbolic transformations $F^\sa_\cP$ and let   $F_{\cP\times \cT}^\sd$ be an unfolding of a family $F^\sd_\cP$ of  expanding transformations. We suppose that for every 
$1\le k \le N$, the family of system $F^{\sA_{k,1}\sqcup\cdots \sqcup  \sA_{k,J}\sqcup\{\sd\}}_{\cP\times \cT}$ satisfies $(Bl)$, $(Dil)$, $(Un)$ and $(Tr)$.
 
  Then for Lebesgue  a.e. $(p_o , t_o ) = (p_o, t^1_o, \ldots , t^N_o) \in \cP \times \cT^N$, there exists a \emph{same}  small diagonal linear map $H\in gl_2(\R^2)$
 which satisfies for every $1\le k \le N$ the conclusion of \cref{proputilefin} at $(p_o, t_o^k)$ for the family of systems $F^{\sA_{k,1}\sqcup\cdots \sqcup  \sA_{k,J}\sqcup\{\sd\}}_{\cP\times \cT}$.
\end{theorem}

To finish this subsection, let us prove \cref{u a.e. positive}. First,  similarly to Fact \ref{vestusc} one proves:
 \begin{fact}\label{vestuscr}The map  $v$ is upper semi-continuous.\end{fact} 
 Therefore, the map  $v$ is measurable.
\begin{proof}[Proof of \cref{u a.e. positive}] 
By (Tr) and by the Fubini Theorem, for a.e. $p_o\in \cP$, the following is true.  For a.e. $t_o\in \cT$, the  differential of $t \mapsto  (\cJ^r_{p_o}  \phi_{j,t}   )_{1\le j\le J}$ is invertible at $t_o$.
Let $(p_o, t_o)$ be such a parameter. Then by the local inversion theorem,
a neighborhood of $t_o$   is foliated by plaques $\cF$ on which   $t\in \cF \mapsto ((\cJ^r_{p_o}  \phi_{j,t}   )_{1\le j\le J'},   (\cJ^{r-1}_{p_o}   \phi_{j,t}   )_{J'< j\le J } )$ is constant and 
   $t\in \cF \mapsto (  \cJ^{r-1,r}_{p_o} \phi_{j,t}   )_{J'< j\le J }  $ is a diffeomorphism.  Using again the Fubini Theorem on charts of this foliation, it suffices to show that on each leaf $\cF$, the function $v$ is positive Leb. a.e.  
 Let   $t_1 \in \cF$.  By   (pBl),   we can choose  $  (\su_j )_j \in \prod_j \arr \sA_j$ such that  $\cJ^{r-1}_{p_o} \bar y^{\su_j}_{t_1}=0$ for every $j$.    Then, by $\emph{(Un)}$, for every $(p,t)\in \cP\times \cT$ and   $1\le j\le J$, we have:
 \[\bar y^{\su_j}_{t} (p) = \bar y^{\su_j}_{t_1} (p)  +   \phi_{j,t} (p) - \phi_{j,t_1} (p) \, . \]    
   Hence for every $t\in \cF$, we have $ (\cJ^{r-1}_{p_o}  \bar y^{\su_j}_t)_{J'< j\le J } =0$ and 
    \[ \partial_t \cJ^{r}_{p_o}   \bar y^{\su_j}_{t}  = \partial_t (\cJ^{r}_{p_o}  \bar y^{\su_j}_{t_1}  + \cJ^{r}_{p_o}  \phi_{j,t} - \cJ^{r }_{p_o}  \phi_{j,t_1} )= 
    \partial_t \cJ^{r}_{p_o}  \phi_{j,t}
     \; .\]     
    Hence   $\partial_t (\cJ^{r-1,r}_{p_o}   \bar y^{\su_j}_{t} )_{J'< j\le J } = \partial_t (\cJ^{r-1,r}_{p_o}  \phi_{j,t} )_{J'< j\le J }$ is invertible for every $t \in \cF$ and so the 
   map $t \in \cF \mapsto (  \cJ^{r-1,r}_{p_o}     \bar y^{\su_j}_{t}      )_{J'< j\le J } $   is a local diffeomorphism.
    Consequently   for Leb. a.e. $t\in \cF$, the determinant  $\det (\cJ^{r-1,r}_{p}\bar y^{\su_j}_t )_{J'<j\le J}$ is not $ 0$ and so $v$ is non zero.     
 \end{proof}

 \subsection{Prevalence of conditions $(\star), (\triangle),(\square)$}
\label{sec:prevalencer} 
 In this subsection we proceed to the:
\begin{proof}[Proof of  \cref{mesurepleineposition2}]   Let us  first simplify the expression of $\cE_{p_o}(\delta)$. 
\begin{fact}We have $\cE_{p_o}(\delta)   =\Omega_{p_o}(\delta) $ where: 
\begin{multline*}\Omega_{p_o} (\delta): =\Big\{ t\in \cS_{p_o}:  \exists (\sw_j)_j \in \prod_{j=1}^J  \sA_j^*  \text{ s.t. }  
\left| \det (\cJ^{r-1,r}_{p_o} \bar y ^{\sw_{j} }_  t   )_{J'<j\le J}  \right| \ge \tfrac12 v(p_o,t )\; ,\qand   \forall 1\le j\le J 
\\ 
\frac  C{1002\cdot J^2} \le \frac{ |
  \partial_ y  \cY^{\sw_{j} }_{p_o,t }(0,  y ^{\sw_{j} }_  {p_o,t})  
   |} {\delta}\le\frac  1{1000\cdot J^2}  \qand   \cJ^{r-1} _{0}  (\bar y ^{\sw_{j} }_  t  \circ P_{\delta})  \in  \partial_ y  \cY^{\sw_{j} }_{p_o,t }(0,  y ^{\sw_{j} }_  {p_o,t})  \cdot E_j  (\eta)
\Big\}  \, .    \end{multline*} 
\end{fact}
\begin{proof}This fact states that the second half of $(\triangle)$ is automatic. Indeed,  given  $t\in \Omega_{p_o}(\delta)$ satisfying the definition with  $(\sw_j)_j$, for every $j$, we pick $m_j$ minimal such that
\[ \frac1{\Upsilon^{\sw_j}_{s_o}} \cdot   \partial_ y  \cY^{\sw_{j} }_{p_o,t }(0,  y ^{\sw_{j} }_  {p_o,t})   \cdot \mu_{0}^{m_j} > \sqrt[2J]{J /( J+1)}\; .\]

  Since $\mu_{0} \in  (-\sqrt[9J]{ (J+1)/J } ,-1) $, by minimality we have:
\[ \sqrt[4J]{J /( J+1)} >\sqrt[2J]{J /( J+1)}  \cdot \mu_{0}^{2}> 
\frac1{\Upsilon^{\sw_j}_{s_o}} \cdot   \partial_ y  \cY^{\sw_{j} }_{p_o,t }(0,  y ^{\sw_{j} }_  {p_o,t})   \cdot \mu_{0}^{m_j} > \sqrt[2J]{J /( J+1)}\; .\]  
   \end{proof}
   Thus by this fact, to obtain \cref{CS Ep dense3} (and so prove the lemma),   it suffices to show that:
 \begin{equation}\label{eq 1 pie2}
  \liminf_{\delta \to 0} \frac{\leb (B_{p_o} (t_o, \delta^\alpha) \cap \Omega_{p_o}  (\delta ) ) }{   \leb\,   B_{p_o} (t_o, \delta^\alpha)  }    > 0  
  \; .\end{equation} 
 
To this end we introduce the notation $\sw_j(\delta, s_o)$.    By assumption $(pBl)$ and by continuity of: 
\[ (\su_j )_{J' <  j \le J}  \in \prod_{J' < j \le J}  \arr \sA_j  \mapsto ( ( \cJ^{r-1}_{p_o}  \bar y^{\su_j}_{t_o}  )_{J' <  j \le J}  ,  \det (\cJ^{r-1,r}_{p_o} \bar y^{\su_j}_{t_o} )_{J'<j\le J} ) \, , \]
 there are  $(\su_j  (s_o) )_j \in \prod_{j=1}^J \arr \sA_j$ such that:
\[ \forall 1 \le j \le J\, , \,   \cJ^{r-1}_{p_o}  \bar y^{\su_j(s_o)}_{t_o} =0  \qand \left| \det (\cJ^{r-1,r}_{p_o} \bar y^{\su_j(s_o)}_{t_o})_{J'<j\le J}  \right|=v(s_o)\; .\]
For every $1\le j\le J$ and $\delta>0$,   let us denote by  $\sw_j(\delta,s_o) \in  \sA_j^*$   the minimal suffix of  $\su_j(s_o)$  such that: 
\begin{equation}   
 |\partial_ y  \cY^{\sw_j(\delta,s_o)}_{s_o  }(0, y ^{\sw_j(  \delta, s_o) }_  {s_o }) |   \le \frac{\delta}{1001\cdot J^2}     \, .
\end{equation}  
Then by \cref{DefC}, we have:
\begin{equation} \label{inegaliteCdelta} 
C\cdot\frac{\delta}{1001\cdot J^2} \le  |\partial_ y  \cY^{\sw_j(\delta,s_o)}_{s_o  }(0, y ^{\sw_j(  \delta, s_o) }_  {s_o }) |   \le \frac{\delta}{1001\cdot J^2}  \, .
\end{equation}    
We set:
  \[V_{p_o} 
  (t_o,\delta^\alpha)  := \{t  \in B_{p_o}
  (t_o,\delta^\alpha) :     \,  \forall 1\le j\le J \, , \, \cJ^{r-1} _{0} (\bar y ^{\sw_{j}(  \delta, s_o) }_  t \circ P_{\delta})  \in   \partial_ y  \cY^{\sw_{j}(  \delta, s_o)}_{p_o,t }(0,  y ^{\sw_{j}(  \delta, s_o) }_  {p_o,t})   \cdot E_j (\eta)   \} \, .  \]

In \cref{sec:Pour stars}, we will prove:
  \begin{claim}\label{Pour stars} 
  For any  $t_o\in \cS_{p_o}$
   it holds: $\liminf_{\delta\to 0}\frac{\leb\,  V_{p_o} (t_o, \delta^\alpha) }{\leb \, B_{p_o} (t_o,\delta^\alpha) } >0\; .$   
  \end{claim}
Let us first show that \cref{Pour stars} implies  \cref{eq 1 pie2}.
  To this end, it suffices to show that when $\delta$ is small:
  \[\Omega_{p_o}  (\delta)   \cap  B_{p_o} (t_o, \delta) \supset V_{p_o}  (t_o,\delta) \cap \cS_{  p_o} \, .    \]
As $y ^{\sw_{j}(\delta,s_o) }_  {p_o,t}\to  y ^{\sw_{j}(\delta,s_o) }_  {s_o }$ when $t\to t_o$, 
the uniform distorsion bound given by \cref{prop distAL}  implies:
\[\sup_{t\in  B_{p_o} (t_o, \delta^\alpha)}  \left| \log \frac { \partial_ y  \cY^{\sw_{j}(\delta,s_o) }_{p_o,t }(0,  y ^{\sw_{j}(\delta,s_o) }_  {p_o,t})   }{  \partial_ y  \cY^{\sw_{j}(\delta,s_o) }_{s_o }(0,  y ^{\sw_{j}(\delta,s_o) }_  {s_o })   }\right|  \to 0\quad \text{when } \delta\to 0\; . \]
Hence by  \cref{inegaliteCdelta}, for $\delta$ sufficiently small,  it holds: 
\begin{equation}\label{triangle rafine2}   \frac C{1002\cdot J^2} < \frac{ | \partial_ y  \cY^{\sw_{j}(\delta,s_o) }_{p_o,t }(0,  y ^{\sw_{j}(\delta,s_o) }_  {p_o,t})  | }\delta < \frac1{1000\cdot J^2}  \; ,\quad \forall t\in B_{p_o} (t_o, \delta^\alpha)\; .\end{equation}  
Since  $v(s_o)>0$  and   
\[\lim_{\delta\to 0} \inf_{ B_{p_o} (t_o, \delta^\alpha)} | \det (\cJ^{r-1,r}_{0}
\bar y ^{\sw_{j}(\delta,s_o)}_t 
)_{J'<j\le J}| = \lim_{\delta\to 0} | \det (\cJ^{r-1,r}_{0}
\bar y ^{\sw_{j}(\delta,s_o)}_{t_o}  
)_{J'<j\le J}|=v(s_o) \; .\]
Hence for every $\delta>0$ small,   for every  $t\in B_{p_o} (t_o, \delta^\alpha)$,   we have that $| \det (\cJ^{r-1,r}_{0}\bar y ^{\sw_{j}(\delta,s_o)}_t   )_{J'<j\le J} | \ge \tfrac23 v(s_o )$
  which is greater that $\frac12 v(p_o,t )$  as  $v$ is upper-semi continuous. 
 Thus:
 \[V_{p_o} (t_o,\delta^\alpha) \cap \cS \subset \Omega_{p_o} (\delta)\cap B_{p_o} (t_o, \delta^\alpha) \]
  when $\delta$ is small enough and so \cref{Pour stars}  implies \cref{eq 1 pie2}, which ends the proof.
  \end{proof}

\subsection{Proof of \cref{Pour stars}}\label{sec:Pour stars}

\begin{proof}[Proof of \cref{Pour stars}] 
 For the sake of simplicity, in the following we denote $\sw_j$ for $\sw_j(\delta,s_o) $.
We shall prove that   $V_{p_o}(t_o,\delta^\alpha)$ has relative measure in $B_{p_o} (t_o,\delta^\alpha)$ bounded from below.
 Recall that:
  \begin{equation}\label{defV(delta} V_{p_o}(t_o,\delta^\alpha)  := \{t  \in B_{p_o}(t_o,\delta^\alpha) :     \,  \forall 1\le j\le J \, , \, \cJ^{r-1} _{0}   ( \bar y ^{\sw_{j}}_t\circ P_\delta   )    \in  
    \partial_ y  \cY^{\sw_{j} }_{p_o,t }(0,  y ^{\sw_{j} }_  {p_o,t})    \cdot E_j  (\eta) \} \, .  \end{equation} 
\[\cR_\delta \tau:= 
 q\in p_o+ [-1,1]^{\dim \cP}\mapsto \delta  \cdot  \tau  \left( \frac{q-p_o}{\sqrt[r]{\eta \delta}} \right) \text{ for every }  \tau   \in \cJ^{r-1} _{0} \R
\qand \] 
\[  B_{p_o} (t_o,\delta^\alpha) := \left\{t \in \cT : \| \cR _\delta^{-1}  ( \cJ^{r-1}_{p_o} (\phi_{j,t}-\ \phi_{j,t_o}) )\| < \mathscr{B}\text{ and }
\| \cJ^{r-1,r }_{p_o}(\phi_{j,t}-  \phi_{j,t_o})\|<\frac{\cB}\eta   \delta
,\; \forall 1\le j\le J\right\}\; .\]

  Since $P_\delta : q \mapsto p_o+ \sqrt[r]{\eta \delta} \cdot q$, we get:

\begin{equation} \label{CRdelta1}
 \cR_\delta  \tau  \circ P_\delta (q)   
  =   \delta \cdot  \tau(q)  \, .  
 \end{equation}     
Also for every $t$  close to $t_o$, and for every $1\le j\le J$, let  $\tau_j \in \cJ^{r-1}_0 \R$ be such that:
  \begin{equation} \label{eq:def:tauj} 
\cR_\delta \tau_j:=  \cJ^{r-1}_{p_o} \phi_{j,t}-\cJ^{r-1}_{p_o} \phi_{j  ,t_o}.\end{equation} 
 It holds: 
\[   \cJ^{r-1} _{p_o} \bar y ^{\sw_{j}}_t =   \cJ^{r-1} _{p_o} (\cY^{\sw_{j} }_{p,t }(0,  y ^{\sw_{j} }_  {p,t})  )_p  =
 \cJ^{r-1} _{p_o} (\cY^{\sw_{j} }_{p,t_o }(0,  y ^{\sw_{j} }_  {p,t} )   )_p   + \cR_\delta\tau_j  \; . \]
 Consequently with $\cY^{\sw_{j} }_{q }: =\cY^{\sw_{j} }_{P_\delta(q),t_o }$, we have:   
\begin{equation} \label{CRdelta2}
  \cJ^{r-1} _{0} ( \bar y ^{\sw_{j}}_t\circ P_\delta    ) = 
   \cJ^{r-1} _{0} \left(\cY^{\sw_{j} }_{q }(0,  y ^{\sw_{j} }_  {t}  \circ P_\delta (q))   \right)_q   + \cR_\delta  \tau_j\circ P_\delta
 \; . \end{equation}      
 Hence by  \cref{CRdelta1}: 
\begin{equation} \label{CRdelta2bis}
  \cJ^{r-1} _{0} ( \bar y ^{\sw_{j}}_t\circ P_\delta    ) = 
   \cJ^{r-1} _{0} \left(\cY^{\sw_{j} }_{q }(0,  y ^{\sw_{j} }_  {t} \circ P_\delta (q) )   \right)_q   + \delta\cdot   \tau_j 
 \; . \end{equation}      
Let $\hat \tau_j := \frac\eta\delta  \cJ ^{r-1,r}_{p_o} (\phi_{j,t} -\phi_{j,t_o})$ and set $\tau = (\tau_j , \hat \tau_j)_{1\le j\le J}$, where $\tau_j $ was defined in \cref{eq:def:tauj}. 
 The map $t\mapsto \tau$ is a diffeomorphism from a neighborhood of $t_o$ onto a neighborhood of $0$. 

 We now change of variable $t\leftrightarrow \tau$.   This gives:
 \begin{equation} \label{CRdelta2ters}
  \cJ^{r-1} _{0} ( \bar y ^{\sw_{j}}_\tau\circ P_\delta    ) = 
   \cJ^{r-1} _{0} \left(\cY^{\sw_{j} }_{q }(0,  y ^{\sw_{j} }_  {\tau } \circ P_\delta (q)  )   \right)_q   + \delta\cdot   \tau_j 
\; . \end{equation}

Hence to achieve the proof of \cref{Pour stars}, it suffices to show:
\[  \liminf_{\delta\to 0}\leb \{{  (\tau_j)_{1 \le j \le J}} \in (\cJ^{r-1}_0 \R)^J: {   \| \tau_j \|\le  \mathscr{B}  \text{ and } }   L_j (  \tau )\in E_j (\eta)  \; , \quad \forall 1\le j\le J\}   >0       \;   ,\]
\[\text{with }  L_j (\tau) :=     
             \frac{
   \cJ^{r-1} _{0} \left(\cY^{\sw_{j} }_{q }(0,  y ^{\sw_{j} }_  {\tau} \circ P_\delta (q)  )   \right)_q   + \delta\cdot   \tau_j 
  }{  \partial_ y  \cY^{\sw_{j} }_{s_o  }(0,  y ^{\sw_{j}} _  {\tau} (p_o)  )     }   \; . \]

When $\delta$ is small, we obtain the two following estimates, which are proven below:

\begin{sublemma} \label{sublemmet=0}
The norm $\|L_j(0)\| $ of the jet $ L_j(0)$ satisfies:  $\|L_j(0)\| \le 2 \mathscr{B} $. 
\end{sublemma} 

\begin{sublemma} \label{sublemmederivee2}
The derivative $D  L_j$ is $C^0$-close to:
\[      \frac{      \delta \cdot  d \tau_j  }{ \partial_ y  \cY^{\sw_{j} }_{s_o }(0,  y ^{\sw_{j}  }_  {s_o})  }  \, . \]
\end{sublemma}

 Also recall that by \cref{inegaliteCdelta}:
 
  \[  1001\cdot J^2\le   \frac{      \delta  }{ \partial_ y  \cY^{\sw_{j} }_{s_o }(0,  y ^{\sw_{j}  }_  {s_o})  }\le \frac{1001\cdot J^2}C\; .\]
     
 Therefore when $\delta\to 0$,  the cluster values of $L_j$ in the $C^1$-topology are mappings of the form: 
\[  \tau  \mapsto a_j+b_j\cdot      \tau_j \;  ,\]
with $\|a_j\|\le  2 \mathscr{B} $ and $1001\cdot J^2\le | b_j | \le 1001\cdot J^2/C$.  
Since  $E_j (\eta) $ is included in the unit ball of  $\cJ^{r-1}_0 \R$, the set $L_j^{-1} (E_j(\eta))$ is included in  the ball of radius $( 2\mathscr{B}+1)/(1001\cdot J^2)<\mathscr{B}$ of  $\cJ^{r-1}_0 \R$. 
Thus, the set of tuples  $\tau= (\tau_j,\hat \tau_j)_{1 \le j \le J} \in  (\cJ^{r-1}_0 \R\times \cJ^{r-1,r}_{p_o}  \R)^J $ such that   $\| \tau_j \|\le  \mathscr{B}$,
 $\| \hat \tau_j \|\le  \mathscr{B}$,
 and $L_j (  \tau )\in E_j(\eta) $ for all $1\le j\le J$  has Lebesgue measure bounded from below by $\frac1{(1001\cdot J^2)^J}  \cdot \prod_{j=1}^J \leb(E_j(\eta))$ which is a positive constant  independent of $\delta\to 0$.
\end{proof}

 \begin{proof}[Proof of \cref{sublemmet=0}] First note that:
\[    L_j (0) :=     
             \frac{
   \cJ^{r-1} _{0} \left(\cY^{\sw_{j} }_{q }(0,  y ^{\sw_{j} }_  {t_o} \circ P_\delta (q)  )   \right)_q    
  }{  \partial_ y  \cY^{\sw_{j} }_{s_o  }(0,  y ^{\sw_{j}} _  {s_o } )     } =:
              \frac{
   \cJ^{r-1} _{0}  (f(q,g(q))_q}{\partial_y f(0,g(0))}
     \; , \]
with $f(q,y)= \cY^{\sw_{j} }_{q }(0,  y)$ and $g(q) = y ^{\sw_{j} }_  {t_o} \circ P_\delta (q) $. Hence it suffices to show that for every $j\le r-1$ it holds:
\[|\partial_q^j f(q,g(q))_{|q=0} |\le 2\cdot \mathscr B\cdot  |\partial_y f(0,g(0))|\; .\]
When $j=0$, we have: 
\[ |\partial_q^j f(q,g(q))_{|q=0} |=| f(0,g(0)) |=  |\cY^{\sw_{j} }_{s_o }(0,  y ^{\sw_{j} }_  {s_o}  ) | \, . 
\]
On the other hand,  with  $z$ the $y$-coordinate of the preimage of $0$ by $F^{\sw_j}_{s_o}$, it holds:
\[   |\cY^{\sw_{j} }_{s_o }(0,  y ^{\sw_{j} }_  {s_o}  ) |=  |\cY^{\sw_{j} }_{s_o }(0,  y ^{\sw_{j} }_  {s_o}  ) -\cY^{\sw_{j} }_{s_o }(0,  z )  | \le \mathscr B \cdot | \partial_y \cY^{\sw_{j} }_{s_o }(0,  y ^{\sw_{j} }_  {s_o}  )|\cdot |  y ^{\sw_{j} }_  {s_o} -z| \, . 
\]
Hence we have indeed:
\[ |  f(0,g(0))  |\le 2\cdot \mathscr B\cdot |\partial_y f(0,g(0))|\; .\]
When $r>j>0$,  we have the Fa\`a di Bruno formula: 
\[  \partial_q^j f(q,g(q))_{|q=0}  = \sum_{k+\ell \le j}   ( \partial _q^k \partial_ y^\ell f )(0,g(0)) \cdot \prod_{n_1+\cdots +n_\ell = j- k}\partial_ q^{n_i}    g(0)  \; .\] 
The derivatives   $\partial_ p^{k}   y ^{\sw_{j} }_  {s_o} $ are   bounded independently of $\delta$, while the derivatives $\partial_q^k P_\delta$ are bounded by $\delta^{1/r}$  when $\delta $ is small. Hence  $\partial_ q^{n_i}    g(q)$ is dominated by $\delta^{1/r}$   when $\delta$ is small. Consequently:
\[  \partial_q^j f(q,g(q))_{|q=0}  = (\partial _q^j f )(0,g(0)) +  \delta^{1/r}   \sum_{k+\ell \le j, \ell\ge 1}O(  ( \partial _q^k \partial_ y^\ell f ) (0,g(0))) \; .\] 
When $j=1$, the domination is $O(\delta^{1/r}  \partial_y f(0,g(0)))$.  If $j\ge 1$, then by \cref{prop distAL}, $D \log | \partial_ y  f |$ is $C^r$-bounded, and so  by integrating, the function  $(q,y)\mapsto \partial_ y f(q,y) $ is equal to $\partial_ y f(0,g(0)) $  times the exponential of a  function $C^r$-bounded independently of $\delta$.  Hence we obtain as well:
\[  \partial_q^j f(q,g(q))_{|q=0}  = (\partial _q^j f )(0,g(0)) +  O(\delta^{1/r}  \partial_y f(0,g(0)))\; .\] 
Hence it remains only to bound $(\partial_q^j  f)(0,g(0))= (\partial^j_q \cY^{\sw_j}_q)(0,g(0))_{|q=0}$ by $\partial_y f(0,g(0)) = \partial_y \cY^{\sw_j}_0(0,g(0))$.

By assumption $(pBl)$, there exists a family $(\tilde{y}_q)_q = (\tilde{y}_{P(q)})_q$  such that $ f(q, \tilde y_q)=\cJ^{r-1}_0 \cY_q^{\sw_j} ( 0 , \tilde{y}_q) = 0$ and $\cJ^{r-1}_{p_o} \tilde{y}_p$ is bounded  independently of $\delta$. Then we have:
\[  f(q,g(0)) =   \int_{ \tilde y_q} ^{g(0)}  \partial_y f( q,t) dt \; .\] 
We recall that $(q,y)\mapsto \partial_y f( q,y)$ is equal to a $\partial_y f(0,g(0))$  times a function of $(q,y)$ which is  $C^{r-1}$-bounded independently of $\delta$. Hence  $\partial_q^j  f(0,g(0))$ is indeed bounded independently of $\delta$ for every $j< r$.
\end{proof}

 \begin{proof}[Proof of \cref{sublemmederivee2}]  Let us show that $L_j $ has its derivative $C^0$ close to
  $\frac{      \delta \cdot  d \tau_j  }{ \partial_ y  \cY^{\sw_{j} }_{s_o }(0,  y ^{\sw_{j}  }_  {s_o})  }$. In order to do so, we first remark that:
   \begin{equation} \label{denominateurbound} \tau \mapsto \frac{ \partial_ y  \cY^{\sw_{j} }_{s_o  }(0,  y ^{\sw_{j}} _  {\tau} (p_o)  )}{ \partial_ y  \cY^{\sw_{j} }_{s_o  }(0,  y ^{\sw_{j}} _  {s_0})} \sim 1  \quad \text{in the $C^1$-topology}\end{equation} 
   Indeed:
   \[\log \frac{ \partial_ y  \cY^{\sw_{j} }_{s_o  }(0,  y ^{\sw_{j}} _  {\tau}(p_o) )}{ \partial_ y  \cY^{\sw_{j} }_{s_o  }(0,  y ^{\sw_{j}} _  {s_0})  }
   =\log \frac{ \partial_ y  \cY^{\sw_{j} }_{s_o  }(0,  y ^{\sw_{j}} _  {\tau}(p_o) )}{ \partial_ y  \cY^{\sw_{j} }_{s_o  }(0,  y ^{\sw_{j}}   _  {0}(p_o))}
     = \int_0^{1}\partial_y \log | \partial_ y  \cY^{\sw_{j} }_{s_o  }(0,  y ^{\sw_{j}} _  {u\cdot \tau} (p_o)  )| \cdot (\partial_u   y ^{\sw_{j}} _  {u\cdot \tau}(p_o)  ) du\; .\]
Also  $\partial_y \log  |\partial_ y  \cY^{\sw_{j} }_{s_o  }|$  is $C^r$-bounded by \cref{prop distAL}, while  the family $( y^{\sw_{j}} _  {u\cdot \tau}(p_o) )_\tau $   is $C^r$-close to be constantly equal to $y ^{\sw_{j}} _  {s_0}$ because it is the large rescaling of a $C^r$-bounded family  by \cref{lem_distAL} and since $\delta$ is small.  Hence the latter integral is $C^1$-small and so \cref{denominateurbound} is valid.

 As the numerator of $L_j$  is $C^0$-bounded, it suffices to show that its derivative is close to $\delta \cdot d\tau_j$.  This is equivalent to show that the following is small:
 \[  \partial_\tau  \cJ^{r-1} _{0} \left(\cY^{\sw_{j} }_{q }(0,  y ^{\sw_{j} }_  {\tau} \circ P_\delta (q) )   \right)_q. \]
 We recall that $(q,t)\mapsto   y ^{\sw_{j} }_  {t} \circ P_\delta (q) $ is $C^r$-bounded  by  \cref{lem_distAL} and $\tau \mapsto t$ is small, thus   $\cJ^{r-1}_0 ( \partial_\tau y ^{\sw_{j} }_  {\tau} \circ P_\delta (q))_q $ is small. 
 On the other hand, $(q,y)\mapsto \cY^{\sw_{j} }_{q }(0,y)$ is also $C^r$-bounded and does not depend on $\tau$. So the composition has the desired property.\end{proof}
  \subsection{Construction of the $C^r$-parablender  from renormalization}\label{def:Rf}
In this subsection we proceed to:
\begin{proof}[Proof of \cref{startrianglesquares}]
Let $\eta>0$ be  small and $\delta <    \eta ^{ 1+\theta}$.  Let    $s_o  =(p_o,t_o)$ be  satisfying $(\star)$, $(\square)$ and $(\triangle)$ with    integers  $(m_j)_{1\le j\le J}  $  and words $(\sw_j)_j \in \prod_{1\le j\le J}  \sA^*_j$   and  with:
 \[\sb_j:=  \sd^{m_j}\cdot \sw_j  \quad \text{for }1\le j\le J \quad, \quad   
\sb_0:=  \sd\cdot \sb_1 \cdots \sb_J \cdot  \sd \qand  \sB:= \{ \sb_0, \sb_1,\dots, \sb_J\} \ \; .\]
Let us show that the system  $\{(F^\sB_{p,t_o})_{p \in \cP}, (F^\sd_{p,t_o})_{p \in \cP}   \}$ can be renormalized to display  a  $C^r$-paraheterocycle.

\noindent \underline{Definition of the renormalization}:	
 Recall that $s_o=(p_o,t_o)$ has been fixed. Let us reparametrize all the families depending on $s$ by this function of~$q\in [-1,1]^{\dim \cP}$:
 \[  s= S(q) := (p_o+  \sqrt[r]{ \eta\delta}\cdot q,t_o)\text{ for }q\in  [-1,1]^{\dim \cP}.\]
 This reparametrization identifies $s_o$ to $0$. 
 Put $H(X,Y):= (\eta^2 \cdot \delta  \cdot X, \eta \cdot \delta \cdot   Y) $ ,  and for every $\sc\in \sB\sqcup \{\sd\}$, let $B^\sc_q$ be the definition domain of 
$F^\sc_q$. Set:
\begin{itemize}
\item $\cR  B^\sc_{q}  :=B^\se \cap H^{-1} (B^\sc_{q} ) \cap H^{-1} \circ (F^\sc_{q})^{-1} \circ H (B^\se)$,
\item $\cR  F^\sc_{q}  :=H^{-1} \circ F^\sc_{q}  \circ H |\cR  B^\sc_{q} $.
 \end{itemize} 
As $\eta$ is small, the family $(H^{-1} \circ F^{\sd}_{q}  \circ H |B^\se)_q$ is $C^r$-close to the constant family equal to:
 \[(x,y)\in B^\se\mapsto (\Lambda_{ 0} \cdot x, \mu_{ 0}\cdot  y)\; .\] 
 Also $\cR  B^\sd_{q}  := H^{-1} \circ (F^\sd_{q})^{-1} \circ H (B^\se)$.  From this we deduce:
 \begin{fact}\label{preestimeRFdr}
 The set $\cR B^\sd_q $ is a sub-box close to 
$[-\Lambda_{s_o}^{-1} , \Lambda_{s_o}^{-1}]\times [-\mu^{-1}_{s_o},\mu^{-1}_{s_o}]$. Also  $\cR F^\sd_q$  is an expanding transformation $C^r$-close to $(x,y)\in \cR B^\sd_q \mapsto (\Lambda_{ s_o} \cdot x, \mu_{ s_o}\cdot  y)$.
 \end{fact}

  We recall that by $(\triangle)$:
\begin{equation} \label{estim lambdar}
 \lambda^{\sb_j}:=   \frac1{\Upsilon^{\sw_j}_{s_o}} \cdot  \mu_{s_o}^{m_j} \cdot \partial_ y  \cY^{\sw_j}_{s_o} (0,  y^{\sw_j}_{s_o})\in\left(\sqrt[2J]{\tfrac J{ J+1}},\sqrt[4J]{\tfrac J{ J+1}}\right) \text{ for every } 1\le j\le J\; . \end{equation} 
 Also by (Dil), we have $\mu_{s_o}\in (-\sqrt[9J]{\tfrac { J+1}J}, -1)$ and so:
\begin{equation} \label{estim lambdar2}  \lambda^{\sb_{o}}:=   \mu_{s_o}^{ 2} \cdot  \prod_{j=1}^J \lambda^{\sb_j}\in 
\left((\tfrac J{ J+1})^{\tfrac12 }, (\tfrac J{ J+1})^{\tfrac14- \tfrac2{9J}}\right)
 \; .\end{equation}

 We define also:
 \begin{equation}\label{bound Yswr0}
Y^{\sb_j} _q  :=  \frac{\bar y^{\sw_j} _q }{\delta \cdot \eta}   \quad \forall 1\le j\le J\qand 
Y^{\sb_o} _q  := \sum_{k=1}^J \mu_{s _o} \cdot \lambda^{b_{k+1}}  \cdots \lambda^{b_{J}}  \cdot Y^{\sb_k} _q \; .
\end{equation}

Using furthermore $(\star)$ and  the first part of $(\triangle)$: 
\begin{equation}\label{bound Yswr}
 C \frac {1-\eta}{1002\cdot J^2}\le \|J^{r-1}_0Y^{\sb_j} _\cQ\|   \le \frac {1+\eta}{1000\cdot J^2}  \quad   \forall 1\le j\le J. 
\end{equation} 
By  \cref{bound Yswr0}, summing $J$-times the latter bound and multiplying by $|\mu_{s_o}|\le \sqrt[9J]{\frac{J+1}J}$ and $|\lambda^{\sb_j}|\le 1$, we have:
\begin{equation}\label{bound Yswr2}
\|J^{r-1}_0Y^{\sb_o} _\cQ\|   \le \sqrt[9J]{\tfrac { J+1} J}\cdot  \frac {1+\eta}{1000\cdot J}    \; .\end{equation}

In the next section,  we will prove the following:
\begin{proposition}\label{estimC1pararepresentationr}
  If $\eta$ is sufficiently small, for any $\delta \in (0, \eta ^{ 1+\theta})$ the following property holds true. 
For any $s_o\in \cS $ satisfying  $(\star)-(\square)-(\triangle)$ with $(\sw_j, m_j)$ defining a set $\sB$,
  for any $\sb \in \sB$ and $q\in [-1,1]^{\dim \cP}$, the set $\cR  B^\sb_{q}$ is a vertical box and  the map $\cR F_{q}^\sb$  is a  hyperbolic transformation.  
Moreover its representations form a family  $(\cR\cX^\sb_q,\cR\cY^\sb_q)_q$ which satisfies the following estimate in the $C^r$-norm of functions of $(X,Y,q)$ when $\eta$ is small:
\[ 
\cR\cX^{\sb} _q (X,Y) = o(1)\qand  \cR\cY^{\sb}_q (X,Y) = Y^\sb_q + \lambda^\sb\cdot  Y+o(1) \, .  \] 
More precisely, the  $o(1)$ denote functions which are  uniformly $C^r$-small among all  $s_o\in \cS$ satisfying  $(\star)-(\square)-(\triangle)$   and  $\delta \in (0, \eta ^{ 1+\theta})$ when $\eta\to 0$. 
 \end{proposition} 
Hence by \cref{estim lambdar,estim lambdar2,bound Yswr,bound Yswr2}, the range of each  $\cR F^{ \sb}_q$ contains the following domain:
\[ R:= I\times (- \tfrac12, \tfrac12)\; .\]
Let $\cJ^r_0 R$ be the subset of $\cJ^r_0\R^2$ formed by $C^r$-jets of families of points $ z_\cQ$ such that  $z_0\in R$.  Note that for every $\sb \in \sB$,  the inverse of $\cJ_0^r \cR F^{ \sb}_\cQ$    is defined on $\cJ^r_0 R$. Also, when $\eta$ is small, 
the restriction  $(\cJ_0^r \cR F^{ \sb}_\cQ)^{-1}| \cJ^r_0 R$ is $C^r$-close to: 
\[  (\cJ^r_0x_\cQ, \cJ^r_0y_\cQ)\in \cJ^r_0 R\mapsto \frac{1}{\lambda^{\sb}}   \left(0,   \cJ^r_0y_\cQ-  \cJ^r_0Y^{\sb} _\cQ\right) \; .\]
 
We recall that the monomials $(e_j)_{1\le j\le J'} $  forms  a normal  basis of $\cJ^{r-1}_0\R$  and we defined $e_j= 0$ for $J'<j\le J$.  Hence there exists a normal   basis by monomials $(\hat e_j)_{1\le j\le J} $ of $\cJ^{r}_0\R$ such that  each $\hat e_j$ has image $e_j$ via the projection $\cJ^{r}_0\R\to \cJ^{r-1}_0\R$.  
 This fixes an identification of $\cJ^r_0 \R$ with $\R^J$, by identifying  $(\hat e_j)_j$ to the canonical basis of $\R^J$.  Put:
  \[\hat e_0:=-\sum_{1\le j\le J}\hat e_j\; .\]    We show below in \cref{sec:rproof existence matrixr}:
  \begin{lemma}\label{existence matrixr} 
  There exists a positive constant  $ K=K(r)$ 
    independent of $ (\eta,\delta, s_o)$ such that the following holds true. Depending  on $ (\eta,\delta, s_o)$,  there is an affine map   $\Psi $ of $\cJ^{r}_0\R\approx \R^J$    which sends $\hat e_j$  to  $\cJ^r_0  Y^{\sb_j}_\cQ$  for every $0\le j\le J$ and  such that 
  \[ \|\Psi(0)\|\le K  \; , \quad  \|D\Psi\|\le K  \qand   \|D\Psi^{-1}\|\le K/v(s_o)  \; .\]
   \end{lemma} 
  Now let us verify the criterium of \cref{Cr parablender criterium}.     Let $B$ be the  ball of radius $1/2$  in  $\cJ^r_0 \R\approx \R^J$.  Note that the following set is a neighborhood of $0\in \cJ^r_0 \R$:
 \[ \Delta:= \left\{ \sum_{0\le j\le J} t_j \cdot \hat e_j : t_j\ge 0\;  \&\;  \sum t_j=J+1 \right\}\; .\]
 We define the following open subsets of $\cJ^r_0\R^2$:
 \[V^{\sb_j} := B\times  \Psi  ( \hat e_j +  \lambda^{\sb_j}  \cdot \Delta)\; ,  \quad \forall 0\le j \le J\]
 We prove below:
   \begin{fact}\label{coveringsquarer} The set $\Delta $ is included in the union $   \bigcup_{j=0}^J(\hat e_j +  \frac{J}{J+1}\cdot \Delta) $.
      \end{fact}     
   By \cref{estim lambdar,estim lambdar2}, the $\alpha= \sqrt{J/(J+1)} - J/(J+1)$-neighborhood of the set   $ \frac{J}{J+1}\cdot \Delta$ is included in $\lambda^\sb \cdot \Delta$. Hence we have:
 \begin{fact}  \label{inclusionalpha} 
 The $\alpha$-neighborhood of $\Delta$  is included in the union $ \hat \Delta :=   \bigcup_{j=0}^J(\hat e_j +  \lambda^{\sb_j} \cdot \Delta) $.
      \end{fact}     
   Hence the following is a neighborhood of $\Psi(\Delta)$:
     \[V^\sB:= \bigcup_\sB V^\sb=  B\times  \Psi  (   \hat \Delta )\; .\]
    {
    Let us first remark:
    \begin{fact}
    The set $V^\sb$ is included in the range of $\cJ^r_0 \cR F^\sb_\cQ$ for every $\sb \in \sB$. 
    \end{fact} 
    
    \begin{proof}
     
  Let $p_1 :   \cJ^r_0 \R \to \R$ be the first coordinate projection and let $\Psi_1 := p_1 \circ \Psi : \cJ^r_0 \R \to \R$, which is affine. By \cref{bound Yswr,bound Yswr2},  $\Psi_1 ( \hat e_j )  = Y^{\sb_j}_0$ is bounded by $ 1/500J^2$ if $1 \le j \le J$ and by $1/500J$ if $j=0$. 
  Recall that $\Psi_1(   \hat e_j )  = \Psi_1 (0)   + D \Psi_1 ( \hat e_j )$. 
  Since $\hat e_0 + \hat e_1 + \cdots + \hat e_J = 0$, 
   the constant term $\Psi_1 ( 0 )$ is then bounded by $(1/500J + J/500J^2)/(J+1) < 1/250J^2$. 
   Addressing now the linear part of $\Psi_1$, 
       this implies that $D \Psi_1 ( \hat e_j )$  is bounded by $1/500J^2+ 1/250J^2 < 1/100J^2$ for every $1 \le j \le J$. 

Remark that $\Delta \subset \cJ^r_0 \R \approx \R^J$ is included  in
 $ [-J-1,J+1]^J$. Hence  for every $\sb \in \sB$, $V^{\sb}$ is included in $B \times \Psi ( [-J-2,J+2]^J )$.    We obtain that $\Psi_1 (u )$ is bounded by $1/250J^2 + J(J+2)/100J^2 < 1/4$ for every $u \in [-J-2,J+2]^J$.
 To conclude, we recall that the range of  $\cR F^{ \sb}_q$ contains $I\times (- \tfrac12, \tfrac12 ) $.
   \end{proof} 
     }
     
   By \cref{inclusionalpha}, when $\eta$ is sufficiently small, the uniform convergence given by \cref{estimC1pararepresentationr} implies:    
     \[ (\cJ^r_0 \cR F^{\sb}_\cQ)^{-1} (V^{\sb } )=   \{0\} \times \Psi ( \Delta) +o(1) \Subset  V^\sB\; .\]
   Hence the criterium of \cref{Cr parablender criterium} is satisfied  and so $(\cR F^\sb_\cQ)_{\sb \in \sB}$ is a $C^r$-parablender with activation domain containing  $0$.

  To show that   the horseshoe induced by $H^{-1}\circ \cR F^\sB_{p,t_o} \circ H$ is homoclinically related to that of $F^{\sA_o}_{p,t_o}$, we proceed as in the proof of \cref{startrianglesquare}. 
  
      This ends the proof of \cref{startrianglesquares}.
 \end{proof}
  \begin{proof}[Proof of \cref{coveringsquarer}]   
Let $t=   \sum_{j} t_j\hat  e_j\in \Delta$. Then there is $0\le i\le J$ such that $t_i\ge 1$. Let us show that $t\in \hat e_i +  \frac{J}{J+1}\cdot \Delta$. Let $x$ be the preimage of $t$ by the map 
$t\mapsto  \hat e_i +  \frac{J}{J+1}\cdot t$.  Observe that its coordinates are:
\[x_j:= \frac{J+1}{J} t_j \quad \forall j\neq i\qand x_i:= \frac{J+1}{J}(t_i-1) \; .\]
There are all non-negative and their sum is $J+1$. Hence   $x$ belongs indeed to $ \Delta$.
 \end{proof}

 \subsection{Well definitiveness and bound on the renormalization}
 In this subsection we prove  \cref{estimC1pararepresentationr}. 
  \begin{proof} 
We consider:
\begin{itemize}
\item $\cR  B^{\sd\cdot \sb_1}_{q}  :=B^\se \cap H^{-1} (B^{\sd\cdot \sb_1}_{q} ) \cap H^{-1} \circ (F^{\sd\cdot \sb_1}_{q})^{-1} \circ H (B^\se)$,
\item $\cR  F^{\sd\cdot \sb_1}_{q}  :=H^{-1} \circ F^{\sd\cdot \sb_1}_{q} \circ H |\cR  B^{\sd\cdot \sb_1}_{q} $. 
\item $ Y^{\sd\cdot \sb_1 } _q := Y^{\sb_1 } _q$ and $\lambda^{\sd\cdot \sb_1 }  := \lambda^{\sb_1 }\cdot \mu_{s_o}\; .$
 \end{itemize}

Let us prove:
\begin{claim}\label{estime b1b2r}
When $\eta$ is small,  for any $\sb \in  \{ \sb_1,\dots, \sb_J\}\cup \{ \sd\cdot \sb_1\}$ and $q\in [-1,1]$, the set $\cR  B^\sb_{q}$ is a vertical box and  the map $\cR F_{q}^\sb :=  H^{-1} \circ F^\sb_q\circ H  | \cR  B^\sb_{q} $  is a  hyperbolic transformation.  

Moreover their representations form families 
$(\cR\cX^\sb_q,\cR\cY^\sb_q)_q$ which satisfy the following estimate in the $C^r$-norm of functions of $(X,Y,q)$ when $\eta$ is small:
\[ 
\cR\cX^{\sb} _q (X,Y) = o(1)\qand  \cR\cY^{\sb}_q (X,Y) =Y^{\sb} _q+ \lambda^{\sb} \cdot  Y+o(1)\; .\]
\end{claim} 
\begin{proof}[Proof of \cref{estime b1b2r}] The proof is similar to that of  \cref{estime b1b2}. 
Note that $\sb  = \sd^{m}\cdot \sw$, with $\sw\in \{\sw_1,\dots, \sw_j\}$.  Put $\sm:= \sd^{m}$.

By \cref{prop_compo_star_exp}, the composition  $ F_q^\sm := (F_q^\sd)^{  m}$ is an expanding transformation; let $B^\sm$ be its domain. 
Then  by \cref{prop_compo_star_mixed},  the composition $ F_q^{\sb} :=   F_q^\sw \circ F_q^\sm$ is a  transformation. In particular $F_q^\sb$ satisfies the cone condition and its domain   $B_q^\sb$ is a sub-box while its range  $F_q^\sb (  B_q^\sb )$
is a horizontal box.  Exactly the  same proof as for \cref{unique intersection} shows:
\begin{lemma}\label{unique intersectionr}For every $(x_2,y_0)\in [-{\eta^2 \cdot \delta}, {\eta^2 \cdot \delta}]\times [-{\eta \cdot \delta}, {\eta \cdot \delta}] $, the plane $\R\times \{(y_0,x_2)\}\times \R$ intersects the graph of $F_q^{\sb}$ at a unique point $(\cX^{\sb}_q (x_2,y_0) , y_0, x_2, \cY^{\sb}_q (x_2,y_0))$.
\end{lemma}
For $(X ,Y ,q)\in [-1,1]^3$, let: 
\[\cR \cX^{\sb}_q (X ,Y ) := \frac1{ {\eta^2 \cdot \delta}} \cX^{\sb}_q ( \eta^2 \cdot \delta\cdot  X ,\eta \cdot \delta\cdot  Y )\qand \cR \cY^{\sb}_q (X ,Y ) := \frac1{\eta \cdot \delta}   \cY^{\sb}_q (\eta^2\cdot \delta\cdot  X ,\eta\cdot \delta\cdot  Y )\; .\]

Similarly to \cref{C1estimate}, we will show below:
\begin{lemma}\label{C1estimater} For the $C^r$-norm of functions of $(X,Y,q)\in [-1,1]^3 $, it holds:
\[ 
\cR\cX^{\sb} _q (X,Y) = o(1 )
\qand  \cR\cY^{\sb}_q (X,Y) =  Y^{\sb } _q+ \lambda^{\sb }\cdot  Y+o(1) \; .
\]
\end{lemma}
Let:
\[ \cR \tilde B^\sb_q:= \{(\cR \cX^\sb_q (X,Y),Y):  X,Y \in [-1,1]\} \; . \]
\cref{C1estimater} implies immediately that  $\cR \tilde B^\sb_q$ is a  vertical box.  
Also the same proof as for \cref{FactC1estimate}   shows that $\cR \tilde B^\sb_q$ is  equal to $\{(X,Y)\in B^\se \cap H^{-1} (B^\sb_q):  p_x \circ H^{-1}\circ  F^\sb_q\circ H(X,Y)  \in  [-1,1]\}$. 
  It remains only to show that 
$ \cR F^\sb_q( \cR \tilde B^\sb_q)\subset B^\se\setminus \partial^u B^\se$ to obtain that $\cR \tilde B^\sb_q=\cR  B^\sb_q$. 
This together with \cref{unique intersectionr} also implies that $\cR F^\sb_q( \cR B^\sb_q)$ is a horizontal box. Recall that by \cref{bound Yswr}:
 \begin{equation}\label{bound Yswbisr}
    | Y^{\sb_j} _{s_o} |   \le  \frac {1+\eta}{1000\cdot J^2} 
    \quad \text{if } j\ge 1\text{ and so }  | Y^{\sd\cdot \sb_1} _{s_o} |   \le   \frac {1+\eta}{1000\cdot J^2} 
    \; .
\end{equation} 
Also by \cref{estim lambdar,estim lambdar2}:
\[ 
| \lambda^{\sb_j}|\le  \sqrt[4J]{\tfrac J{ J+1}}\text{ if } j\ge  1\text{ and so } | \lambda ^{\sd\cdot \sb_1} _{s_o} |   \le    \sqrt[9J]{\tfrac { J+1} J}\cdot 
 \sqrt[4J]{\tfrac J{ J+1}}
 \; .\]
 
 Thus for every $\sb \in  \{ \sb_1,\dots, \sb_J\}\cup \{ \sd\cdot \sb_1\}$:
\begin{equation}\label{estime hauteurr} 
  |Y^ {\sb} _{s_o}  |  +    |\lambda^{\sb}_{s_o}|   < \frac {1+\eta}{1000\cdot J^2} + \sqrt[9J]{\tfrac { J+1} J}\cdot \sqrt[4J]{\tfrac J{ J+1}} <\sqrt[9J]{\tfrac J{ J+1}}  < 
  1 \; .
\end{equation}
Consequently, by the second equality of  \cref{C1estimater} ,  $H^{-1} \circ F^\sb_q \circ H $  sends $\cR \tilde B^\sb_q$ into $[-1,1]\times (-1,1)=  B^\se\setminus \partial^uB^\se$ when $q$ is small.
Therefore $ \cR \tilde B^\sb_q =  \cR  B^\sb_q$. 

Then, by \cref{C1estimater},  the conditions of \cref{CS hyperbolicity} are satisfied and so   $(\cR B^\sb_q , \cR F^\sb_q)$ is a hyperbolic transformation. This achieves the proof of \cref{estime b1b2r}.
  \end{proof}
     
 To finish the proof of  \cref{estimC1pararepresentationr}, it remains only to show that $ \cR B^{  \sb_{o}}_q$ is a vertical box and that $ \cR F^{ \sb_{o}}_q $ is a hyperbolic transformation whose implicit representation satisfies the desired estimate. 
 Let $\sb=\sd\cdot  \sb_{1}\cdots \sb_J$.  We note that $\sb_o= \sb\cdot \sd$. Also by \cref{estime b1b2r,prop_compo_star}, the composition:
 \[ \cR F^{ \sb }_q=  \cR F^{ \sb_J }_q\circ \cdots \circ  \cR F^{ \sb_2 }_q\circ  \cR F^{ \sd\cdot \sb_1 }_q \]
  is a hyperbolic transformation. Let $\cR B^{ \sb}_{q}$ be its domain. 
 
By \cref{estime hauteurr}  and (Dil)  stating that $|\mu_{0}|<\sqrt[9J]{\tfrac { J+1}J} $, we have:
\[\cR F^{ \sb}_{q}(\cR B^{ \sb}_{q})\subset  [-1,1]\times \left( - \sqrt[9J]{\tfrac J{ J+1}}, \sqrt[9J]{\tfrac J{ J+1}}\right)  \subset  [-1,1]\times (- \mu^{-1}_{s_o}, \mu^{-1}_{s_o}) \]

Thus $\cR F^{ \sb}_{q}( \cR B^{ \sb}_{q})$ does not intersect $\partial^u \cR B^{ \sd}_{q}$. Consequently, by \cref{prop_compo_star_mixed2},  the composition 
$ \cR F^{\sd}_{q}\circ  \cR F^{  \sb}_{q}$ is a  transformation and its domain is  a vertical box.  

Hence by \cref{exitence AL}, the transformation $(\cR B^{\sb\cdot \sd  }_{q}, \cR F^{ \sb\cdot \sd  }_{q})$ displays an implicit representation $(\cX_q^{\sb\cdot \sd }, \cY_q^{\sb\cdot \sd  })$. Note that $|\lambda^{\sb_o}|< (\tfrac J{ J+1} )^{1/4-1/9J}<1$. Hence  it suffices to show that  its implicit representation satisfies the conditions of \cref{CS hyperbolicity} to show that $(\cR B^{\sb_o  }_{q}, \cR F^{ \sb_o }_{q})$ is a hyperbolic transformation.
In what follows, we denote by $\epsilon_q(X,Y)$ several functions of $(X,Y,q)$ which are $C^r$-small when $\eta\to 0$. 
Let  $(X_j,Y_j)_{1\le j\le J+1} $ such that:
\begin{multline}
 \cR F_q^{  \sd \cdot \sb_1 }(X_0, Y_0)= (X_1,Y_1)\;, \quad 
\cR F_q^{    \sb_j }(X_{j-1}, Y_{j-1})=(X_{j},Y_{j}) \quad  \forall 1< j\le J\\
\qand 
\cR F^\sd_q(X_{J}, Y_{J})= (X_{J+1}, Y_{J+1}) \end{multline}
  By 
Lemma \ref{C1estimater}, it holds:
\begin{equation}\label{f1r}
 X_0= \epsilon_q( X_1,Y_0)\qand   Y_1 =    Y^{\sb_1} _q+ \mu_{s_o}  \cdot \lambda^{\sb_1}\cdot  Y_0 +\epsilon_q( X_1,Y_0) 
 \end{equation}
\begin{equation}\label{f2r}
   X_{j}= \epsilon_q( X_{j+1},Y_{j}) 
  \qand    Y_{j+1}= Y^{\sb_{j+1} } _q+  \lambda^{\sb_{j+1}}\cdot  Y_{j }+   \epsilon_q( X_{j+1} ,Y_{j})\quad  \forall  1\le  j  < J  \; .
\end{equation}
\begin{fact}\label{fJr}
We have:
\[X_0= \epsilon_q( X_J,Y_0)\qand    
  Y_{J}=
  \sum_{k=1}^J  \lambda^{b_{k+1}}  \cdots \lambda^{b_{J}}  \cdot Y^{\sb_k} _q+ \mu_{s_o} \cdot \lambda^{\sb_{1}}  \cdots \lambda^{\sb_{J}} \cdot Y_0   +\epsilon_q( X_J,Y_0)\]
\end{fact} 
\begin{proof}
By induction on $1\le j\le J$, let us show that
\begin{equation}\label{inductr}
 X_0= \epsilon_q( X_j,Y_0)\qand    
  Y_{j}=
  \sum_{k=1}^j  \lambda^{\sb_{k+1}}  \cdots \lambda^{\sb_{j}}  \cdot Y^{\sb_k} _q+ \mu_{s_o} \cdot \lambda^{\sb_{1}}  \cdots \lambda^{\sb_{j}} \cdot Y_0   +\epsilon_q( X_j,Y_0)  \; .
 \end{equation}
 The step $j=1$ is given by \cref{f1r}. Assume \cref{inductr} holds true at step $1\le j< J$. Then  the first half of \cref{f2r}  with the second part of \cref{inductr} imply:
 \[    X_{j}= \epsilon_q( X_{j+1},Y_{0})  \qand   Y_{j}=
  \sum_{k=1}^j  \lambda^{\sb_{k+1}}  \cdots \lambda^{\sb_{j}}  \cdot Y^{\sb_k} _q+ \mu_{s_o} \cdot \lambda^{\sb_{1}}  \cdots \lambda^{\sb_{j}} \cdot Y_0   +\epsilon_q( X_{j+1},Y_0)\]
 We inject  the first and the second part of the latter equation in respectively the first part of \cref{inductr} and the second part of \cref{f2r} to obtain the induction hypothesis \cref{inductr} at step $j+1$.
 \end{proof}

On the other hand, by Fact \ref{preestimeRFdr}:
\begin{equation}\label{f3r}
 X_J=  \Lambda^{-1}_o\cdot  X_{J+1}+\epsilon_q(X_{J+1},Y_J)
\qand 
 Y_{J+1}=  \mu_o \cdot Y_J +\epsilon_q(X_{J+1},Y_J)\; .
 \end{equation}
Hence the second equality of  \cref{fJr} and the first part of \cref{f3r}  enables to deduce:
\begin{equation}\label{f5r}
 X_J=  \Lambda^{-1}_o\cdot  X_{J+1}+\epsilon_q(X_{J+1},Y_0)\qand
  Y_{J}=
  \sum_{k=1}^J  \lambda^{\sb_{k+1}}  \cdots \lambda^{\sb_{J}}  \cdot Y^{\sb_k} _q+ \mu_{s_o} \cdot \lambda^{\sb_{1}}  \cdots \lambda^{\sb_{J}} \cdot Y_0   +\epsilon_q( X_{J+1},Y_0)
  \end{equation}
which together with the first equality of  \cref{fJr}  and  with the second part of \cref{f3r} imply:

\[
 X_0= \epsilon_q( X_{J+1},Y_0) \qand   Y_{J+1}=
   \sum_{k=1}^J  \mu_{s_o} \cdot \lambda^{\sb_{k+1}}  \cdots \lambda^{\sb_{J}}  \cdot Y^{\sb_k} _q+ \mu_{s_o}^2 \cdot \lambda^{\sb_{1}}  \cdots \lambda^{\sb_{J}} \cdot Y_0   +\epsilon_q( X_{J+1},Y_0)  \; .
\]   
These   are  the desired bounds on the representation $(\cR\cX^{\sb_o} _q, \cR\cY^{\sb_o} _q)$ of $\cR F_q^{\sb_o}=\cR F_q^{\sb\cdot \sd}$.
 \end{proof}

\begin{proof}[Proof of \cref{C1estimater}] 
 We will denote again by  $\epsilon_q(X,Y)$ several different functions of $q$, $X$ and $Y$ which are  uniformly $C^r$-small  when $\eta$ is small.  

Let $(x_0,y_0)=  \delta\cdot (\eta^2\cdot X_0,\eta\cdot Y_0) $ be sent by $F^\sm_q $ to $(x_1,y_1)= z^\sw_q + (\eta\cdot X_1,\eta\cdot Y_1)$ and then by $F^\sw_q$ to $(x_2,y_2)= { \delta}\cdot (\eta^2\cdot X_2,\eta\cdot Y_2)$: 
\[(x_0,y_0)= {\delta}\cdot (\eta^2\cdot X_0,\eta \cdot Y_0) \stackrel{ F^\sm _q}{\to}(x_1,y_1)= z^\sw_q +  (\eta\cdot X_1,\eta\cdot Y_1) \stackrel{ F^\sw _q}{\to}(x_2,y_2)= {\delta}\cdot (\eta^2\cdot X_2,\eta \cdot Y_2)\; .\] 

We have $x_1= \cX^\sw_q (x_2,y_1)$ and $y_2= \cY^\sw _q(x_2,y_1)$. Hence with $(x_q^\sw, y_q^\sw):= z_q^\sw$:
\begin{equation}\label{Z_1Z_2}x_q^\sw +\eta\cdot  X_1 = \cX^\sw_q ({\eta^2 \cdot \delta}\cdot  X_2, y^\sw_q +\eta\cdot  Y_1)\qand 
  {\eta \cdot \delta}  \cdot Y_2 = \cY^\sw_q ({\eta^2 \cdot \delta}\cdot  X_2, y^\sw_q +\eta\cdot  Y_1)\; .\end{equation}
  Hence, we have in the $C^r$-norm:
\[x_q^\sw +\eta \cdot  X_1 = \cX^\sw_q (0, y^\sw_q)  + \partial _y  \cX^\sw_q (0, y^\sw_q)\cdot   \eta\cdot  Y_1 + \eta\cdot \epsilon_q(X_2,Y_1)\]
As $F^\sw_q(  z_q^\sw)=\bar z^\sw_q= (0, \bar y^\sw_q) $, we have  $x_q^\sw =   \cX^\sw_q (0, y^\sw_q) $ and so:
\begin{equation}\label{X_1Y_1}   X_1 =  \partial _y  \cX^\sw_q (0, y_q^\sw) \cdot   Y_1 + \epsilon_q(X_2,Y_1)\; .\end{equation}

{We recall that $F^\sd_q$ is linearizable,  
 via a conjugacy $h_q$ from $F^\sd_q(B^\sd_q)$  onto a neighborhood of $0\in \R^2$   such that:
\[h_q(0)=0\;, \quad \partial_y h_q(0)=(0,1)=\partial_y h_q^{-1}(0) \qand  F^{\sd} _q(z  )= h_q^{-1} \circ \mathrm{diag} (\Lambda _q, \mu_q ) \circ h_q(z )\; . \]}
 Recall that $\sm= \sd^m$.  Let $G_q$ be the inverse of 
$z\mapsto F^{\sm} _q(z) - z^{ \sw} _q$. With $Z_1:= (X_1,Y_1)$, note that:
\[  {\delta}\cdot (\eta^2\cdot X_0,\eta \cdot Y_0) = G_q( \eta\cdot  Z_1)=
h_q^{-1} \circ \mathrm{diag} (\Lambda^{-m} _q, \mu^{-m}_q ) \circ h_q(z_q^{ \sw}+ \eta\cdot  Z_1 )  \; .
\]
As $\delta \le     \eta ^{ 1+2\frac{ \log|\mu_o|}{\log |\Lambda_o| -\log|\mu_o|}}$,   $\Lambda^{-m} _q$ is small compared to $\delta\eta^2$.  
Using this,    $(\triangle)$ and that   $z_q^{\sm\cdot \sw}:= G_q(0)$, we obtain:
\[  {\delta}\cdot (\eta^2\cdot X_0,\eta \cdot Y_0)  = z_q^{\sm\cdot \sw} +
D_{z_q^{\sm \cdot \sw}}  h_q^{-1}   (\delta \eta^2\cdot \epsilon_q(Z_1), \mu^{-m}_q \cdot p_y  \circ D_{z_q^{ \sw}}h_q( \eta\cdot  Z_1 ) + \mu^{-m}_q \cdot \eta\cdot \epsilon_q(Z_1))   
\; .\]
We simplify using that $\mu_q^{-m}\asymp \delta$:
\[   (\eta \cdot X_0,  Y_0)  = \frac{z_q^{\sm\cdot \sw}}{\delta\cdot \eta} +
D_{z_q^{\sm \cdot \sw}}  h_q^{-1}   ( \eta \cdot \epsilon_q(Z_1), \delta^{-1}\mu^{-m}_q \cdot p_y  \circ D_{z_q^{ \sw}}h_q(   Z_1 ) +  \epsilon_q(Z_1))   
\]
Now we infer that $z^\sw_q$ is on the strong unstable manifold of $0$ and so  $z^{\sm \cdot \sw}_q$ is $\Lambda^{-m}$ close to $0$. As $\partial_y h_q^{-1}(0)=(0,1)$, we have $\partial_y h_q^{-1}(z_q^{\sm \cdot \sw})=(0,1)+o(\eta)$. Consequently:
\[   (\eta \cdot X_0,  Y_0)  =
  ( \eta\cdot  \epsilon_q(Z_1), \delta^{-1}\mu^{-m}_q \cdot p_y  \circ D_{z_q^{ \sw}}h_q(   Z_1 ) +  \epsilon_q(Z_1))   
\]
Then by \cref{X_1Y_1}, we can substitute $X_1$ by a linear function  of $Y_1$ plus an error term in $(X_2,Y_1)$. This gives:
\[  X_0= \epsilon_q (X_2,Y_1)\qand     Y_0   =
  \delta^{-1}\mu^{-m}_q \cdot p_y  \circ D_{z_q^{ \sw}}h_q( \partial _y  \cX^\sw_q (0, y_q^\sw)  ,1 )\cdot Y_1 +  \epsilon_q(X_2, Y_1)  \; . 
\]
and so:
\begin{equation}\label{X0X2Y1}   X_0= \epsilon_q (X_2,Y_1)\qand     Y_0   =
  \delta^{-1}\mu^{-m}_q \cdot \Upsilon^\sw_q \cdot Y_1 +  \epsilon_q(X_2, Y_1)  \; . 
\end{equation}
By \cref{conseq:triangle},  $\delta \mu_q^{m}\asymp 1$ and $\Upsilon_q^\sw\asymp 1$,  the second part of the latter equation gives:
\begin{equation}\label{Y1Y0} Y_1=  \frac{\delta \mu^{m}_q}{\Upsilon^\sw_q}\cdot Y_0 +  \epsilon_q(X_2, Y_0)  \; . \end{equation} 
which together with the first part of \cref{X0X2Y1} leads to one of the two estimates claimed by the lemma:
\[  X_0= \epsilon_q (X_2,Y_0).\] 
By the second part of \cref{Z_1Z_2}, we have:
\[
{\eta \cdot \delta}\cdot    Y_2 =   \cY^\sw_q ({\eta^2 \cdot \delta}\cdot  X_2, y^\sw_q +\eta\cdot  Y_1)  =  \cY^\sw_q (0,  y^\sw_q+\eta \cdot Y_1 ) + \eta \cdot \delta\cdot \epsilon_q(X_2,Y_1) \]
\[    = \cY^\sw_q (0, y^\sw_q)+\eta \cdot \partial_y  \cY^\sw_q (0, y^\sw_q )   \cdot  \exp \circ \psi(\eta \cdot \delta \cdot q  , \eta\cdot  Y_1)\cdot  Y_1  + \eta \cdot \delta\cdot \epsilon_q(X_2,Y_1)\]
where $\psi$ is a function given by the distortion bound of \cref{consequence dist}.   It vanishes  at $0$ and it is $C^r$-bounded  independently of $\sw$.  
Now we infer that $\cY^\sw_q (0, y^\sw_q)=\bar y^\sw _q$;  also 
by $(\triangle)$, we have $ \partial_y  \cY^\sw_q (0, y^\sw_q )  \asymp  \delta $. This gives:
\[    Y_2=\frac1{\eta \cdot \delta}  \bar y^\sw_q+\frac{1}{ \delta }\cdot \partial_y  \cY^\sw_q (0, y^\sw_q )   \cdot   Y_1   + \epsilon_q(X_2,Y_1)\; .\]
 We substitute $Y_1$ by the function of $(X_2,Y_0)$ given by  \cref{Y1Y0}   to obtain:
\[
Y_2 =   Y^\sb_q +  \frac{     \mu_q^{m}    \cdot    \partial_y  \cY^\sw_q (0, y^\sw_q )   } { \Upsilon^\sw_q }  \cdot Y_0 +\epsilon_q(X_2,Y_0)\; .
\]
We conclude by remarking that $\mu_q^m/\mu^m_{0}$,  $ \Upsilon^\sw_q/\Upsilon^\sw_{0}$ and  $\partial_y  \cY^\sw_q (0, y^\sw_q )/ \partial_y  \cY^\sw_{0} (0, y^\sw_{0} ) $ are $C^r$- close to $1$. This gives the second desired estimate.
\end{proof}

\subsection{Proof of \cref{existence matrixr}}\label{sec:rproof existence matrixr}
First let us notice that an immediate consequence of  \cref{prop distAL} is:
  \begin{fact}\label{def Vr}
There exists $V>1$ such that for every $(p_o,t_o) \in \cP\times \cT$, for every $\sw \in \bigsqcup_j\sA^*_j$, it holds:
\[ |\cJ^r_{p_o}    \bar y ^\sw _{ t_o}  | \le  V\; . \]
\end{fact}
Let us show \cref{existence matrixr} which states   that  there exits    an affine map   $\Psi$ of $\cJ^{r}_0\R\approx \R^J$    which sends $\hat e_j$  to  $\cJ^r_0 Y^{\sb_j}_\cQ$  for every $0\le j\le J$ and so that 
$\Psi$ and $\Psi^{-1}$ are uniformly bounded when $\eta\to 0$.

\begin{proof}[Proof of  \cref{existence matrixr}] Let $L$ be the  linear map  of matrix $A\times B^{-1}$ where:
\[ 
A:= \begin{bmatrix}1&\dots & 1\\ \cJ^r_0 Y^{\sb_0}_\cQ &\dots & \cJ^r_0 Y^{\sb_J}_\cQ \end{bmatrix}\qand B:=  \begin{bmatrix}1&\dots & 1\\\hat e_0&\dots & \hat e_J\end{bmatrix}
\]
and define   the inclusion $\iota: (x_j)_j\in \R^J\mapsto  [1:x_1:\cdots :x_J] \in \P^J(\R)$. We notice that the map:
\[  \Psi:= \iota^{-1}\circ L \circ \iota\]
is well defined, affine and sends $\hat e_j$  to  $\cJ^r_0 Y^{\sb_j}_\cQ$  for every $0\le j\le J$. 
Hence it suffices to show that $A\times B^{-1}$ and its inverse are bounded.  Note that $B$ does not depend on $\eta$ and since $\hat e_0=-\sum_{1\le j\le J}  \hat e_j$, its  determinant is $J+1$, and so $B$ is invertible. 
   It remains to show that $A$ and its inverse are uniformly bounded when $\eta\to 0$. 
 
 We recall that by \cref{bound Yswr0}:
\[Y^{\sb_j} _q  :=  \frac{\bar y^{\sw_j} _q }{\delta \cdot \eta}   \quad \forall 1\le j\le J\qand 
Y^{\sb_o} _q  := \sum_{k=1}^J \mu_{s_o} \cdot \lambda^{\sb_{k+1}}  \cdots \lambda^{\sb_{J}}  \cdot Y^{\sb_k} _q\]
  
  By $(\triangle)$, we have  $ \lambda_{j,\eta}\in (1/2,1)$ and recall that $\mu_{s_o} \in (-2,-1)$. Hence it suffices to show  
  that   when $\eta\to 0$, the following matrix  is  uniformly bounded and its determinant of the order of $v(s_o)$:
\[\check A:= \begin{bmatrix} \cJ^r_0 Y^{\sb_1}_\cQ(0)&\dots & \cJ^r_0Y^{\sb_J}_\cQ(0)\end{bmatrix}\]
By \cref{bound Yswr}, the $J'$ first rows of $\check A$ are bounded by $  \frac {1+\eta}{1000J^2} $.  By \cref{bound Yswr}, the $J-J'$ last rows are:
\[ \begin{bmatrix} \cJ^{r-1,r}_0 Y^{\sb_1}_\cQ(0)&\dots & \cJ^{r-1,r}_0Y^{\sb_J}_\cQ(0)\end{bmatrix}\]
We recall that $Y^{\sb_j}_q(0)= \frac1{\delta \eta} \bar y^{\sw_j}_t(p_o+ \sqrt[r]{\eta\delta} q)$. Hence the latter matrix is equal to:
\[ \begin{bmatrix} \cJ^{r-1,r}_{p_o} \bar y^{\sw_1}_{t_o}  &\dots & \cJ^{r-1,r}_{p_o} \bar y^{\sw_J}_{t_o}   \end{bmatrix}\]
  By \cref{def Vr}, this matrix is bounded by $V$. Hence the matrix $A$ is uniformly bounded as $\eta\to 0$.
  
   It remains only to show that its inverse is also uniformly dominated by $1/v(s_o)$. To this end, it suffices to show that the  absolute value of the determinant of $ A$ is uniformly bounded from below by a positive constant times $v(s_o)$.   It order to show this, 
we notice that by $(\star)$, $(\triangle)$ and \cref{bound Yswr}:
\begin{eqnarray}\label{estim_R_r}
 \cJ^{r-1}_0  Y^{\sb_k} _{\cQ} =     \lambda_{k} \cdot e_k  +o(1)\; , &\quad 
 \frac{1-\eta}{1002 J^2} \le | \lambda_k| \le \frac{1+\eta} {1000 J^2} \quad &
  \text{if } k\le J'.
  \\ 
  \cJ^{r-1}_0  Y^{\sb_k} _{\cQ}(0)=   0  +o(1)&& \text{if } k> J'\; .
\end{eqnarray}
We recall that: 
\begin{equation}\label{estim_R_r2}
 \cJ^{r-1,r}_0 Y^{\sb_k} _{\cQ}(0)=    \cJ^{r-1,r}_{ p_o}  \bar y^{\sw_k} _{t_o}   \; .
\end{equation}

Thus,  $\check A$ is close to:
\[
\left( 
\begin{array}{cc}
\text{diag }
(  \lambda_{k} )_{1\le k\le J'} & 0 \\ 
 {[   \cJ^{r-1,r}_{ p_o}  \bar y^{\sw_k} _{t_o}   ]_{1\le  k\le J'}}
  & [   \cJ^{r-1,r}_{ p_o}  \bar y^{\sw_k} _{t_o}   ]_{J'< k\le J }
\end{array} 
\right)
\]
Thus by $(\square)$, it holds:
\[|\det \check A|=  \prod_{1\le k\le J'} | \lambda_{k} | \cdot \left|\det [   \cJ^{r-1,r}_{ p_o}  \bar y^{\sw_k} _{t_o}   ]_{J'< k\le J }\right|+o(1)\ge  \left( {\frac{1}{2} } \right)^{J'}\cdot \frac{v(s_o)}2+o(1)\; .\]
 This achieves the proof of \cref{existence matrixr}.
 \end{proof} 
 
 \section{Proof of  general   \cref{maintech}}\label{sec:maintech}
The proof is done in four steps. Before this,  let us start with a few useful lemmas.  As the domains $(B^\sa_p)_{\sa\in \sA}$ of $(F^\sa_p)_{\sa\in \sA}$ are disjoint, for every $\sw\neq  \sw'\in \sA^*$ of same length $|\sw|=|\sw'|$, the domains $B^\sw_p$ and $B^{\sw'}_p$ of $F^\sw_p$ and $F^{\sw'}_p$ are disjoint. From this we deduce:
\begin{fact} \label{combi_utile}
Given $\sw, \sw'\in \sA^*$  and $k$ such that  $|\sw|\ge k$ and $|\sw' |\ge  |\sw|-k$,  if $F^k_p (B^\sw_p)$ intersects $B^{\sw'}_p$, then the  $|\sw|-k$ last letters of $\sw$ are the $|\sw|-k$ first letters of $\sw'$.
\end{fact}
For $1\le k\le \infty$, we  denote by $C^k_o(\cP, \R^m)$ the closure of the set of  $C^k$-functions  supported by $int\, \cP$. Given an Euclidean ball $\cT$, we denote by  $C^k_o(\cP, \R^m)_\cT$ the space of $C^k$-families $(u_t)_{t\in \cT}$ of functions $u_t\in C^k_o(\cP, \R^m)$ such that $u_0=0$.

\subsection{First step: replication and unfolding the blenders}

For $1\le k \le r$,  with $\cJ^k_{p_o} \R$ the space  of $r$-jets of functions from $\cP$ to $\R$ at some point $p_o\in \cP$, let:
\[ J_k:= \dim \cJ^k_{p_o} \R\qand N_k:=  \prod_{j=k+1}^r  J_j \; .\]
{
As we have two blenders, we will see in the \cref{blender repli} that we can display an arbitrarily large number of blenders which can be unfolded independently.
We need one blender to construct a source $\Omega_p$.
To construct a $C^1$-parablender, we need to unfold $J_1$ unstable manifolds of $F^{\sA_o}_p$ passing through  $\Omega_p$ with center multiplier close to $-1$.
To construct a  $C^2$-parablender we need $J_2$ $C^1$-parablenders, and so on to construct a $C^{k+1}$-parablender we need  $J_{k+1}$ $C^k$-parablenders.
Hence we need $N_0 + 1$ blenders.}  Now fix $\ell$ sufficiently large such that:
\begin{equation}\label{def:ell} N_0+1 \le 2^\ell \; .\end{equation}

For every word $\gamma=\gamma_1\cdots \gamma_\ell \in \{ \alpha,\beta\}^\ell $, we consider:
\[ \sA_\gamma:= \{ \sa_1\cdots \sa_\ell\in \sA_o^\ell  :\; \sa_j\in  \sA_{\gamma_j},\; \forall 1\le j\le \ell \}\; .\]
We now consider the system $F^{\sA_\gamma} _p:= (F^\sa_p)_{\sa\in \sA_\gamma}$ of hyperbolic transformations for every $\gamma \in \{ \alpha,\beta\}^\ell $.

\begin{fact}\label{blender repli} For every $\gamma\in \{  \alpha,\beta\}^\ell $,
the system  $F^{\sA_\gamma} _p$ is a  blender  with  activation domain $U\ni 0$.
\[
\bigcup_{\sa\in \sA_\gamma} F^\sa_p ( U\cap B^\sa_p )\supset cl(U)\quad \forall \gamma \in \{\alpha, \beta\}^\ell\; .\] 
\end{fact} 
\begin{proof} 

Let $\gamma=: \gamma_1\cdots \gamma_\ell $, with $\gamma_j\in \{\alpha, \beta\}$. We observe that $\sqcup_{\sA_\gamma} F^\sa_p= \sqcup_{\sA_{\gamma_\ell }} F^{\sa_\ell}_p\circ \cdots \circ \sqcup_{\sA_{\gamma_1}} F^{\sa_1}_p$.  Also we have by $(P_2)$  that
$\bigcup_{\sa\in \sA_{\gamma_j}} F^\sa_p ( U\cap B^\sa_p )\supset cl(U)$
for every $1\le j\le \ell $. Then the fact follows by induction on $\ell\ge 1$.
\end{proof}

For every $\sa\in \sA_o^*$, we denote
$ B^{\sa\cdot \sd_o} _p :=  (F^\sa_p)^{-1}(B^{\sd_o}_p)$.  The two following immediate consequences of \cref{combi_utile}  will enable to unfold the horseshoes $\sqcup_{\sA_\gamma} F^\sa$ independently nearby $B^{\sd_o}_p$: 
\begin{itemize} 
 \item[$(\sqcup_1)$]
 for all $\sa\in\sA^\ell_o$ and $0< k< \ell$, the sets $F^k_p( B_p^\sa)$ and  $   B_p^{\sd_o}$  are disjoint.
 \item[$(\sqcup_2)$] for all $\sw,\sb  \in\sA_o^*$ and $0\le  k\le  |\sw|$, if  $F_p^k( B^{\sw\cdot \sd_o}_p  )$ intersects $B^{\sb\cdot \sd_o }_p $, then there is $\sc\in \sA_o^*$ such that  $\sw=\sc\cdot \sb$ and  $|\sc|= k$. In particular,
 $k=|\sw|-|\sb|$.
  \end{itemize}

   \begin{proposition}\label{proof sqcup2} Let $\cT$ be a product of Euclidean balls and for every $\gamma\in  \{\alpha, \beta\}^\ell$, let
    $ (  u^\gamma_t  )_{t\in \cT}$ be a small family in $C^{\infty}_o(\cP, \R^2)_\cT$.
    Then there exists  a $C^{\infty}_o$-unfolding  $F^{\sA_o}_{\cP \times \cT}$  of $F^{\sA_o}_{\cP}$  such that:
\[ 
F^\sw_{p,t}(z)= F^\sw _p(z) +u_t^\gamma(p) \quad \text{for any $p\in \cP$, $t\in \cT$,   $\gamma\in \{\alpha, \beta\}^\ell$,
nonempty  $\sw \in \sA_\gamma^* $ and $z\in B^{\sw\cdot \sd_o^2}_{p}$}\; .\]
\end{proposition} 
\begin{proof} 
Let $(\rho_p)_{p\in \cP}$ be a family of  bump functions $\rho_p: B^\se \to \R$ equal to $1$ on $B^{\sd_o^2}_p   $ and with support in $ B^{\sd_o}_p$.
For every $\sa\in \sA_o$, let $\tilde F^\sa_p$ be an extension $F^\sa_p$ to a neighborhood of $B^\sa_p$, which depends $C^{\infty}$ on the parameter $p$.
For every $\sc\in \sA_o^\ell $,  we denote by  $\tilde F^\sc_p$ the composition of the latter extensions. Also we define a $C^{\infty}$-close to identity function $ g^\sc_{p,t} : B^\sc_p\to \R^2$ by:
\[  \tilde F^\sc_p  \circ  g^\sc_{p,t }  = F_p^{ \sc }  +  u^{\gamma}(p,t) \cdot  \rho_p\circ F^\sc_p     \quad \text{ if } \sc\in \sA_\gamma\subset \sA_o^\ell\; .\]
As $\rho_p $ vanishes nearby $\partial^s B^\se$, the map $g^\sc_{p,t}$ coincides with the identity nearby $\partial^s B^\sc_p$. As the union $\bigsqcup_{\sc \in \{\alpha, \beta\}^\ell } B^\sc_p$ is disjoint,  for every $\sa\in \sA_o$, we can define the maps:
\[ g^\sa_{p,t}: z\in  B^\sa_p\mapsto
\left\{
\begin{array}{cl}
z
&\text{ if } z\notin  \bigsqcup_{\sc \in \sA_o^\ell }   B^\sc_p\\
g^\sc_{p,t}(z) & z\in  B^\sc_p\text{ with }\sc \in \sA_o^\ell \end{array}\right.\]
and
\[  F^{\sa}_{p,t}:  z\in B^\sa_p\mapsto  F^{\sa}_{p}\circ g^{\sa}_{p,t}(z)\; .\]
As $g^{\sa}_{p,t}$ is $C^{\infty}$-close to the identity  and equal to the identity nearby $\partial^s B^\sa_p$, the map $F^{\sa}_{p,t}$ is a hyperbolic transformation for every $t$. Also these form a $C^{\infty}_o$-unfolding  $F^{\sA_o}_{\cP\times \cT}  $  of $F^{\sA_o}_\cP$.
Let us show that it  satisfies the desired property.
Let $\gamma\in \{\alpha,\beta\}^\ell $, $\sw\in   \sA_\gamma^*$ nonempty  and $z\in B^{\sw\cdot \sd_o^2}_{p,t}$. Let $\sw=:\sc_1\cdots \sc_k$, with $\sc_j\in \sA_\gamma$.
Observe that $
F_{p,t}^{(k-1)\ell} (z)= F_{p,t}^{\sc_1\cdots \sc_{k-1}}(z)$ belongs to $B^{\sc_k\cdot {\sd_o^2}}_p $.   Then  by $(\sqcup_2)$ with any $\sb\in  \sA_o^\ell$,
for every $j\neq (k-1)\ell$ and $j< k\cdot \ell$, the   iterate
$F_{p,t}^{j}(z)$  is not in  $\sqcup_{\sc\in \sA_o^\ell } B^{\sc\cdot {\sd_o}}_p$.   Hence we have:
\[ F^{ \sw  }_{p,t}  (z) = \tilde F^{\sc_k}_p\circ   g^{\sc_k} _{p,t} \circ F_p^{  \sc_1\cdots \sc_{k-1} } (z) \]
\[=
F^{\sc_k}_p\circ   F_p^{  \sc_1\cdots \sc_{k-1} } (z)+u^{\gamma }(p,t)\cdot\rho_p\circ F_p^{\sc_k}   \circ F_p^{  \sc_1\cdots \sc_{k-1} } (z)  
\]
\[=
F^{\sw}_p  (z)+  u^{\gamma} (p,t)
\; .\]
\end{proof} 
\begin{remark}\label{remar sqcup2}
In this proposition we did not use the linear form of $F^{\sd_o}_p$ given by $(P_1)$  but just the fact that its domain is disjoint 
from the one of $\sqcup_{\sA_o} F^\sa$. 
\end{remark}
\subsection{Second step: creation of a source with multiplier close to $-1$}
To display a source with multiplier close to $-1$, we are going to use the blender
$F_p^{\sA_{\gamma_o}}$, with $\gamma_o:= \alpha^\ell \in \{\alpha, \beta\}^\ell$  and perform a perturbation localized at $B^\sd_p$.
{By \cref{typic source}, there exists  an unfolding   $ F _{\cP\times \cT}  $ of $ F_\cP$  such that for every $\epsilon\in(0, \sqrt[9J_r]{\tfrac { J_r+1}{J_r} }-1)$, for a.e.  $t_o\in \cT$  and a.e. $p_o\in \cP$, there exist
a neighborhood $V_{p_o}\ni p_o$, a word $\spd$ of the form $\spd ={\sd_o}\cdots {\sd_o}\cdot \sw$  with $\sw\in \sA_{\gamma_o}^*$   such that for every $p \in V_{p_o}$ , a restriction of the  iterate  $F^{\spd}_{p,t_o}$ is  an expanding transformation whose  source    is $\epsilon$-close to $0$, with  weak unstable eigenvalue $\mu_o \in (-1-\epsilon ,-1)$ and with  weak unstable eigenvector $(\nu_o, 1)$ with $|\nu_o|<\epsilon$. Moreover the range of $F^{{\sd}}_{p,t_o}$ contains the source of $F^{\sd_o}_{p,t_o}$. 

Up  to shrinking we can assume that for each $p_o$ which is not dyadic, the neighborhood $V_{p_o}$ is dyadic, that is of the form $\cP_{p_o}=\prod_i (j_i 2^{-N},(j_i+1) 2^{-N})$ for $(j_i)_i\in \{ 0,..., 2^N-1\}^d$. We can assume $N$ minimal; then these cubes are pairwise disjoint.  This partition covers a.e.  $ [0,1]^{\dim \cP}$ because a.e.  $p_o$ therein displays a neighborhood $ V_{p_o}$.

Up to a prevalent perturbation, we can assume that $(F_p)_{p\in \cP}= (F_{p,t_o})_{p\in \cP}$. Also, we can assume  that $\cP=\cP_{p_o}$ for some $p_o$.  In other words,  we can assume that:
\begin{claim} \label{typic source0 claim} For every $\epsilon>0$,
there exists $\spd $ of the form $\spd ={\sd_o}\cdots {\sd_o}\cdot \sw$  with $\sw\in \sA_{\gamma_o}^*$
  such that for every $p\in \cP $, the iterate  $F^{\spd}_{p}$ is  an expanding transformation  with source $\Omega_p$ $\epsilon$-close to $0$, with weak unstable eigenvalue $\mu_{p} \in (-\sqrt[9J]{\tfrac { J_r+1}{J_r} } ,-1)$, weak unstable eigenvector $(\nu(p), 1)$ with $|\nu(p)|<\epsilon$ and containing   the source of $F^{{\sd_o}}_p$ in its image.   \end{claim}

We shall now renormalize $F_p$ to put $\Omega_p$ at $0$ and its weak unstable direction vertical.   Let:
\[H_{p}:(x,y)\in B^\se =\Omega_p+ (1-2\epsilon)\cdot (x+\nu(p)\cdot y, y) \; .\]

We observe that the affine map $H_{p}$ sends $B^\se$ into $B^\se$ and is close to the identity when $\epsilon $ is small. Then up to replacing each $F^\sa_p$  by the intersection of the graph of  $H_p^{-1} \circ  F_p^{\sa} \circ H_p$ with $B^\se\times B^\se$, we still have a system of transformation $F^\sA_p$, which satisfies $(P_2)$ and so
\cref{blender repli} 
and 
\cref{proof sqcup2} by \cref{remar sqcup2}, but now the source of $F^{\sd_o}_p$ is not anymore $0$. Instead we have:
\begin{enumerate}[$(i)$]
\item[\emph{(Dil)}] For every $p\in \cP$, the source of the expanding transformation $F^{\spd}_p$   is $0$,  has weak eigenvalue $\mu_p \in  (-\sqrt[9J_r]{\tfrac { J_r+1}{J_r} } ,-1)$ and  weak unstable  direction equal to  $\{0\}\times \R$.
Moreover, the source of $F^{\sd_o}_p$ is in the repulsion basin  of $F^{\spd}_p$.
\end{enumerate}

\subsection{Third step: creation of $C^1$-parablenders}
By \cref{def:ell}, there are $N_0=N_1\times J_1$ different elements $(\gamma_{k,j})_{1\le k\le N_1, 1\le j\le J_1}$  of  $\{\alpha,\beta\}^\ell\setminus \{\gamma_o\}$.

The unfolding will be parametrized by the Euclidean unit ball $\cT$ of $\R^{J^2_1}$. Its definition involves the following lemma that will be generalized and proved in \cref{sec:transversalitylemma}.
  \begin{lemma}\label{transversalite1}
There exists  a  family $\phi= (\phi_t)_{t\in \cT}  \in C^\infty_o(\cP, \R^{J_1})_\cT$ such that $\phi_0=0$  and   it holds:
  \begin{enumerate}
\item[\emph{(Tr)}] For almost every $(p_o,t_o)\in \cP\times \cT$,
the differential of  $t\in \cT \mapsto  \cJ^1_{p_o} \phi_{t}  $  is invertible at $t_o$.
\end{enumerate} 
\end{lemma} 
Let $(\phi_{1,t},\dots, \phi_{J_1,t})$ be the coordinates of $\phi_t$.
For $t= (t_1,\dots, t_{N_1})\in \cT^{N_1}$ and $\gamma\in \{\alpha, \beta\}^\ell$, we define:
\[ u^\gamma_t(p)=  \left\{
\begin{array}{cl} 
(0, 1) \cdot \phi_{j,t_k}(p)& \text{ if } \gamma =\gamma_{k,j} \text{ for } 1\le k\le N_1\; \&\;  1\le j\le J_1,\\
0& \text{otherwise.}\end{array}
\right.
\]
Then by \cref{proof sqcup2},  there exists  a  $C^{r+3}_o$-unfolding  $F^{\sA_o}_{\cP \times \cT}$  of $F^{\sA_o}_{\cP}$ such that for any $t\in \cT^{N_1}$,  $\gamma\in \{\alpha, \beta\}^\ell$, nonempty $\sw \in \sA_\gamma^*$ and $z\in B^{\sw\cdot {\sd_o}^2}_p  $, then
\[ 
F^\sw_{p,t}(z)= F^\sw _p(z) +u_t^\gamma(p) \; .\]
We set:
\[F^{\sd_o}_{p,t}=F^{\sd_o}_p\qand F_{p,t}:= \bigsqcup_{\sA} F^\sa_{p,t}\, .\]

 We recall that $\spd={\sd_o}^m\cdot \sw$ for $m\ge 2$ and $\sw \in\sA_{\gamma_o}^*$. As $u^{\gamma_{o}}_t=0$ for every $t$, we have
$F^{\spd}_{p,t}= F^{\spd}_{p}$ nearby  the fixed point $0$ of $F^{\spd}_p$.  Thus condition  $(Dil)$ is still satisfied. As the system $F^{\sA_\gamma}_p$ is a blender which contains $0$ in its activation domain
by \cref{blender repli} and since the unfolding is small, we have:
\begin{enumerate}[$(i)$]
\item[\emph{(Bl)}] For every  $\gamma\in \{\alpha,\beta\}^\ell $, and $(p,t)\in \cP\times \cT^{N_1}$, the system  $ F_{p,t}^{\sA_{\gamma}}$  is   a  blender with  activation  domain containing $0$.
\end{enumerate} 

Finally observe that
\begin{enumerate}[$(i)$]
\item[\emph{(Un)}] For every    $(p,t)\in \cP\times \cT^{N_1}$,  every $1\le k\le N_1$, every nontrivial $\sw\in  \bigsqcup_{j=1}^{J_1} \sA_{\gamma_{k,j}}^*$
and $z$ sent by   $F_{p,t}^{\sw}$  into $ B^{\spd^2}_{p,t}$, we have:
\[  F^\sw_{p,t}(z)= F^\sw_{p}(z)+ (0, \phi_{j,t_k}(p)) \]
with $\partial_{t_k} (\cJ^1_{p} \phi_{j,t_k})_{1\le j\le J_1} $ invertible for a.e. $(p,t)$.
\end{enumerate}

Using {\em (Dil), (Bl), (Un)} and $(Tr)$ we can apply \cref{coroutil} to deduce that for Lebesgue  a.e. $s_o=(p_o, t_o) \in \cP \times \cT$,  there exists a small linear map $H\in gl_2(\R^2)$  such that for every $1\le k\le N_1$, there is a set of words 
$ \sB_k:= \{ \sb_{k,0}, \sb_{k,1},\dots, \sb_{k,J_1}\} $ of the form:
 \[\sb_{k,j}:=  \spd^{m_{k,j}} \cdot \sw_{k,j}\quad \text{for }1\le j\le J_1 \qand
\sb_{k,0}:=  \spd\cdot \sb_{k,1} \cdots \sb_{k,J_1} \cdot  \spd,\]
     where  each $ \sw_{k,j}\in  \sA_{\gamma_{k,j}} ^*$ is a long word and $m_{k,j}$ a large integer satisfying for every $p$ close to $p_o$:
\begin{enumerate}[$(i)$]
\item  A restriction $\cR_1 F^\sb_{p,t_o}$ of $H^{-1}\circ F_{p,t_o}^\sb \circ H$   is a hyperbolic transformation  for every $\sb\in \sB_k$.  Moreover the hyperbolic set induced by $ \cR_1 F^{\sB_k}_{p,t_o}  $ is homoclinically related to that of $F^{\sA_o}_{p,t_o}$,
\item  The IFS  family $(\cR_1 F^{\sB_k}_{p,t_o})_{p}$     displays a  $C^1$-parablender at $p_o$   whose activation domain contains $0\in \cJ^1_{p_o} \R^2$.
  \item A  restriction $\cR_1 F^{\spd}_{p,t_o}$ of $H ^{-1}\circ F_{p,t_o}^{\spd} \circ H  $  is an expanding transformation satisfying \emph{(Dil)}.
\end{enumerate}

Properties $(i)$ and $(ii)$  are open and property $(iii)$ persists when $p$ varies nearby $p_o$. 
Hence  there exists an open neighborhood $U$ of $p_o$ such that  the combinatorics $(\sB_k)_{1\le k\le N_1}$ satisfies these properties with  $F_{p,t_o}$ for every $p\in U$. Hence we can split
$\cP$ into a maximal union of maximal dyadic cubes $\bigcup_j \cP_j$ satisfying $(i), (ii),(iii)$ for every $p\in \cP_j$ with the same  combinatorics.  Again the $(\cP_j)_j$ have disjoint interior and   $\bigcup_j \cP_j$ has full measure in $\cP$.

Again, up to a prevalent perturbation, we can assume that $(F_p)_{p\in \cP}= (F_{p,t_o})_{p\in \cP}$. We can assume  that $\cP=\cP_j$ for some $j$.  In other words,  we can assume that:

\begin{claim}
There exists a  small  linear map $H \in gl_2(\R)$  and      for every $1\le k\le N_1$, there are long words  $ \sw_{k,j}\in  \sA_{\gamma_{k,j}} ^* $ and large integers $ m_{k,j}\ge 1$, for   $  1\le j\le J_1$
such that with:
\[\sb_{k,j}:=  \sd^{m_{k,j}} \cdot \sw_{k,j}\quad \text{for }1\le j\le J_1 \;, \quad
\sb_{k,0}:=  \spd\cdot \sb_{k,1} \cdots \sb_{k,J_1} \cdot  \spd \qand  \sB_k:= \{ \sb_{k,0}, \sb_{k,1},\dots, \sb_{k,J_1}\}\; ,\]
it holds for every $p\in \cP$:
\begin{enumerate}[$(i)$]
\item A  restriction $\cR F^\sb_{p}$ of $H ^{-1}\circ F_{p}^\sb \circ H $   is a hyperbolic transformation
    for every $\sb\in \sB_k$.  Moreover the hyperbolic set induced by $ \cR F^{\sB_k}_{p} $ is homoclinically related to that of $F^{\sA_o}_{p}$.
\item  The   family $(\cR F^{\sB_k}_{p})_{p}$     displays a  $C^1$-parablender at any $p_o\in \cP$   whose activation domain contains $0\in \cJ^1_{p_o} \R^2$.
\item A restriction  $\cR F^{\spd}_{p} $ of $H ^{-1}\circ F_{p}^{\spd} \circ H  $  is an expanding transformation satisfying \emph{(Dil)}. \end{enumerate}\end{claim}

\subsection{Fourth step}

Let $1\le q< r$. We assume by induction, up to the previous reduction of $\cP$,  the existence of a family  $(\sB_{q,j} ) _{1\le j\le N_q}$  of subsets $\sB_{q,j}\subset \sA^*$ and of a small $H\in gl_2(\R)$  such that the following properties hold:

\begin{enumerate}[(1)]
\item A  restriction $\cR F^\sb_{p}$ of $H ^{-1}\circ F_{p}^\sb \circ H $   is a hyperbolic transformation
    for every $\sb\in  \sB_{q,j}$ and $1\le j \le N_q$. Moreover the hyperbolic set induced by $ \cR F^{\sB_{q,j}}_{p}  $ is homoclinically related to that of $F^{\sA_o}_{p}$.
\item  The IFS  family $(\cR F^{\sB_{q,j}}_{p})_{p}$     displays a  $C^q$-parablender at every $p$   with activation domain containing  $0\in \cJ^q_{p_o} \R^2$.
\item A  restriction $\cR F^{\spd}_{p}$ of $H^{-1}\circ F_{p}^{\spd} \circ H  $   is an expanding transformation satisfying \emph{(Dil)}.
\item There are disjoint subsets $\bigsqcup_{1\le j\le N_q} \Gamma_j\subset \{\alpha, \beta\}^\ell\setminus \{\gamma_o\}$ such that for every $1\le j \le N_q$,
every element of $\sB_{q,j}$ is a word equal to several concatenations of words in $\sA_{\Gamma_j}= \bigsqcup_{\gamma\in \Gamma_j} \sA_\gamma\subset \sA_o^\ell$  with $\spd$, and whose suffix is in $\sA_{\Gamma_j}$:
    \[\sB_{q,j}\subset (\sA_{\Gamma_j} \sqcup \{ \spd\})^*\cdot \sA_{\Gamma_j}
    \quad \text{with }\sA_{\Gamma_j}= \bigsqcup_{\gamma\in \Gamma_j} \sA_\gamma, \quad \forall 1\le j \le N_q\; .\]

\end{enumerate}
To complete the induction, we shall unfold these parablenders independently. As these parablenders are given by iterations, we first proceed to a combinatory study of the possible locus of these unfoldings (places without interferences).

Let $M\gg 1$ be larger than the length of the words in each $\sB_{q,j}$.   In particular, $\spd^M$ is not a segment of any word in $\sB_{q,j}^*$, $1\le j\le N_q$.
Indeed we recall that $\sd$ is of the form  $\sd= \sd_o\cdots {\sd_o}\cdot \sw$ with $\sw\in \sA_o^*$ and  so in $\sd^M$ 
the segments in $\sA_o^*$ have  length $|\sw|$, yet a word in  $\sB_{q,j}^*$ containing the letter $\sd_o$  finishes by a segment in $\sA_o^*$ of length $\ge |\sw|+\ell$. 

The two following properties  will enable to unfold the hyperbolic sets of  the systems $ (F_p^{\sB_{q,j}})_{1\le j\le N_q}$ independently nearby the source $0$:
\begin{proposition}\label{sqcup2}
\begin{itemize} 
 \item[$(\sqcup_1)$]
 for all $\sb\in\bigsqcup_j \sB^*_{q,j}  $ and $0\le k< |\sb|$, the sets $F^k_p (B_p^\sb)$ and  $   B_p^{\spd^M}$  are disjoint.
 \item[$(\sqcup_2)$] for all $\sb\in\bigsqcup_j \sB_{q,j}^*$, $\sa \in \bigsqcup_j  \sA_{\Gamma_j}$ and $0\le  k\le  |\sb|$, if  $F_p^k(  B^{\sb\cdot \spd^M}_p)  $ intersects $B^{\sa\cdot \spd^M}_p $, then $ |\sb|-k=  |\sa|$.
  \end{itemize} 
   \end{proposition}
   \begin{proof} 
 Proof of $(\sqcup_1)$.  Let $\sb= \sa_1\cdots \sa_m\in \sB_{q,j}^*$ with $\sa_i\in \sA$ and let  $0< k< |\sb|=m$. Assume that $F^k_p (B_p^\sb)$ intersects  $   B_p^{\spd^M}$. Then $B_p^{\sa_{k+1}\cdots \sa_m} $  intersects $   B_p^{\spd^M}$.  If $m-k\ge M\cdot |\spd|$, this implies that
   $B_p^{\sa_{k+1}\cdots \sa_{k+M\cdot |\spd|} } $  intersects $   B_p^{\spd^M}$  and so that $\sa_{k+1}\cdots \sa_{k+M\cdot |\spd|}=\spd^M$  which contradicts that $\spd^M$ is not a segment of any word in $\sB_{q,j}^*$.
   If $m-k<M\cdot |\spd|$, then $\spd^M$ starts with the end $\sa_{k+1}\cdots \sa_m$ of $\sb$.  As the first letter  of $\spd$ is ${\sd_o}$ and since $\sb$ finishes by a word in $ \sA_{\Gamma_j} $,
   the end $\sa_{k+1}\cdots \sa_m$  must contain  a word in $ \sA_{\Gamma_j} $.
    By definition,     a word in $ \sA_{\Gamma_j} $   must contain  a letter in $\sA_\beta$. This contradicts that $\spd= {\sd_o}^m \cdot \sw$  with $\sw\in \sA_{\gamma_o}= \sA_\alpha^\ell $.

    Proof of $(\sqcup_2)$.  Let  $\sb\in\bigsqcup_j \sB_{q,j}^*$ and $\sa\in  \bigsqcup_j  \sA_{\Gamma_j}$
such that  $F_p^k(  B^{\sb\cdot \spd^M}_p)  $ intersects $B^{\sa\cdot \spd^M}_p $.

 If $|\sb|> k+|\sa|$, then $F_p^{k+|\sa|} (  B^{\sb\cdot \spd^M}_p)  \subset F_p^{k+|\sa|} (  B^{\sb }_p)  $ intersects $B^{ \spd^M}_p $ which is not possible by $(\sqcup_1)$.

If $k+|\sa|> |\sb|\ge k$, then $F_p^{|\sb|} (  B^{\sb\cdot \spd^M}_p)\subset    B^{ \spd^M}_p\subset B^{\sd_o}_p$ would intersect  $F^{|\sb|-k}_p (B^\sa_p)\subset \sqcup_{\sA_o}B^\sa_p$, which is impossible.  Hence $|\sb|= k+|\sa|$.
    \end{proof}

We now infer the following generalization of \cref{proof sqcup2}:
   \begin{proposition}\label{proof sqcup2r} Let $\cT$ be a product of Euclidean balls and for every $1\le j\le N_q$, let
    $ (  u_{j,t}  )_{t\in \cT}$ be a small family in $C^{\infty}_o(\cP, \R^2)_\cT$. Then there exists  a $C^{\infty}_o$-unfolding  $F^{\sA}_{\cP \times \cT}$  of $F^{\sA}_{\cP}$  such that:
\[   F^\sb_{p,t}(z)= F^\sb _p(z) +u_{j,t}(p) \quad \text{for any $p \in \cP$, $t\in \cT$,   $1\le j\le N_q$,
nonempty  $\sb \in \sB_{q,j}^*$ and $z\in B^{\sb\cdot \spd^{M+1}}_p$}\; .\]

Moreover $\cR F^{\spd}_{p,t}$ coincides with $\cR F^{\spd}_p$.
\end{proposition} 
\begin{proof} 
Let $(\rho_p)_{p\in \cP}$ be a family of  bump functions $\rho_p: B^\se \to \R$ equal to $1$ on $B^{\spd^{M+1}}_p$ and with support in $B^{\spd^{M}  }_p$. As in \cref{proof sqcup2}, we define a perturbation of $F_p$ localized at $\bigsqcup_{\sa \in \cup_j \sA_{\Gamma_j}}  B_p^{ \sa\cdot \sd^M} $ such that: 
\[   F^\sa_{p,t }  = \left\{ \begin{array}{cl} F_p^{ \sa }  +  \rho_p\circ F^\sa_p  \cdot  u_{j,t}(p) &  \text{ if } \sa\in \sA_{\Gamma_j},\\
F_p^{ \sa }& \text{ if } \sa\notin \sqcup_j    \sA_{\Gamma_j}.\end{array} \right.
\; .\]
Then we show that $  F^\sb_{p,t}(z)= F^\sb _p(z) +u_{j,t}(p)$ for
  $\sb \in \sB_{q,j}^*$ and $z\in B^{\sb\cdot \spd^{M+1}}_p$, as in \cref{proof sqcup2}, replacing  
$B^{\sd_o} \subset B^{\sd_o^2}$ by $B^{\spd^M} \subset B^{\spd^{M+1}}$, 
$\sA_\gamma$ by $\sA_{\Gamma_j}$, $\sw\in   \sA_\gamma^*$ nonempty  by    $\sb\in   \sB_{q,j}^*$   not trivial,  
 and using this time $(\sqcup_2)$ of \cref{sqcup2}.

It remains to show that $\cR F^{\spd}_{p,t}=\cR  F^{\spd}_{p}$.  Recall that 
the support of the unfolding is in $\bigsqcup_{\sa \in \cup_j \sA_{\Gamma_j}}  B_p^{ \sa\cdot \sd^M} $  and that $\sd=
\sd_o ^m \cdot   \sw $. As the rescaling map $H$ is small, it suffices to show that the
$m+|\sw|$-first iterates of the box  $B_p^{\sd_o ^m \cdot   \sw  \cdot \sd_o}$  do not meet $B_p^{ \sa\cdot \sd^M} \subset B_p^{ \sa\cdot \sd_o }$.
By \cref{combi_utile}, it suffices to show that a suffix of $\sd_o ^m \cdot   \sw  \cdot \sd_o$  cannot be a prefix of $ \sa\cdot \sd^M$.    Given the dichotomy $\sA= \sA_o\sqcup \{\sd_o\}$,  this could be only possible at the suffix of the $\ell +1$-last letters of $\sd_o ^m \cdot   \sw  \cdot \sd_o$,  yet they are   in $\sA_{\gamma_o} \cdot \sd_o$ which is disjoint from  $ \bigcup_{j\ge 1} \sA_{\Gamma_j} \cdot \sd_o\ni \sa\cdot \sd_o $. %
 \end{proof} 

Set $\cT$  as the Euclidean unit ball of dimension $J_{q+1}^2$ and  use the following shown in \cref{sec:transversalitylemma}:
  \begin{lemma}\label{transversalite}
There exists  a family of maps   $ (\phi_t)_{t\in \cT}  \in C^\infty_o(\cP, \R^{J_{q+1}})_\cT$ such that $\phi_0=0$  and:
  \begin{enumerate}
\item[\emph{(Tr)}] For almost every $(p_o,t_o)\in \cP\times \cT$,
 the differential of  $t\in \cT \mapsto  \cJ^{q+1}_{p_o} \phi_{t}  $  is invertible at $t_o$.
\end{enumerate} 
\end{lemma} 
Let $\phi_{i,t}$ be the coordinates of $\phi_t$. For every $(p,t)\in \cP\times \cT$ and every $1\le j \le N_q$,  let:
\[
u_{j,t}(p) = 
H(0,\phi_{i,t}(p))
\quad \text{with } i= j \mod J_{q+1}\; . \]
Then \cref{proof sqcup2r} implies the existence of   a $C^{r+1}_o$-unfolding  $F^{\sA}_{\cP \times \cT^{N_{q+1}}}$  of $F^{\sA}_{\cP}$  such that:
\begin{enumerate}[$(i)$]
\item[\emph{(Un)}] For every   $p\in \cP$ and  $t=(t_1, \dots, t_{N_{q+1}})\in   \cT^{N_{q+1}}$, $1\le j\le N_{q}$, every non trivial $\sw\in  \sB_{q,j}^*$,
and any $z$ sent by   $  F_{p,t}^{\sw}$  into $  B^{\spd^2}_{p,t}$, we have
:
\[  \cR F^\sw_{p,t}(z)=  \cR F^\sw_{p}(z)+ (0, \phi_{i,t_k}(p)) \quad \text{with } i=j\mod J_{q+1}\qand
k= [ j/ J_{q+1}] +1
\; . \]
\end{enumerate} 
Also for this unfolding $\cR F^{\spd}_{p,t}= \cR F^{\spd}_{p}$ nearby the source $0$ and so  $\cR F^{\spd}_{p,t}$ still satisfies the assumption \emph{(Dil)} by the induction hypothesis $(3)$.
Finally note that the induction hypothesis (2) is the assumption \emph{(pBl)} of \cref{proputilefin} with $r=q$. Hence all the assumptions \emph{(Dil)}, \emph{(PBl)}, \emph{(Un)} and \emph{(Tr)} of \cref{proputilefin} are satisfied.  We hence apply \cref{coroutil}  to produce $N_{q+1}$ renormalized $C^{q+1}$-parablenders  as
 $N_{q+1}\cdot J_{q+1}= N_q$, for a combinatorics satisfying the induction hypothesis $(1)$, $(2)$ and $(4)$. Also the new factor of the renormalization is a linear map preserving the horizontal and the vertical directions. Hence \emph{(Dil)} is still satisfied. Hence the induction hypothesis  $(3)$ is satisfied at step $q+1$ and the proof of the main theorem is complete.
\qed

   \begin{appendix}  
 \section{Bounds on families of hyperbolic transformations} \label{Distorsion_bound}

Let $\cP$ be the closed unit ball in an Euclidean space $\R^{\dim \cP}$ and let $r\ge 0$.  Let  $\sA_o$ be a finite set of symbols and for every $\sa\in \sA_o$, let $(F^\sa_p)_{p\in \cP}$  be a $C^{r+2}$ family of hyperbolic transformations. 
Let $(\cX^\sa_p, \cY_p^\sa) $ be the implicit representation of  $F^\sa_p$ for every $p\in \cP$.  Given $\sw\in \sA_o^*$, we denote: 
\[ \cN_r(F^\sw_\cP):= \left\|  (p,x,y)\mapsto D \log |\partial_y  \cY_p^\sw(x,y) |\right\|_{C^r} + \max_{p\in \cP,   j\le r + 2  }   \|  (p,x,y)\mapsto \partial _p^j  \cY_p^\sw(x,y)  \|_{C^0}\; ,\]
 where $D$ denotes the differential w.r.t. to both $p$ and $(x,y)$.  Also for every $\epsilon>0$, we denote $F^\sw_{\epsilon \cP}$ the family $(F^\sw_{\epsilon \cdot p}  )_{  p\in \cP}$. 
Let us recall: 
\begin{proposition}[{\cite[2sd and 3rd items of Prop 2.26]{berzoo}}]\label{prop distAL}  
For every       sequence $(\epsilon_k)_k$  of positive numbers decreasing    exponentially fast to $0$, there exists $\hat M>0$ such that for  every $k\ge 1$ and every word $\sw  \in \sA_o^k$ of length $k$, it holds:
\[ \cN_r(F^{\sw } _{\epsilon_k \cP})\le  \hat M \; .\]
 \end{proposition}
We have similarly:
\begin{lemma}[{\cite[first item Prop 2.26]{berzoo}}]\label{lem_distAL}  
There exists  $C_r>0$   such that for every $\sw\in \sA_o^*$, it holds  
\[  | \partial _p^j \cX_p^{\sw}    (x,y) | \le C_r \qand | \partial _p^j \cY_p^{\sw}    (x,y) | \le C_r   , \quad \forall j \le r+2, \; (x,y)\in I^2\text{ and }p\in \cP\; .\]
 \end{lemma}
 An immediate  consequence of the proposition is:
 \begin{corollary}\label{consequence dist} Under the setting of \cref{prop distAL},   there exists $\hat N>0$ such that for  every $k\ge 1$ and every word $\sw  \in \sA_o^k$ of length $k$, there is a function 
$\phi ^\sw: (p,x,y)\mapsto \R$ of $C^r$-norm at most $\hat N$ such that 
\[ \partial_y \cY^\sw _{\epsilon_ k \cdot p} (x,y)=  \partial_y   \cY^\sw _{0} (0)\cdot  \exp\circ \phi ^\sw (p,x,y) \; . \]
 \end{corollary} 
 \section{Transversality lemma}
\label{sec:transversalitylemma}
For $m \ge 1$, we recall that $C^\infty_o(\cP, \R^m)$ denotes the closure of maps with support in the interior of $\cP$. Let $r\ge 1$, $\hat d := \dim \cJ^r_{p_o}\R$ be the dimension of the space of $C^r$- jets of maps $\cP\to \R$. 
Let  $\cT$ the Euclidean ball of $\R^{\hat d^2}$. We recall that $C^\infty_o(\cP, \R^m)_\cT$ denotes the set of  smooth families $(u_t)_{t\in \cT}$ of functions $u_t\in C^\infty_o(\cP, \R^m)$.
Let $\cJ^r_{\cP\times \cT} \R^{\hat d}$ be the set of $r$-jets of maps from $\cP\times \cT$ to $\R^{\hat d}$.
Let us show \cref{transversalite}:
 \begin{lemma*}\label{transversaliter}
There exists  a  family  $\phi= (\phi_t)_{t\in \cT}  \in C^\infty_o(\cP, \R^{\hat d})_\cT$ such that $\phi_0=0$  and   it holds:
  \begin{enumerate}
\item[\emph{(T$_{r}$)}] For almost every $(p_o,t_o)\in \cP\times \cT$,
 the differential of  $t\in \cT \mapsto  \cJ^{r}_{p_o} \phi_{t}  $  is invertible at $t_o$.
\end{enumerate} 
\end{lemma*} 
\begin{proof}[Proof of \cref{transversalite}] We prove this lemma by using the celebrated: 
\begin{thmThom} Let $X$ and $Y$ be smooth manifolds and $W$ a closed submanifold of some $\cJ^k(X,Y)$. Then the following set is open and dense  in $C^\infty(X,Y)$:
\[ T_W:= \{ f\in C^\infty (X,Y) \,  |  \,  \cJ^k f\pitchfork  W\}\]
\end{thmThom}
Let $W$ be the  submanifold of $\cJ^{r+1}_{\cP\times \cT} \R^{\hat d}$ formed by jets $\sum_{|i|+|j|\le r+1}  a_{i,j} (p-p_o)^i (t-t_o)^j$ with $a_{i,j}\in \R^{\hat d}$, such that  the linear map $t\in \R^{{\hat d}^2} \mapsto   (a_{i,1}(t))_{|i|\le r}$ is not invertible, where $a_{i,1}(t) := \sum_{|j| = 1}  a_{i,j} t^j$.

It is a closed submanifold of codimension $1$ of $\cJ^{r+1}_{\cP\times \cT} \R^{\hat d}$. Hence by Thom transversality Theorem, there is a map $(p,t)\in \cP\times \cT\to  \phi_t(p)\in   \R^{\hat d}$ which has its $(r+1)$-jet which is transverse to $W$.  Then observe that the family $(\phi_t)_t$ satisfies condition \emph{(T$_{r}$)}.
In order to obtain $\phi_0 =0$ , we can replace $(\phi_t)_t$ by $(\phi_t -\phi_0)_t $ (the derivative $\partial_t$ of its jets remain the same).

Yet in general such a $(\phi_t)_t$ is not formed by functions flat at the boundary: $\phi_t\notin C^\infty_o(\cP, \R^{\hat d})$.
In order to obtain such,  we consider a   function $\rho\in C^\infty_0(\cP, \R) $ which is flat at the boundary and positive on the interior of $\cP$.  Then we would like to obtain   a family $(\phi_t)_t$ of the form $\phi_t(p)= \rho(p)\cdot \beta_t (p)$ for a smooth family $(\beta_t)_t$.   Condition \emph{(T$_{r}$)} is satisfied by $(\phi_t)_t$ if the following map is invertible for a.e. $(p_o,t_o)$:
\[ t\in \R^{{\hat d}^2} \mapsto   \cJ^r_{p_o} ( \rho  \cdot \partial_t  \beta_{t_o} \cdot t  )   \]
Again this is satisfied provided that the   $(r+1)$-jet of $\beta$ avoids a closed submanifold of codimension~$1$ of $\cJ^r_{int(\cP)\times \cT} \R^{\hat d}$. Hence by Thom's transversality theorem,  for a generic $\beta$. Hence for such $\beta$, the family  $\phi_\cT \in C_o^\infty(\cP,\R^{\hat d})_\cP $ defined by $ \phi_t(p) =  \rho(p)\cdot \beta_{t} (p)$  satisfies condition \emph{(T$_{r}$)} and is flat at the boundary.  Finally the family $(\phi_t-\phi_0)_t$   vanishes furthermore at $t=0$.
\end{proof} 
\end{appendix} 

\begin{center}  
\begin{tabular}{l l l}
\emph{\normalsize Pierre Berger}
& \quad &
\emph{\normalsize S\'ebastien Biebler}
\medskip\\
\small \texttt{pierre.berger@imj-prg.fr}& &\small \texttt{sebastien.biebler@imj-prg.fr} \\
\end{tabular}
\small
\begin{tabular}{c}
 Sorbonne Universit\'e, Universit\'e Paris-Cit\'e, CNRS,  \\
Institut de Math\'ematiques de Jussieu-Paris Rive Gauche \\
 F-75005 Paris, France \\
The authors  were partially supported by the ERC project 818737\\ 
Emergence of wild differentiable dynamical systems.
\end{tabular}
\end{center}

\end{document}